\documentclass[12pt]{amsart}

\usepackage{amssymb}
\IfFileExists{mathrsfs.sty}{\usepackage{mathrsfs}\let\mathcal\mathscr}{%
  \providecommand{\mathscr}{\mathcal}}
\usepackage{booktabs,enumitem}
\IfFileExists{needspace.sty}{\usepackage{needspace}}{%
  \newcommand{\Needspace}[1]{\par}}
\usepackage{tikz}
\definecolor{teal}{RGB}{18,89,97}
\definecolor{ink}{RGB}{20,40,60}
\definecolor{slate}{RGB}{72,94,113}
\definecolor{rust}{RGB}{147,66,30}

\IfFileExists{lmodern.sty}{\usepackage[T1]{fontenc}\usepackage{lmodern}}{}

\makeatletter
\newif\ifFujitaLinks
\@ifl@t@r\fmtversion{2020/10/01}{\FujitaLinkstrue}{\FujitaLinksfalse}
\makeatother
\ifFujitaLinks
  \usepackage[unicode]{hyperref}
  \hypersetup{colorlinks=true,linkcolor=blue,citecolor=blue,urlcolor=blue,
    bookmarksnumbered=true,bookmarksdepth=2}
\else
  \providecommand{\href}[2]{#2}
  \providecommand{\hypersetup}[1]{}
\fi
\allowdisplaybreaks[3]
\numberwithin{equation}{section}
\setlist[enumerate]{label=\textup{(\roman*)},leftmargin=2.5em,itemsep=2pt,topsep=4pt}

\theoremstyle{plain}
\newtheorem{thm}{Theorem}[section]
\newtheorem{lem}[thm]{Lemma}
\newtheorem{prop}[thm]{Proposition}
\newtheorem{cor}[thm]{Corollary}
\newtheorem{defn}[thm]{Definition}
\newtheorem{rem}[thm]{Remark}
\newcommand{\pstart}[1]{{\itshape #1.}\enspace\ignorespaces}
\newcommand{\stage}[1]{\par\Needspace{3.1\baselineskip}\smallskip\noindent\pstart{#1}}

\newcommand{\R}{\mathbb R}
\newcommand{\RN}{\mathbb R^{N}}
\newcommand{\La}{\mathcal L_{a,b}}
\newcommand{\FracLap}{(-\Delta)^{\alpha/2}}
\newcommand{\A}{\mathcal A}
\newcommand{\al}{\alpha}
\newcommand{\pF}{p_{\mathrm F}}
\newcommand{\qF}{q_{\mathrm F}}
\newcommand{\qU}{q_{\mathrm U}}
\newcommand{\qs}{q_*}
\newcommand{\ql}{q_\ell}
\newcommand{\eps}{\varepsilon}
\newcommand{\dd}{\,\mathrm{d}}
\newcommand{\norm}[1]{\lVert #1\rVert}
\newcommand{\Tmax}{T_{\max}}
\newcommand{\supp}{\operatorname{supp}}
\newcommand{\calB}{\mathsf B}
\newcommand{\calS}{\mathsf S}
\newcommand{\arx}[1]{\href{https://arxiv.org/abs/#1}{arXiv:#1}}

\begin{document}
\hypersetup{pdftitle={Blow-up and global existence for mixed local--nonlocal diffusion with gradient absorption}}
\title{Blow-up and global existence for mixed local--nonlocal diffusion with gradient absorption}
\author{Zhuihang Lan and Zhengce Zhang}
\date{\today}
\address[Zhuihang Lan]{School of Mathematics and Statistics, Xi'an Jiaotong University,
Xi'an, 710049, P. R. China}
\email{1253046527@qq.com}
\address[Zhengce Zhang]{School of Mathematics and Statistics, Xi'an Jiaotong University,
Xi'an, 710049, P. R. China}
\email{zhangzc@mail.xjtu.edu.cn}
\thanks{Corresponding author: Zhengce Zhang}

\begin{abstract}
We study the Cauchy problem
\[
 \begin{cases}
 u_t-a\Delta u+b\FracLap u=u^p-|\nabla u|^q, & t>0,\ x\in\RN,\\
 u(0,x)=u_0(x)\ge0, & x\in\RN ,
 \end{cases}
\]
where $u_0\in C_0(\RN)$, $a,b>0$, $0<\al<2$, and $p,q>1$.
Some smooth, compactly supported initial data lead to finite-time blow-up if and only if either $\al\le1$ or $\al>1$ and $q<\al p/(\al-1)$.
In the complementary range all solutions are global. Setting $\pF=1+\al/N$, we have $\norm{u(t)}_\infty\to\infty$ as $t\to\infty$ for every nontrivial datum if $p\le\pF$, and for some smooth, compactly supported data if $p>\pF$.

Within the blow-up range, let $1<p\le\pF$ and set
\[
 p_0=1+\frac{\al}{N+\al},\qquad
 q_c(p)=\min\left\{\frac{(N+\al)p}{N+\al+1},\,\frac{\al p}{\al+p-1}\right\}.
\]
Above this curve every nontrivial solution blows up. Below it, sufficiently small positive multiples of each fixed nonnegative test function in $C_c^\infty(\RN)$ yield uniformly bounded global solutions.
On the curve $q=q_c(p)>1$, universal blow-up holds at $p=p_0$, while the conclusion for small multiples holds for $p<p_0$ and at $p=\pF$. On the intervening arc $p_0<p<\pF$, there is a threshold $b_*>0$ independent of $a$. Universal blow-up holds when $b>b_*$, and small multiples yield uniformly bounded global solutions when $b<b_*$. The case $b=b_*$ remains open.

For $p>\pF$ and any $q>1$, the solution is global and uniformly bounded whenever $\norm{u_0}_{L^{N(p-1)/\al}}$ is sufficiently small.
For $\al>1$, reaction and gradient absorption scale alike on $q=\al p/(\al+p-1)$. Our classification on this curve addresses the mixed-diffusion analogue of the question raised by Souplet \cite[pp.~4--5, (1.6) and Open Problem~1]{S}.
\end{abstract}
\maketitle

\section{Introduction and main results}\label{sec:intro}
We study the Cauchy problem
\begin{equation}\label{eq:P}
 \begin{cases}
  u_t+\La u=u^p-|\nabla u|^q,&(t,x)\in(0,\Tmax)\times\RN,\\
  u(0,x)=u_0(x),&x\in\RN,
 \end{cases}
 \qquad \La=-a\Delta+b\FracLap .
\end{equation}
Here $N\ge1$ is the space dimension, $a,b>0$, $0<\al<2$, $p,q>1$ and $0\le u_0\in C_0(\RN)$.
Functions in $C_0(\RN)$ are continuous and vanish at infinity. The operator $\FracLap$ has Fourier symbol $|\xi|^\al$.
Our solutions satisfy the equation at positive times and converge uniformly to $u_0$ as $t\downarrow0$ (Definition~\ref{def:sol}).

Fujita's work on $u_t-\Delta u=u^p$ \cite{F} identified $1+2/N$ as the exponent governing the competition between reaction and diffusion. For $u_t+\La u=u^p$ the corresponding exponent is $1+\al/N$.
Biagi, Punzo and Vecchi \cite[Theorem~3.3]{BPV} established this dichotomy for very weak solutions. The blow-up result of Del Pezzo and Ferreira \cite[Theorem~1.3]{DF} assumes nonzero nonnegative data in $L^1\cap L^\infty$.
Our starting point is the unforced mixed diffusion problem studied by Kumar and Torebek \cite[Theorem~1.2(iii) and Remark~1.3(ii)]{KT}. Their smallness criterion in a critical Lebesgue space for $p>1+\al/N$ already applies to arbitrary $a,b>0$. With gradient absorption, comparison still yields upper bounds independent of the absorption strength. The difficulty is to obtain lower bounds strong enough to force blow-up.

For the local equation, Chipot and Weissler \cite{CW} studied the influence of gradient absorption on blow-up. Souplet and Weissler \cite{SW97,SW99} developed self-similar subsolutions and studied unbounded global solutions. For $q\ge p>1$ and a positive absorption coefficient, the global existence theorem of Souplet and Torebek \cite[Theorem~1.1]{ST} applies, in particular, to every nonnegative $u_0\in C_c^\infty(\RN)$.

For $p\le q<\qU(p)$, with $\qU$ defined below, the mixed equation admits finite-time blow-up even for such data. In Lemma~\ref{lem:expand} we let the support of a subsolution expand as its height increases. Near the boundary of the expanding ball, the negative contribution of the fractional Laplacian compensates for the positive terms due to expansion and absorption.

Nonlocal diffusion enters the proof of universal blow-up in a different way. For $p<p_0$ we use the mass near the origin to obtain a lower bound on a distant ball. This yields the transition curve $\ql(p)$. Proposition~\ref{prop:tail} uses that argument for $q\le\qs(p)<p$, a range disjoint from that of the expanding-ball construction.

\subsection{Exponents and solution behavior}
Let $\Tmax$ be the maximal existence time and set $\norm{u(t)}_\infty=\sup_{x\in\RN}|u(t,x)|$.
If $\Tmax<\infty$, Proposition~\ref{prop:local} gives $\norm{u(t)}_\infty\to\infty$ as $t\uparrow\Tmax$. We call this \emph{finite-time blow-up}. A solution is global if $\Tmax=\infty$. For global solutions we distinguish the following properties.
\[
\begin{aligned}
\text{uniform boundedness}\quad &\sup_{t\ge0}\norm{u(t)}_\infty<\infty,\\
 \text{grow-up}\quad &\lim_{t\to\infty}\norm{u(t)}_\infty=\infty .
\end{aligned}
\]
For a fixed choice of coefficients and exponents, we use the following notation.
\begin{description}[leftmargin=2.9em,labelwidth=2.3em,topsep=3pt]
\item[$\calB$] Every nonzero nonnegative $u_0\in C_0(\RN)$ gives rise to finite-time blow-up.
\item[$\calS$] For each nonnegative $\varphi\in C_c^\infty(\RN)$ there exists $\eps_0(\varphi)>0$ such that the solution with datum $\eps\varphi$ is global and uniformly bounded for every $0<\eps\le\eps_0(\varphi)$.
\end{description}
These properties are mutually exclusive. One nontrivial nonnegative global solution rules out $\calB$. For $\calS$ the amplitude bound may depend on the shape and support of $\varphi$. As Remark~\ref{rem:data} shows, $\calS$ can hold even when blow-up occurs for data arbitrarily small in both $L^1$ and $L^\infty$.

We introduce the exponents
\begin{align*}
 k&=\frac{\al}{p-1},\qquad
 p_0=1+\frac{\al}{N+\alpha},\qquad \pF=1+\frac{\al}{N},\\
 \ql(p)&=\frac{(N+\alpha)p}{N+\alpha+1},\qquad
 \qs(p)=\frac{\al p}{\al+p-1},\qquad
 \qF=\frac{N+\al}{N+1},\\
 Q_\infty&=\begin{cases}
 +\infty,&0<\al\le1,\\
 \al/(\al-1),&1<\al<2,
 \end{cases}\qquad \qU(p)=pQ_\infty .
\end{align*}
The exponent $k$ satisfies $k+\al=pk$. At $p=p_0$ we have $k=N+\alpha$, the spatial decay exponent of the fractional heat kernel. At $p=\pF$ we have $k=N$. The curves $\ql$ and $\qs$ meet at $p=p_0$, and $\qs(\pF)=\qF$.
The exponent $q_c(p)$ in the abstract is $\ql(p)$ for $p\le p_0$ and $\qs(p)$ for $p\ge p_0$, since
\[
 \ql(p)-\qs(p)=\frac{p[(N+\alpha)(p-1)-\al]}{(N+\alpha+1)(\al+p-1)} .
\]

\Needspace{11\baselineskip}
\subsection{Main results}
For fixed $p$, we first determine when at least one solution blows up.
\begin{thm}[Finite-time blow-up, global existence and grow-up]\label{thm:large}
\begin{enumerate}
\item If $1<q<\qU(p)$, some nonnegative $u_0\in C_c^\infty(\RN)$ gives rise to finite-time blow-up.
If in addition $q<p$, every sufficiently large multiple of any fixed nonzero nonnegative $\varphi\in C_c^\infty(\RN)$ has this property.
\item If $q\ge\qU(p)$, every nonnegative datum in $C_0(\RN)$ gives a global solution.
For $1<p\le\pF$, every nontrivial nonnegative solution grows up.
For $p>\pF$, property $\calS$ holds and some nonnegative smooth compactly supported data give rise to grow-up.
\end{enumerate}
\end{thm}

There are two distinct smallness conditions. The first varies only the amplitude of a fixed profile. The second controls a norm and allows the profile to vary.
\begin{thm}[Universal blow-up and bounded global solutions]\label{thm:class}
\textup{(i)} Let $1<q<\qU(p)$. Then $\calB$ and $\calS$ hold in the respective ranges of Table~\ref{tab:phase}. The equality case $q=\qs(p)>1$ in the third row is treated in Theorem~\ref{thm:co}.

\smallskip\noindent\textup{(ii)} For every $p>\pF$ and every $q>1$, the solution with $0\le u_0\in C_0(\RN)\cap L^{r_c}(\RN)$ is global and uniformly bounded if $\norm{u_0}_{r_c}$ is sufficiently small, where
\begin{equation}\label{eq:rc}
 r_c=\frac{N(p-1)}{\al}.
\end{equation}
\end{thm}

\begin{table}[!htb]
\centering
\caption[Classification of solutions]{Classification for $1<q<\qU(p)$.}\label{tab:phase}
\renewcommand{\arraystretch}{1.26}
\begin{tabular*}{.94\linewidth}{@{\extracolsep{\fill}}lll@{}}
\toprule
Reaction exponent & $\calB$ holds for & $\calS$ holds for\\
\midrule
$1<p<p_0$ & $q>\ql(p)$ & $q\le\ql(p)$\\
$p=p_0$ & $q\ge\qs(p)$ & $q<\qs(p)$\\
$p_0<p<\pF$ & $q>\qs(p)$ & $q<\qs(p)$\\
$p=\pF$ & $q>\qF$ & $q\le\qF$\\
$p>\pF$ & no $q$ & all $q$\\
\bottomrule
\end{tabular*}
\par\smallskip\begin{minipage}{.94\linewidth}\small
$\calB$ concerns every nonzero nonnegative datum in $C_0$. In $\calS$ the data are small positive multiples $\eps\varphi$ of each fixed nonnegative $\varphi\in C_c^\infty$, with $\eps_0$ depending on $\varphi$. See Theorem~\ref{thm:co} for equality in the third row.
\end{minipage}
\end{table}

Between the intersection of the two curves and the Fujita endpoint, the reaction and the gradient term have the same order on the diffusion scale when $q=\qs(p)$. Their relative strength then depends on the coefficients.
\begin{thm}[Coefficient threshold]\label{thm:co}
Let $p_0<p<\pF$ and $q=\qs(p)>1$. There exists $b_*\in(0,\infty)$ depending only on $N,\al,p$ such that, for every $a>0$,
\[
 b>b_*\ \Longrightarrow\ \calB,\qquad
 0<b<b_*\ \Longrightarrow\ \calS .
\]
The conclusion at $b=b_*$ is left open.
\end{thm}

A horizontal line in Figure~\ref{fig:low} corresponds to varying $p$ at fixed $q$. For the Fujita dichotomy to hold over the entire range $p>1$, the restriction on blow-up in Theorem~\ref{thm:large} must also be taken into account.

\begin{cor}[Fujita dichotomy at fixed gradient exponent]\label{cor:main}
Fix $N,\al,a,b$ and $q>1$. The following assertions are equivalent.
\begin{enumerate}
\item For every $1<p\le\pF$, property $\calB$ holds. For each $p>\pF$, the smallness condition in $L^{r_c}$ of Theorem~\ref{thm:class} yields uniformly bounded global solutions, and some nonnegative smooth compactly supported datum leads to finite-time blow-up.
\item $\qF<q\le Q_\infty$.
\end{enumerate}
In particular, if $0<\al\le1$, every $q>1$ satisfies \textup{(ii)}.
\end{cor}

\begin{figure}[!htb]
\centering
\begin{tikzpicture}[x=6.1cm,y=9.1cm,>=stealth,font=\small]
\fill[teal!9] (1,1) rectangle (2.78,1.34);
\fill[rust!12] (1,1) -- (1.4,1) -- (1.6,1.142857) --
 plot[domain=1.6:2.5,samples=80] (\x,{1.5*\x/(\x+.5)}) -- (2.5,1.34) -- (1,1.34) -- cycle;
\draw[->] (1,1) -- (2.88,1) node[below] {$p$};
\draw[->] (1,1) -- (1,1.39) node[left] {$q$};
\draw[slate,densely dotted] (1.6,1)--(1.6,1.142857) -- (1,1.142857);
\draw[slate,densely dotted] (1,1.25)--(2.5,1.25);
\draw[slate,dashed] (2.5,1)--(2.5,1.34);
\draw[thick,teal] (1.4,1)--(1.6,1.142857);
\draw[thick,ink] plot[domain=1.6:2.5,samples=80] (\x,{1.5*\x/(\x+.5)});
\fill[rust] (1.6,1.142857) circle (2.2pt);
\fill[teal] (2.5,1.25) circle (2.2pt);
\node[below left] at (1,1) {$1$};
\node[below] at (1.4,1) {$7/5$};
\node[below] at (1.6,1) {$p_0$};
\node[below] at (2.5,1) {$p_{\mathrm F}$};
\node[left] at (1,1.142857) {$8/7$};
\node[left] at (1,1.25) {$q_{\mathrm F}$};
\node[rust] at (1.37,1.202) {$\calB$};
\node[teal] at (2.32,1.09) {$\calS$};
\node[teal,right] at (1.52,1.052) {$\ql(p)$};
\node[ink] at (2.02,1.292) {$\qs(p)$};
\end{tikzpicture}
\caption[Parameter regions]{Part of the parameter plane for $N=1$ and $\al=3/2$. The open line segment and the point $(\pF,\qF)$ belong to $\calS$. The intersection belongs to $\calB$. Theorem~\ref{thm:co} treats the arc of $\qs$ for $p_0<p<\pF$.}
\label{fig:low}
\end{figure}

\subsection{Origin of the two transition curves}
To see why $\pF$ enters the problem, first omit the absorption term. Let $\mathcal P_t$ denote the kernel of $w_t+\La w=0$. At large times a fixed fraction of its unit mass lies within a distance $t^{1/\al}$ of the origin. On this ball $\mathcal P_t$ is comparable to $t^{-N/\al}$ for $t\ge1$ by Lemma~\ref{lem:kernel} and the argument leading to \eqref{eq:zb}. Evaluating the source on the kernel gives
\[
 \int_{|x|\le t^{1/\al}}\mathcal P_t(x)^p\dd x
 \asymp t^{N/\al}\big(t^{-N/\al}\big)^p=t^{-N(p-1)/\al}.
\]
The comparison constants are independent of $t$. Writing $\beta=N(p-1)/\al$, we obtain the time integral
\[
 \int_1^T t^{-\beta}\dd t=
 \begin{cases}
 (T^{1-\beta}-1)/(1-\beta),&\beta\ne1,\\
 \log T,&\beta=1 .
 \end{cases}
\]
The integral stays bounded precisely for $p>\pF$ and grows only logarithmically at $p=\pF$. This calculation identifies a candidate exponent. A proof of blow-up requires a lower bound for the nonlinear solution itself.

Obtaining such a bound is the main difficulty in Section~\ref{sec:lower}. Indeed, the linear solution $w$ with datum $u_0$ satisfies
\[
 w_t+\La w+|\nabla w|^q-w^p=|\nabla w|^q-w^p.
\]
Without the gradient term the right-hand side is $-w^p\le0$, and comparison immediately gives $w\le u$. With absorption the sign is undetermined. In Lemma~\ref{lem:floor} we multiply a linear solution by a decreasing function of time whose derivative compensates for absorption. At the Fujita exponent, Proposition~\ref{prop:log} then uses the source to increase a fixed lower-bound constant beyond any prescribed value.
For diffusion with gradient absorption and no source, Karch and Woyczy\'{n}ski \cite[Theorems~2.5 and 2.6]{KW} identified $\qF$ as a threshold for the limiting total mass. Here the source is present and we need a pointwise lower bound on the diffusion ball.
For $1<q<\qF$ the constant $c_3$ in the third line of \eqref{eq:floor} depends only on $N,\al,q$, although the time from which the estimate holds may depend on the datum. This allows us in Section~\ref{sec:close} to fix a range of weak absorption coefficients uniformly in the initial datum, then to choose a sufficiently large time for each datum.

How large a bound is needed? Suppose the solution is at least $h$ on a ball of radius $R$. The natural orders of the reaction, fractional diffusion and absorption are $h^p$, $hR^{-\al}$ and $(h/R)^q$, respectively. Equating the first two gives $h=R^{-k}$. At this height the ratio of absorption to reaction is of order
\[
 \frac{(h/R)^q}{h^p}=R^{kp-(k+1)q}
 =R^{(k+1)(\qs(p)-q)}.
\]
Thus for $q>\qs(p)$ the relative cost of absorption decreases as the radius increases. Corollary~\ref{cor:ball} turns this observation into a sufficient condition on a single ball.

For $p<p_0$ a larger height is available. At a fixed positive time, Lemma~\ref{lem:tail} provides a lower bound $cR^{-(N+\alpha)}$ on a ball at distance comparable to $R$ from the origin. Since $k>N+\alpha$, the ratio of this bound to $R^{-k}$ tends to infinity. The new height gives
\[
 \frac{(R^{-(N+\alpha)}/R)^q}{(R^{-(N+\alpha)})^p}
 =R^{(N+\alpha)p-(N+\alpha+1)q}=R^{(N+\alpha+1)(\ql(p)-q)}.
\]
This accounts for the appearance of $\ql$ when $p<p_0$. The two endpoints $(p_0,\qs(p_0))$ and $(\pF,\qF)$ lie in $q>1$ only if $\al>1$. Powers alone do not decide either case. At the intersection, a nontrivial nonnegative global solution would yield a logarithmic gain in the far-field estimate through the time integral of its local mass. Proposition~\ref{prop:tail}(ii) uses this gain to force a finite remaining lifespan. At $(\pF,\qF)$, Proposition~\ref{prop:one}(iii) instead constructs a bounded global supersolution by perturbing the fractional heat kernel.

\subsection{Relation to Souplet's Open Problem 1}
Souplet \cite[pp.~4--5, (1.6) and Open Problem~1]{S} considered the local equation
\[
 z_t-\Delta z=z^p-\lambda|\nabla z|^q,\qquad
 q=\frac{2p}{p+1},\quad z\ge0,\quad x\in\RN,
\]
and asked whether a Fujita exponent exists for small $\lambda>0$. For $p>1+2/N$, comparison with the equation without absorption gives positive global solutions. In the strictly subcritical range we quote the result of Mitidieri and Pohozaev \cite{MP} as stated by Jleli, Samet and Souplet \cite[discussion following (1.7) in the preprint]{JSS}. The latter authors consider nonnegative bounded $C^1$ data with bounded first derivatives. For each fixed $1<p<1+2/N$ and $q=2p/(p+1)$, there is no positive global classical solution if $\lambda>0$ is sufficiently small. The smallness requirement may depend on $p$.

The exponent $q$ in this question is fixed by scaling. Set $z_R(t,x)=R^\kappa z(R^2t,Rx)$. The time derivative, source and absorption scale alike if $\kappa+2=p\kappa=q(\kappa+1)$, whence $\kappa=2/(p-1)$ and $q=2p/(p+1)$. For \eqref{eq:P} the large-time scale is $R^\al$, and the analogous condition is $k+\al=pk=q(k+1)$. Thus
\[
 q=\qs(p)=\frac{\al p}{\al+p-1},\qquad
 \frac{2p}{p+1}-\qs(p)
 =\frac{p(2-\al)(p-1)}{(p+1)(\al+p-1)}>0 .
\]
Thus for $0<\al<2$ the local balance exponent $2p/(p+1)$ lies strictly above $\qs(p)$, so the coefficient threshold in Theorem~\ref{thm:co} does not apply. Imposing $q=2p/(p+1)$ in the mixed equation gives $\qs(p)<q<p<\qU(p)$. Theorems~\ref{thm:large} and~\ref{thm:class} yield universal blow-up for $1<p\le\pF$. For $p>\pF$ smallness in the critical norm yields bounded global solutions, whereas sufficiently large multiples of any nonzero nonnegative test function lead to blow-up.

To preserve the scaling balance between reaction and absorption, one must instead vary $p$ along $q=\qs(p)$. Setting $v(t,x)=u(t,b^{1/\al}x)$ normalizes the fractional diffusion coefficient to one and changes the absorption coefficient to $\mu=b^{-q/\al}$.
On the portion $p_0<p<\pF$ of this curve with $q>1$, Theorem~\ref{thm:co} yields $\calB$ for sufficiently small $\mu$ and $\calS$ for sufficiently large $\mu$. At the endpoint $(\pF,\qF)$ with $\al>1$, Proposition~\ref{prop:one} gives $\calS$ for every $\mu>0$. Choosing a sufficiently small $\mu$ for each subcritical $p$ gives no uniform conclusion as $p$ approaches $\pF$ with $\mu$ fixed.

These results give a mixed-diffusion analogue of the local problem. Although $\qs(p)\to2p/(p+1)$ as $\al\uparrow2$, the proof does not resolve the purely local question. At $\al=2$ the factor $R^{\al-2}$ in \eqref{eq:scale} is identically one. Moreover, the Laplacian vanishes wherever a function vanishes in a neighborhood, so the far-field contribution in Lemma~\ref{lem:tail} disappears. Two further questions are to determine the behavior at $b=b_*$ and to obtain critical estimates uniform as $\al\uparrow2$.

\subsection{Organization of the proof}
Section~\ref{sec:local} establishes local well-posedness and comparison. Section~\ref{sec:small} proves the critical norm estimate above $\pF$. In Section~\ref{sec:trigger} we construct subsolutions on shrinking or expanding balls, starting from a lower bound on a single ball. Section~\ref{sec:strong} gives bounds on every finite time interval under strong absorption.
Section~\ref{sec:lower} determines when every nontrivial solution attains the height required in Section~\ref{sec:trigger}. Section~\ref{sec:barrier} constructs bounded supersolutions for small data. In Section~\ref{sec:close} we use comparison and a bounded concave transformation to prove the coefficient threshold and complete the proofs of the main results.

\section{The linear semigroup and the Cauchy problem}\label{sec:local}
The two parts of the diffusion operator play different roles. At short times the Gaussian factor gives an integrable bound for the gradient of the semigroup. At large times the fractional heat kernel determines both the decay rate and the spatial tail. We establish these estimates before turning to comparison and continuation.

Write $B_R(x_0)=\{x\in\RN:|x-x_0|<R\}$, $B_R=B_R(0)$ and $\norm{g}_r=\norm{g}_{L^r(\RN)}$. We use $D^jg$ for spatial derivatives of order $j$. The positive constants $C,c$ may change from line to line. We write $X\lesssim Y$ if $X\le CY$, and $X\asymp Y$ if both $X\lesssim Y$ and $Y\lesssim X$ hold. Unless otherwise indicated the constants are uniform in the space and time variables and in the scaling parameter under consideration.

We use the convention $\widehat f(\xi)=\int_{\RN} e^{-ix\cdot\xi}f(x)\dd x$. Let $c_{N,\al}>0$ be the normalizing constant for the symbol $|\xi|^\al$. For a bounded twice continuously differentiable function we have
\begin{equation}\label{eq:frac}
 \FracLap f(x)=\frac{c_{N,\al}}2\int_{\RN}
 \frac{2f(x)-f(x+z)-f(x-z)}{|z|^{N+\alpha}}\dd z .
\end{equation}
Set $\omega_{N-1}=|\mathbb S^{N-1}|$ and $\delta_z^2 f(x)=f(x+z)+f(x-z)-2f(x)$. Taylor's formula with integral remainder, applied to $g(t)=f(x+tz)$ at $t=0$ in both directions, gives
\begin{equation}\label{eq:taylor}
 \delta_z^2 f(x)=\int_0^1(1-\tau)z^{\mathsf T}
 \big[D^2f(x+\tau z)+D^2f(x-\tau z)\big]z\dd\tau .
\end{equation}
Since $2\int_0^1(1-\tau)\dd\tau=1$, a bounded Hessian yields $|\delta_z^2 f(x)|\le\min\{\norm{D^2f}_\infty |z|^2,4\norm f_\infty\}$, with the operator norm on matrices. We use these bounds in \eqref{eq:frac} on $|z|\le R$ and $|z|>R$, respectively. Polar coordinates give
\begin{align}
 \int_{|z|\le R}\frac{|z|^2}{|z|^{N+\al}}\dd z
 &=\omega_{N-1}\int_0^R \rho^{1-\al}\dd\rho
 =\frac{\omega_{N-1}}{2-\al}R^{2-\al},\label{eq:intsmall}\\
 \int_{|z|>R}\frac{\dd z}{|z|^{N+\al}}
 &=\omega_{N-1}\int_R^\infty \rho^{-1-\al}\dd\rho
 =\frac{\omega_{N-1}}{\al}R^{-\al}.\label{eq:intlarge}
\end{align}
With $R=1$ both integrals are finite since $0<\al<2$. In particular,
\begin{equation}\label{eq:absfrac}
 \norm{\FracLap f}_\infty\le\frac{c_{N,\al}\omega_{N-1}}2
 \left(\frac{\norm{D^2f}_\infty}{2-\al}+\frac{4\norm f_\infty}{\al}\right).
\end{equation}

To identify the multiplier, take $f$ in the Schwartz class. The estimate $\norm{\delta_z^2f}_1\le\min\{|z|^2\norm{D^2f}_1,4\norm f_1\}$ together with \eqref{eq:intsmall} and \eqref{eq:intlarge} justifies interchanging the Fourier transform and the integral. The two translations have multipliers $e^{iz\cdot\xi}$ and $e^{-iz\cdot\xi}$, whose sum is $2\cos(z\cdot\xi)$. Thus
\[
 \widehat{\FracLap f}(\xi)=c_{N,\al}\widehat f(\xi)\int_{\RN}\frac{1-\cos(z\cdot\xi)}{|z|^{N+\al}}\dd z .
\]
For $\xi\ne0$ choose an orthogonal matrix $Q$ with $Q e_1=\xi/|\xi|$. The substitution $z=Qw/|\xi|$ gives $z\cdot\xi=w_1$ and $\dd z=|\xi|^{-N}\dd w$. The integral becomes $|\xi|^\al\int (1-\cos w_1)|w|^{-(N+\alpha)}\dd w$. By $0\le1-\cos w_1\le\min\{|w|^2/2,2\}$ the constant integral is finite and strictly positive. Taking its reciprocal for $c_{N,\al}$ gives $\widehat{\FracLap f}=|\xi|^\al\widehat f$, also at zero frequency since both sides then vanish.

\subsection{Estimates for the mixed heat kernel}
Let $G_t(x)=(4\pi t)^{-N/2}e^{-|x|^2/(4t)}$ and let $K_t$ have Fourier transform $e^{-t|\xi|^\al}$. Factoring the multiplier of the solution operator for $w_t+\La w=0$ gives
\[
 w(t)=S(t)w(0),\qquad S(t)g=\mathcal P_t*g,\qquad
 \mathcal P_t=G_{at}*K_{bt},\qquad S(0)g=g .
\]
Here $*$ denotes convolution in space. We distinguish the semigroup $S(t)$ from the small-data property $\calS$ defined in Section~\ref{sec:intro}.
\begin{lem}[Two time scales]\label{lem:kernel}
$S(t)$ is a positivity- and mass-preserving convolution semigroup, strongly continuous on $C_0$. For $1\le r\le v\le\infty$ and every integer $j\ge1$ we have
\begin{align}
 \norm{S(t)g}_v&\le C(bt)^{-\frac N\al(\frac1r-\frac1v)}\norm g_r,
 &\norm{D_x^j S(t)g}_v&\le C_j(at)^{-j/2}\norm g_v.\label{eq:sm}\\
 K_t(x)&\asymp t(t^{1/\al}+|x|)^{-(N+\alpha)},
 &|\nabla K_t|&\le Ct^{-1/\al}K_t.\label{eq:stable}
\end{align}
If $g\ge0$, then $|\nabla S(t)g|\le C(bt)^{-1/\al}S(t)g$. Moreover, $K_1$ is strictly decreasing in the radial variable and $|D_x^2K_1(x)|\le C(1+|x|)^{-(N+\alpha+2)}$.
\end{lem}

\begin{proof}
\pstart{Subordination}
We represent $K_t$ as an average of Gaussian kernels at different times. Since the Gaussian multiplier is $e^{-\rho|\xi|^2}$, it suffices to find a positive random variable $Z$ with $\mathbb E e^{-\lambda Z}=e^{-\lambda^{\al/2}}$ and to set $\rho=t^{2/\al}Z$. To construct its law we substitute $y=\lambda r$ and integrate by parts. For $\lambda>0$ this gives
\begin{align*}
 \int_0^\infty (1-e^{-\lambda r})r^{-1-\al/2}\dd r
 &=\lambda^{\al/2}\int_0^\infty (1-e^{-y})y^{-1-\al/2}\dd y\\
 &=\frac{2\lambda^{\al/2}}{\al}
 \left(\left[-(1-e^{-y})y^{-\al/2}\right]_0^\infty+
 \int_0^\infty e^{-y}y^{-\al/2}\dd y\right)\\
 &=\frac{2\Gamma(1-\al/2)}{\al}\lambda^{\al/2}.
\end{align*}
The boundary term is bounded in absolute value by $y^{1-\al/2}$ near zero and by $y^{-\al/2}$ near infinity. Both bounds tend to zero since $0<\al<2$. To recover the exponent $\lambda^{\al/2}$, introduce the finite measures
\[
 \nu_n(\dd r)=\frac{\al}{2\Gamma(1-\al/2)}
 \mathbf1_{[1/n,n]}(r)\,r^{-1-\al/2}\dd r .
\]
Write $\nu_n^{*j}$ for the $j$-fold convolution, $M_n=\nu_n((0,\infty))$ and $\nu_n^{*0}=\delta_0$. The measure $\pi_n=e^{-M_n}\sum_{j=0}^\infty\nu_n^{*j}/j!$ has mass $e^{-M_n}\sum_j M_n^j/j!=1$ and Laplace transform
\begin{align*}
 \int e^{-\lambda r}\pi_n(\dd r)
 &=e^{-M_n}\sum_{j\ge0}\frac{(\int e^{-\lambda r}\nu_n(\dd r))^j}{j!}\\
 &=\exp\left[-\int(1-e^{-\lambda r})\nu_n(\dd r)\right]\longrightarrow e^{-\lambda^{\al/2}}.
\end{align*}

As $n\to\infty$, monotone convergence and the preceding integration by parts give $\int(1-e^{-\lambda r})\nu_n(\dd r)\to\lambda^{\al/2}$. The integral over $0<r<1$ is bounded by $C_{\al}\lambda\int_0^1r^{-\al/2}\dd r=C_{\al}\lambda/(1-\al/2)$, and that over $r\ge1$ by $C_{\al}\int_1^\infty r^{-1-\al/2}\dd r=2C_{\al}/\al$.

The limit is continuous and equal to one at $\lambda=0$. The continuity theorem for Laplace transforms gives a nonnegative random variable $Z$ with $\mathbb E e^{-\lambda Z}=e^{-\lambda^{\al/2}}$. Letting $\lambda\uparrow\infty$ yields $\mathbb P(Z=0)=0$. Since $\widehat G_\rho=e^{-\rho|\xi|^2}$,
\[
 \widehat{\mathbb E G_{t^{2/\al} Z}}(\xi)
 =\mathbb E e^{-t^{2/\al} Z|\xi|^2}=e^{-t|\xi|^{\al}} .
\]
Also $\int\mathbb E G_{t^{2/\al}Z}=\mathbb E\int G_{t^{2/\al}Z}=1$. Hence $K_t$ is a strictly positive probability density and
\begin{equation}\label{eq:scalK}
 K_t(x)=\mathbb E G_{t^{2/\al}Z}(x)=t^{-N/\al}K_1(t^{-1/\al}x).
\end{equation}
It follows that $\widehat{\mathcal P_t}=e^{-t(a|\xi|^2+b|\xi|^\al)}$, so $\mathcal P_t*\mathcal P_r=\mathcal P_{t+r}$ and $\int\mathcal P_t=1$. For each $\delta>0$ at least one of the two convolution variables has length greater than $\delta/2$ whenever their sum has length greater than $\delta$. Consequently,
\begin{equation}\label{eq:concentr}
 \int_{|x|>\delta}\mathcal P_t(x)\dd x
 \le \int_{|y|>\delta/(2\sqrt{at})}G_1(y)\dd y+
 \int_{|y|>\delta/[2(bt)^{1/\al}]}K_1(y)\dd y\longrightarrow0 .
\end{equation}

For $g\in L^1$ we have
\[
 \int_{\RN}\!\!\int_{\RN}\mathcal P_t(y)|g(x-y)|\dd x\dd y
 =\norm g_1\int_{\RN}\mathcal P_t(y)\dd y=\norm g_1 .
\]
Thus Fubini's theorem gives $\int S(t)g=\int g$. For $g\ge0$ the convolution is nonnegative. If $g\in C_0$ and either $x_n\to x$ or $|x_n|\to\infty$, then $g(x_n-y)$ tends to $g(x-y)$ or to zero, respectively. The integrable majorant $\norm g_\infty\mathcal P_t(y)$ gives $S(t)g\in C_0$. We also have the contraction estimate $\norm{S(t)g}_\infty\le\norm g_\infty$.

For $g\in C_0$ set $\omega_g(\delta)=\sup_{|h|\le\delta}\norm{g(\cdot-h)-g}_\infty$. Splitting the integral for the difference between the convolution and $g$ at distance $\delta$ yields $\norm{S(t)g-g}_\infty\le\omega_g(\delta)+2\norm g_\infty\int_{|x|>\delta}\mathcal P_t$. Letting first $t\downarrow0$ and then $\delta\downarrow0$ proves strong continuity at zero. For $t>0$ and $0<h<t$ the semigroup law gives
\[
 \norm{S(t+h)g-S(t)g}_\infty\le\norm{S(h)g-g}_\infty,\qquad
 \norm{S(t)g-S(t-h)g}_\infty\le\norm{S(h)g-g}_\infty .
\]
Letting $h\downarrow0$ proves two-sided continuity at positive times.

\stage{Lower bound}
We estimate the probability that $Z$ lies in $[\delta u,Mu]$ and then take $u=|x|^2$. On this event the factor $e^{-|x|^2/(4Z)}$ is bounded below independently of $x$. For $u\ge1$ the concavity of $v\mapsto 1-e^{-v}$ on $[0,1]$ and the inequality $1-e^{-v}\le v$ imply
\[
 (1-e^{-1})u^{-\al/2}\le\mathbb E(1-e^{-Z/u})=1-e^{-u^{-\al/2}}\le u^{-\al/2}.
\]
On $Z\ge u$ the integrand is at least $1-e^{-1}$. Thus $\mathbb P(Z\ge u)\le C_{\al}u^{-\al/2}$, and enlarging $C_{\al}$ gives the same estimate for $0<u<1$. Using $\min(Z,\delta u)=\int_0^{\delta u}\mathbf1_{\{Z>r\}}\dd r$, we obtain
\begin{align*}
 \mathbb E[(1-e^{-Z/u})\mathbf1_{\{Z<\delta u\}}]
 &\le\frac1u\int_0^{\delta u}C_{\al} r^{-\al/2}\dd r
 =\frac{C_{\al}}{1-\al/2}\delta^{1-\al/2}u^{-\al/2},\\
 \mathbb E[(1-e^{-Z/u})\mathbf1_{\{Z>Mu\}}]&\le C_{\al} M^{-\al/2}u^{-\al/2}.
\end{align*}
Choose $0<\delta<1<M$ so that the two coefficients add up to at most $(1-e^{-1})/2$. As the integrand on the remaining interval is at most one, $\mathbb P(\delta u\le Z\le Mu)\ge c_{\al} u^{-\al/2}$. Taking $u=|x|^2\ge1$ gives
\[
 K_1(x)\ge (4\pi Mu)^{-N/2}e^{-1/(4\delta)}
 \mathbb P(\delta u\le Z\le Mu)\ge c u^{-(N+\alpha)/2}=c|x|^{-(N+\alpha)}.
\]

\stage{Upper bound}
Again let $u=|x|^2\ge1$. On $Z\ge u$ the Gaussian kernel is bounded by $(4\pi u)^{-N/2}$, so the contribution to the expectation is at most $(4\pi u)^{-N/2}C_{\al}u^{-\al/2}$. On the events $E_j=\{2^{-j-1}u\le Z<2^{-j}u\}$, $j\ge0$, we have
\begin{align*}
 \mathbb E[G_Z(x)\mathbf1_{E_j}]
 &\le (4\pi 2^{-j-1}u)^{-N/2}e^{-2^j/4}\mathbb P(Z\ge2^{-j-1}u)\\
 &\le C u^{-(N+\alpha)/2}2^{(j+1)(N+\alpha)/2}e^{-2^j/4}.
\end{align*}
The ratio of consecutive coefficients is $2^{(N+\alpha)/2}e^{-2^j/4}\to0$, so the series converges.

For $|x|\le1$ we use $G_Z(x)\le(4\pi Z)^{-N/2}$. To bound the expectation, recall the Gamma integral $\Gamma(\rho)z^{-\rho}=\int_0^\infty\lambda^{\rho-1}e^{-\lambda z}\dd\lambda$, obtained by setting $v=\lambda z$. With $z=Z$ the integrand is nonnegative, and Tonelli's theorem allows us to take the expectation first.

For $\rho>0$ put $w=\lambda^{\al/2}$. Then $\lambda=w^{2/\al}$ and $\lambda^{\rho-1}\dd\lambda=(2/\al)w^{2\rho/\al-1}\dd w$, whence
\begin{equation}\label{eq:negmom}
 \mathbb E Z^{-\rho}
 =\frac1{\Gamma(\rho)}\int_0^\infty\lambda^{\rho-1}e^{-\lambda^{\al/2}}\dd\lambda
 =\frac{2\Gamma(2\rho/\al)}{\al\,\Gamma(\rho)}<\infty .
\end{equation}
For $|x|\le1$ the upper bound is therefore $(4\pi)^{-N/2}\mathbb E Z^{-N/2}$. For the lower bound take $u=1$ and use the event $\delta\le Z\le M$ from the preceding argument. This proves $K_1(x)\asymp(1+|x|)^{-(N+\alpha)}$. By \eqref{eq:scalK},
\[
 K_t(x)\asymp t^{-N/\al}(1+t^{-1/\al}|x|)^{-(N+\alpha)}
 =t^{-N/\al+(N+\alpha)/\al}(t^{1/\al}+|x|)^{-(N+\alpha)}
 =\frac{t}{(t^{1/\al}+|x|)^{N+\alpha}}.
\]

The same negative moments of $Z$ justify differentiation under the expectation. Indeed, for every integer $j\ge0$ we have $D^jG_\rho(x)=\rho^{-(N+j)/2}(D^jG_1)(x/\sqrt\rho)$. Since $D^jG_1$ is bounded, $\sup_x|D^jG_Z(x)|\le C_j Z^{-(N+j)/2}$. The right-hand side is integrable by \eqref{eq:negmom}. Bounding each difference quotient by the next derivative now permits successive applications of dominated convergence.

\stage{Derivatives and convolution estimates}
To compare kernels in different dimensions, use a superscript $(m)$ for the kernel on $\mathbb R^m$. The Gaussian formula gives
\[
 \partial_rG_\rho^{(m)}=-rG_\rho^{(m)}/(2\rho),\qquad
 G_\rho^{(m+2)}=(4\pi\rho)^{-1}G_\rho^{(m)}.
\]
The local bounds from \eqref{eq:negmom} allow differentiation under the expectation, yielding
\begin{align*}
 (K_1^{(m)})'(r)&=-2\pi r K_1^{(m+2)}(r),\\
 \partial_{ij}K_1^{(N)}(x)
 &=-2\pi\delta_{ij}K_1^{(N+2)}(r)+4\pi^2x_ix_jK_1^{(N+4)}(r).
\end{align*}
The first derivative is strictly negative for $r>0$, and $|\nabla K_1|/K_1\le Cr(1+r)^{-(N+\alpha+2)}/(1+r)^{-(N+\alpha)}\le C$. The second formula gives the bound $C[(1+r)^{-(N+\alpha+2)}+r^2(1+r)^{-(N+\alpha+4)}]$. Differentiation of \eqref{eq:scalK} introduces a factor $t^{-1/\al}$. Thus for $g\ge0$ we obtain
\[
 |\nabla S(t)g|\le G_{at}*|\nabla K_{bt}|*g
 \le C(bt)^{-1/\al}G_{at}*K_{bt}*g .
\]
Finally choose $l$ with $1+1/v=1/l+1/r$. By \eqref{eq:scalK} we have $\norm{K_{bt}}_l=(bt)^{-N(1-1/l)/\al}\norm{K_1}_l$, with $1-1/l=1/r-1/v$. For the Gaussian, $D^jG_{at}(x)=(at)^{-(N+j)/2}(D^jG_1)(x/\sqrt{at})$ and $D^jG_1$ is a polynomial times a Gaussian. Applying Young's convolution inequality twice gives
\begin{align*}
 \norm{S(t)g}_v&\le\norm{G_{at}}_1\norm{K_{bt}}_l\norm g_r,\\
 \norm{D^j S(t)g}_v&\le\norm{D^jG_{at}}_1\norm{K_{bt}}_1\norm g_v
 =(at)^{-j/2}\norm{D^jG_1}_1\norm g_v.
\end{align*}
This includes $l=\infty$, for which the scaling identity follows by taking the supremum. This proves \eqref{eq:sm}.

In the first estimate, for finite $l$ the change of variables contributes $(bt)^{N/\al}$ to the integral of the $l$th power, while the kernel contributes $(bt)^{-Nl/\al}$. In the second estimate all derivatives fall on the Gaussian and the Jacobian contributes $(at)^{N/2}$. For $j=1$ the resulting singularity is integrable, since $\int_0^h(az)^{-1/2}\dd z=2\sqrt{h/a}$. The bound $(bz)^{-1/\al}$ alone would give a divergent integral for $\al\le1$.
\end{proof}

\begin{lem}[Algebraic weights]\label{lem:weight}
Let $N<m\le N+\alpha$, $V_m(x)=(1+|x|^2)^{-m/2}$ and $W=V_{N+\alpha}$. Then $|D^j V_m|\le C(1+|x|)^{-m-j}$ for $j=0,1,2$, and
\begin{equation}\label{eq:weight}
 |\FracLap V_m(x)|\le C\big((1+|x|)^{-m-\al}+(1+|x|)^{-(N+\alpha)}\big).
\end{equation}
The same fractional estimate holds for every function satisfying these three derivative bounds. In particular $|\La W|\le CW$.
\end{lem}
\begin{proof}
\pstart{Derivative bounds}
Write $r=|x|$. Differentiation gives
\begin{align}
 \partial_i V_m
 &= -\frac m2(1+r^2)^{-m/2-1}\,2x_i
 =-m x_i(1+r^2)^{-(m+2)/2},\label{eq:vi}\\
 \partial_{ij} V_m
 &=-m\delta_{ij}(1+r^2)^{-(m+2)/2}
 +m(m+2)x_ix_j(1+r^2)^{-(m+4)/2}.\label{eq:vij}
\end{align}
Here $\delta_{ij}$ is the Kronecker delta. In \eqref{eq:vi} use $|x_i|\le (1+r^2)^{1/2}$ and in \eqref{eq:vij} use $|x_ix_j|\le1+r^2$ to obtain
\[
 |\partial_i V_m|\le m(1+r^2)^{-(m+1)/2},\qquad
 |\partial_{ij} V_m|\le m(m+3)(1+r^2)^{-(m+2)/2}.
\]
Since $(1+r)^2/2\le1+r^2\le(1+r)^2$, summing over components gives $|D^j V_m(x)|\le C_{N,m}(1+r)^{-m-j}$ for $j=0,1,2$. Taking the trace in \eqref{eq:vij} also yields
\begin{equation}\label{eq:vtrace}
 \Delta V_m=-mN(1+r^2)^{-(m+2)/2}
 +m(m+2)r^2(1+r^2)^{-(m+4)/2}.
\end{equation}

\stage{Splitting the singular integral}
Suppose $|x|=r\ge2$. If $|z|<r/2$, the line segment joining $x-z$ to $x+z$ stays at distance at least $r/2$ from the origin. The decay of the Hessian then controls the Taylor remainder. If $|z|\ge r/2$, the point $x-z$ may be close to the origin. We instead use the bound $|z|^{-(N+\alpha)}\le(2/r)^{N+\alpha}$ and the $L^1$ norm of the function. Let $f\in C^2$ satisfy $|D^j f(x)|\le B(1+|x|)^{-m-j}$ for $0\le j\le2$. Since $m>N$,
\begin{equation}\label{eq:L1weight}
 \norm f_1\le B\omega_{N-1}\left(\int_0^1\rho^{N-1}\dd\rho+
 \int_1^\infty\rho^{N-1-m}\dd\rho\right)
 =B\omega_{N-1}\left(\frac1N+\frac1{m-N}\right).
\end{equation}
Splitting \eqref{eq:frac} accordingly and estimating the three terms separately in the outer integral gives
\begin{equation}\label{eq:split}
 \frac{2}{c_{N,\al}}|\FracLap f(x)|\le I_1+I_2+I_3^++I_3^-,
\end{equation}
where
\[
 I_1=\int_{|z|<r/2}\frac{|\delta_z^2 f(x)|}{|z|^{N+\alpha}}\dd z,\quad
 I_2=2|f(x)|\int_{|z|\ge r/2}\frac{\dd z}{|z|^{N+\alpha}},\quad
 I_3^\pm=\int_{|z|\ge r/2}\frac{|f(x\pm z)|}{|z|^{N+\alpha}}\dd z.
\]

\stage{Small increments}
For $0\le\tau\le1$ and $|z|<r/2$ we have $|x\pm\tau z|\ge r-\tau|z|\ge r/2$. Hence \eqref{eq:taylor} gives
\[
 |\delta_z^2 f(x)|\le 2B(1+r/2)^{-m-2}|z|^2\int_0^1(1-\tau)\dd\tau
 \le 2^{m+2} B r^{-m-2}|z|^2 .
\]
Taking $R=r/2$ in \eqref{eq:intsmall} yields
\begin{equation}\label{eq:wi1}
 I_1\le 2^{m+2}B r^{-m-2}\frac{\omega_{N-1}}{2-\al}(r/2)^{2-\al}
 =\frac{2^{m+\al}B\omega_{N-1}}{2-\al}r^{-m-\al}.
\end{equation}

\stage{Large increments}
For the untranslated term, \eqref{eq:intlarge} gives
\begin{equation}\label{eq:wi2}
 I_2\le2B r^{-m}\frac{\omega_{N-1}}\al(r/2)^{-\al}
 =\frac{2^{1+\al}B\omega_{N-1}}\al r^{-m-\al}.
\end{equation}
For the translated terms one cannot assume $|x\pm z|\gtrsim r$, since $z$ may be close to $\mp x$. We use $|z|^{-(N+\alpha)}\le(2/r)^{N+\alpha}$ and change variables to $y=x\pm z$, obtaining
\begin{equation}\label{eq:wi3}
 I_3^\pm\le (2/r)^{N+\alpha}\int_{\{|y-x|\ge r/2\}}|f(y)|\dd y
 \le 2^{N+\alpha} r^{-(N+\alpha)}\norm f_1
 \le C(N,m,\al)B r^{-(N+\alpha)}.
\end{equation}
The last step uses \eqref{eq:L1weight}. Substituting \eqref{eq:wi1}, \eqref{eq:wi2} and \eqref{eq:wi3} into \eqref{eq:split} and using $1+r\le 3r/2$ gives the right-hand side of \eqref{eq:weight} multiplied by $B$. For $r<2$, estimate \eqref{eq:absfrac} yields $|\FracLap f|\le C B$. Since $(1+r)^{-(N+\alpha)}\ge3^{-(N+\alpha)}$, the same bound follows in this case. This proves the assertion for general weights and in particular for $f=V_m$.

For $m<N+\alpha$ the two terms divided by $V_m$ are $O((1+r)^{-\al})$ and $O((1+r)^{m-N-\alpha})$. Both tend to zero. When $m=N+\alpha$ we obtain only boundedness. This distinction is essential in the choice of profile in Proposition~\ref{prop:one}.

Take $m=N+\alpha$. By \eqref{eq:vtrace} and \eqref{eq:weight},
\[
 |\La W|\le C\big(a(1+r)^{-(N+\alpha+2)}+b(1+r)^{-(N+2\alpha)}+b(1+r)^{-(N+\alpha)}\big)
 \le C_W W.
\]
Here we used $(1+r)^{-(N+\alpha)}\le W(x)$.
\end{proof}

\stage{The generator identity}
To differentiate the integral equations below in time, we record an identity for $S(t)$ that also holds when $a=0$. For $\phi\in C_c^\infty(\RN)$, Fourier transformation gives
\[
 S(t)\phi-\phi=-\int_0^t S(\tau)\La\phi\dd\tau ,
 \qquad e^{-t\lambda}-1=-\lambda\int_0^t e^{-\tau\lambda}\dd\tau ,
 \quad\lambda=a|\xi|^2+b|\xi|^\al .
\]
Suppose $f$ and its first two derivatives belong to $C_0$. Choose $\chi\in C_c^\infty$ with $0\le\chi\le1$ and $\chi=1$ on $B_1$. Put $\chi_R(x)=\chi(x/R)$. For $j=0,1,2$ the product rule and $\norm{D^j\chi_R}_\infty\le C_jR^{-j}$ yield
\[
 \norm{D^j(f-\chi_R f)}_\infty
 \le\sup_{|x|\ge R}|D^j f(x)|
   +C\sum_{i=1}^j R^{-i}\norm{D^{j-i} f}_\infty\longrightarrow0.
\]
For fixed $R$ convolve with a nonnegative smooth function supported in $B_\eta$, denoted by $\varrho_\eta$ and normalized by $\int\varrho_\eta=1$. For $g=D^j(\chi_R f)$ we have $\norm{\varrho_\eta*g-g}_\infty\le\sup_{|y|\le\eta}\norm{g(\cdot-y)-g}_\infty\to0$ by uniform continuity of $g$. Thus smooth compactly supported functions approximate $f$ uniformly together with the first two derivatives. The estimate \eqref{eq:absfrac} controls the fractional term, and the contraction bound $\norm{S(t)}_{\infty\to\infty}\le1$ allows passage to the limit in the time integral. This gives the first identity below. Since $\La f\in C_0$, strong continuity makes $\tau\mapsto S(\tau)\La f$ continuous in $C_0$. Differentiating the first identity therefore gives the second.
\begin{equation}\label{eq:gen}
 S(t)f-f=-\int_0^tS(\tau)\La f\dd\tau,\qquad
 \partial_t S(t)f=-S(t)\La f .
\end{equation}

\subsection{Local solutions, comparison and continuation}
To include both the equation without absorption and the normalization used in Section~\ref{sec:trigger}, we allow an absorption coefficient $\mu\ge0$ and consider
\begin{equation}\label{eq:general}
 u_t+\La u=f(u)-\mu|\nabla u|^q,\qquad
 f(z)=(z_+)^p\ \text{or}\ |z|^p .
\end{equation}
Here $z_+=\max\{z,0\}$ and $z_-=\max\{-z,0\}$. Both choices agree on $z\ge0$, where they equal $z^p$. We specify $f$ on the negative half-line because a comparison function can change sign. In particular, Proposition~\ref{prop:log} uses the positive-part extension. Set $C_0^1=\{g\in C^1(\RN):g,\nabla g\in C_0\}$ with norm $\norm{g}_\infty+\norm{\nabla g}_\infty$.

\begin{defn}\label{def:sol}
A function $u$ is a solution with initial value $u_0$ on $[0,T)$ if $u(0)=u_0$, $u\in C([0,T),C_0)$ and $u\in C((0,T),C_0^1)$. For positive times the derivatives $u_t$, $\nabla u$ and $D^2u$ are continuous and $u$ satisfies \eqref{eq:general} pointwise. Its second spatial derivatives are bounded on every strip $[\delta,T']\times\RN$ with $0<\delta<T'<T$. We also require that for $0\le r<t<T$,
\begin{equation}\label{eq:duh}
 u(t)=S(t-r)u(r)+\int_r^t S(t-\tau)
 \big[f(u(\tau))-\mu|\nabla u(\tau)|^q\big]\dd\tau .
\end{equation}
We write $u(t)$ for the function $x\mapsto u(t,x)$. For $r=0$ and $\mu>0$, the integral involving the gradient means $\lim_{\delta\downarrow0}\int_\delta^t S(t-\tau)|\nabla u(\tau)|^q\dd\tau$, with convergence in $C_0$. For $\mu=0$ we omit that term.
\end{defn}
Let $u$ be a solution on $[0,T)$. If a solution $\widetilde u$ on $[0,T')$ with $T'>T$ satisfies $\widetilde u(t)=u(t)$ for $0\le t<T$, we call $\widetilde u$ an extension of $u$. A solution admitting no extension is maximal. We denote its interval by $[0,\Tmax)$. At time $r<\Tmax$ the remaining lifespan is $\Tmax-r$.
\begin{prop}[Well-posedness and the blow-up alternative]\label{prop:local}
For each $u_0\in C_0$, problem \eqref{eq:general} has a unique maximal solution. If $u_0\le v_0$, then $u(t)\le v(t)$ throughout their common interval of existence. If $\Tmax<\infty$, then $\lim_{t\uparrow\Tmax}\norm{u(t)}_\infty=\infty$. Moreover, if $|u|\le M$ on $[r,t]\times\RN$ and $L=pM^{p-1}$, then
\begin{align}
 \norm{\nabla u(t)}_\infty&\le e^{L(t-r)}\norm{\nabla u(r)}_\infty
 \quad (u(r)\in C_0^1),\label{eq:trans}\\
 \norm{\nabla u(t)}_\infty&\le (2/a)^{1/2}M e^{L(t-r)}(t-r)^{-1/2}.\label{eq:Bern}
\end{align}
\end{prop}

Before proving Proposition~\ref{prop:local}, we isolate the comparison argument. It will also apply to constants, sign-changing subsolutions and functions satisfying the differential inequality only inside a ball. Write
\[
 \mathcal R_f[w]=w_t+\La w+\mu|\nabla w|^q-f(w).
\]
\begin{lem}[Comparison on the whole space and on subdomains]\label{lem:cmp}
Let $0\le r<T'$ and let $\Omega$ be either $\RN$ or a bounded open set. Suppose that $w,v$ are bounded and continuous on $[r,T']\times\RN$ and satisfy
\[
 w(r,\cdot)\le v(r,\cdot),\qquad
 \limsup_{|x|\to\infty}\ \sup_{r\le t\le T'}\big(w(t,x)-v(t,x)\big)\le0 .
\]
If $\Omega\ne\RN$, assume also that $w\le v$ on $[r,T']\times(\RN\setminus\Omega)$.
In $(r,T']\times\Omega$, suppose that both functions are $C^{1,2}$, that their fractional Laplacians exist and that $\mathcal R_f[w]\le0\le\mathcal R_f[v]$. Then $w\le v$ on $[r,T']\times\RN$.

Finitely many time subdivisions are allowed, with left derivatives at right endpoints. At points where $w(t,\cdot)-v(t,\cdot)$ cannot have a positive local maximum, the differentiability and differential inequality assumptions may be dropped.
\end{lem}
\begin{proof}
Let $L$ be a Lipschitz constant for $f$ on a bounded interval containing the ranges of both functions. Fix $\delta>0$ and put $Z=e^{-(L+\delta)(t-r)}(w-v)$. If $Z$ is positive somewhere, the uniform condition at infinity confines its positive maximum to a compact cylinder. The initial and exterior ordering imply that a maximizing point $(t_*,x_*)$ satisfies $t_*>r$ and $x_*\in\Omega$. At fixed $t_*$ the exponential is a positive constant. Thus $w-v$ also has a positive spatial maximum at this point, which excludes any exceptional point in the statement.

There $\partial_t Z\ge0$ (using the left derivative at the endpoint), $\nabla Z=0$ and $\Delta Z\le0$. For every $z\in\RN$,
$2Z(t_*,x_*)-Z(t_*,x_*+z)-Z(t_*,x_*-z)\ge0$, so \eqref{eq:frac} gives $\FracLap Z\ge0$. This step uses ordering on the entire exterior. Ordering on $\partial\Omega$ alone would not suffice. Since $\nabla w=\nabla v$, the absorption terms cancel upon subtraction, giving
\[
 0\le(\partial_t+\La)Z
 \le e^{-(L+\delta)(t_*-r)}(f(w)-f(v))-(L+\delta)Z
 \le-\delta Z<0.
\]
This contradiction proves the claim. For piecewise smooth time dependence, compare on each open time interval up to its right endpoint and pass the ordering to the next interval by continuity.
\end{proof}

The condition at infinity is automatic for continuous paths in $C_0$. The image of a compact time interval is compact in $C_0$. For each $\epsilon>0$ choose a finite $\epsilon$-net of time slices. All members of the net are smaller than $\epsilon$ in absolute value outside a common ball. Hence every time slice has absolute value below $2\epsilon$ outside that ball.
A direct iteration with data in $C_0$ encounters a singularity at the initial time. Indeed, the bound $\norm{\nabla S(t)u_0}_\infty\le Ct^{-1/2}\norm{u_0}_\infty$ yields a majorant of order $Ct^{-q/2}$ for the absorption term, which is not integrable for $q\ge2$. We first construct solutions for data in $C_0^1$. An estimate of the lifespan in terms of the initial supremum norm alone will then allow us to approximate general data on a common interval.

\begin{proof}[Proof of Proposition~\ref{prop:local}]
\pstart{Local construction for differentiable data}
Suppose first that $u_0\in C_0^1$. Put $X_T=C([0,T],C_0^1)$ with norm $\norm u_{X_T}=\sup_{[0,T]}(\norm u_\infty+\norm{\nabla u}_\infty)$. Let $K=2\norm{u_0}_{C_0^1}+1$ and $F(u)=f(u)-\mu|\nabla u|^q$. By the fundamental theorem of calculus, for $|z|,|w|\le K$,
\[
 \big||z|^q-|w|^q\big|
 =\left|\int_0^1 q|w+\tau(z-w)|^{q-2}(w+\tau(z-w))\cdot(z-w)\dd\tau\right|
 \le qK^{q-1}|z-w|.
\]
The derivative at the zero vector is understood to be zero. On $[-K,K]$ we have $|f'|\le pK^{p-1}$. Thus on the closed ball of radius $K$, any two elements $u,v$ satisfy
\begin{align*}
 \sup_{[0,T]}\norm{F(u)}_\infty&\le K^p+\mu K^q=:C_K,\\
 \sup_{[0,T]}\norm{F(u)-F(v)}_\infty&\le (pK^{p-1}+\mu qK^{q-1})\norm{u-v}_{X_T}=:L_K\norm{u-v}_{X_T}.
\end{align*}
Define $\mathcal T u$ by the right-hand side of \eqref{eq:duh} with $r=0$. Since $\nabla S(t)u_0=S(t)\nabla u_0$, the initial term has $X_T$ norm at most $\norm{u_0}_{C_0^1}$. The time integral of the bounds in \eqref{eq:sm} is
\[
 J(T):=\int_0^T[1+C_1(ah)^{-1/2}]\dd h=T+2C_1a^{-1/2}\sqrt T.
\]
For continuity of the differentiated convolution, first omit $0<t-\tau<\delta$ and use strong continuity on the remaining interval. The error tends to zero uniformly since $J(\delta)C_K\to0$. We obtain
\[
 \norm{\mathcal T u}_{X_T}\le\norm{u_0}_{C_0^1}+J(T)C_K,\qquad
 \norm{\mathcal T u-\mathcal T v}_{X_T}\le J(T)L_K\norm{u-v}_{X_T}.
\]
Choose $T$ so that $J(T)C_K\le K/2$ and $J(T)L_K\le1/2$. The map is a contraction of the closed ball into itself. Banach's fixed point theorem gives a local mild solution. For data satisfying $\norm{u_0}_{C_0^1}\le B$ we may take $K=2B+1$. Thus a common existence time $T_B$ is obtained by making $J(T_B)$ sufficiently small.

\stage{Change of initial time and extension}
Restarting at time $r$ means shifting the time origin to $r$ and solving the same problem with initial datum $u(r,\cdot)$. We distinguish the identity on the original interval from the construction of an extension.

Fix $0<r<t$. Applying $S(t-r)$ to the integral representation of $u(r)$ and using the semigroup law gives
\begin{align*}
 S(t-r)u(r)
 &= S(t-r)S(r)u_0+\int_0^r S(t-r)S(r-z)F(u(z))\dd z\\
 &= S(t)u_0+\int_0^r S(t-z)F(u(z))\dd z .
\end{align*}
Since $F(u)$ is bounded on this compact time interval and $S(t-r)$ is a bounded linear operator, we may pass it under the integral. Subtraction from the formula for $u(t)$ cancels the integral over $[0,r]$ and gives \eqref{eq:duh}. With $U(\tau,x)=u(r+\tau,x)$ and $z=r+\sigma$ we obtain
\[
 U(\tau)=S(\tau)u(r)+\int_0^\tau S(\tau-\sigma)F(U(\sigma))\dd\sigma,\qquad U(0)=u(r).
\]
All dependence on the evolution up to time $r$ is therefore contained in $u(r)$. In derivative estimates we may start at a positive time and avoid a possible singularity at $t=0$.

Now suppose that the solution is defined on $[0,T_*)$ and that $\norm{u(r)}_{C_0^1}\le B$. Starting with $u(r)$, the construction on $[0,T_B]$ gives a solution $U_r$. On the overlap we have $U_r(\tau)=u(r+\tau)$. Indeed, on any compact subinterval of the overlap the two solutions have a common $C_0^1$ bound. Partition this subinterval into pieces of length $h$ with $J(h)L_K<1$ and use the contraction estimate successively. If $r+T_B>T_*$, we can use $U_r(t-r)$ after time $r$ and thereby extend the solution beyond $T_*$. What matters here is that $T_B$ is uniform in all $r$ satisfying the same norm bound.

\stage{Regularity for positive times}
Fix $0<\delta<T_1$ such that the solution exists on $[0,T_1]$. Write $[g]_\beta=\sup_{x\ne y}|g(x)-g(y)|/|x-y|^\beta$. By \eqref{eq:sm},
\begin{align*}
 |\nabla S(h)g(x)-\nabla S(h)g(y)|
 &\le C\norm g_\infty\min\{h^{-1/2},h^{-1}|x-y|\}\\
 &\le C\norm g_\infty h^{-(1+\beta)/2}|x-y|^\beta .
\end{align*}
The second line follows from $\min\{U,V\}\le U^{1-\beta}V^\beta$ for $0<\beta<1$. For $t\in[\delta,T_1]$ take the initial time in \eqref{eq:duh} to be $r=\delta/2$. Since $t-r\ge\delta/2$, the differentiated initial term is uniformly bounded. With $B=\sup_{[\delta/2,T_1]}\norm{F(u)}_\infty$ we obtain
\begin{equation}\label{eq:holder1}
 [\nabla u(t)]_\beta
 \le C(\delta/2)^{-(1+\beta)/2}\norm{u(\delta/2)}_\infty+
 CB\,\frac{2T_1^{(1-\beta)/2}}{1-\beta}.
\end{equation}
For $|x-y|\le1$ use the bound $\norm{\nabla u}_\infty|x-y|$, and for $|x-y|>1$ use $2\norm u_\infty$. This gives $[u]_\beta\le\norm{\nabla u}_\infty+2\norm u_\infty$. On a strip where $\norm u_\infty+\norm{\nabla u}_\infty\le K$, we therefore have
\[
 [F(u)]_\beta\le pK^{p-1}[u]_\beta+\mu qK^{q-1}[\nabla u]_\beta .
\]
The preceding estimates control both terms. Any positive H\"{o}lder exponent $\beta$ suffices because the cancellation used below comes from the Gaussian factor.

To differentiate twice under the time integral, set $v_h=K_{bh}*g$. Positivity and unit mass imply $[v_h]_\beta\le[g]_\beta$. For $j=2,3$ the integral of $D^jG_{ah}$ vanishes, so
\begin{align}
 D^jS(h)g(x)
 &=\int D^jG_{ah}(z)\,[v_h(x-z)-v_h(x)]\dd z,\notag\\
 \norm{D^jS(h)g}_\infty
 &\le[g]_\beta(ah)^{(\beta-j)/2}
 \int |D^jG_1(y)|\,|y|^\beta\dd y.\label{eq:holder2}
\end{align}
Since $\int_0^\ell h^{-1+\beta/2}\dd h=2\ell^{\beta/2}/\beta$, the second derivatives can be passed under the integral. Fix $0<\beta'<\beta$. Use \eqref{eq:holder2} with $j=2$ at both endpoints and integrate the estimate for $j=3$ along the segment joining them. This gives
\begin{align*}
 |D^2 S(h)g(x)-D^2 S(h)g(y)|
 &\le C[g]_\beta\min\{h^{-1+\beta/2},h^{(\beta-3)/2}|x-y|\}\\
 &\le C[g]_\beta h^{(\beta-2)(1-\beta')/2+(\beta-3)\beta'/2}|x-y|^{\beta'} .
\end{align*}
The resulting power of time is $-1+(\beta-\beta')/2$. Dividing by $|x-y|^{\beta'}$ and taking the supremum over $x\ne y$ yields a H\"{o}lder estimate for the Hessian. Since this time integral starts at $\delta/2$, we first apply \eqref{eq:holder1} on $[\delta/2,T_1]$ with initial time $\delta/4$. Omitting $0<h<\eta$ gives an error $O(\eta^{\beta/2})$, so $D^2u$ is continuous with values in $C_0$ on compact positive time intervals.

More precisely, the errors in the supremum norm and in the H\"{o}lder seminorm of order $\beta'$ are bounded, respectively, by
\[
 C\int_0^\eta h^{-1+\beta/2}\dd h=\frac{2C}{\beta}\eta^{\beta/2},\qquad
 C\int_0^\eta h^{-1+(\beta-\beta')/2}\dd h
 =\frac{2C}{\beta-\beta'}\eta^{(\beta-\beta')/2}.
\]
Thus we need $0<\beta'<\beta$. On the truncated interval the kernel derivatives are nonsingular. We may differentiate there and pass to the uniform limit.

By the semigroup law and \eqref{eq:gen}, for $h>0$ we have
\begin{equation}\label{eq:dt}
 \frac{u(t+h)-u(t)}h
 =-\frac1h\int_0^h S(z)\La u(t)\dd z+
 \frac1h\int_0^h S(h-z)F(u(t+z))\dd z .
\end{equation}
The first term differs from $-\La u(t)$ in norm by at most $\sup_{z\le h}\norm{(S(z)-I)\La u(t)}_\infty$. The corresponding error for $F(u(t))$ in the second term is at most
\[
 \sup_{0\le z\le h}\norm{F(u(t+z))-F(u(t))}_\infty
 +\sup_{0\le z\le h}\norm{(S(z)-I)F(u(t))}_\infty .
\]
These errors vanish by strong continuity of the semigroup and continuity in time. For the left difference quotient use \eqref{eq:dt} with $t-h$ in place of $t$, and apply \eqref{eq:absfrac} to see that $\La u(t-h)\to\La u(t)$. Thus $u_t=F(u)-\La u$ is continuous for positive times.

We also need to differentiate the equation in space. Put $H(z)=\mu|z|^q$. Then
\[
 \partial_iF(u)=f'(u)\partial_i u-DH(\nabla u)\cdot\nabla\partial_i u .
\]
On bounded sets the map $z\mapsto |z|^{r-2}z$ is H\"{o}lder continuous for $1<r<2$ with exponent $r-1$. Indeed, if $|z-w|\ge\max(|z|,|w|)/2$, use $|z|^{r-1}+|w|^{r-1}\le 2^r|z-w|^{r-1}$. Otherwise the segment stays at distance at least $\max(|z|,|w|)/2$ from zero, and integrating the derivative along the segment yields the bound $C\max(|z|,|w|)^{r-2}|z-w|\le C|z-w|^{r-1}$. For $r\ge2$ the derivative is bounded on bounded sets. Since taking the positive part is Lipschitz, the same argument covers both choices of the reaction. Applying these estimates to $\partial_iF$ and using $[gh]_\eta\le\norm g_\infty[h]_\eta+\norm h_\infty[g]_\eta$ gives, for $0<\eta<\min\{\beta',p-1,q-1\}$, a uniform spatial H\"{o}lder bound of order $\eta$ on every interior time strip. Differentiating the integral equation starting at any positive time $r$ gives
\[
 \partial_i u(t)=S(t-r)\partial_i u(r)+
 \int_r^t S(t-z)\partial_iF(u(z))\dd z .
\]
Apply \eqref{eq:holder2} and \eqref{eq:dt} to $\partial_i F$ and $\partial_i u$, respectively. Using $\int_0^1 h^{-1+\eta/2}\dd h=2/\eta$, we obtain $\partial_i u\in C^{1,2}$ and $(\partial_t+\La)\partial_i u=\partial_iF$.

\stage{Comparison and translations}
Lemma~\ref{lem:cmp} yields order preservation. For a quantitative bound, let $u,v$ be two solutions of the same equation, take $L$ to be a Lipschitz constant for $f$ on a bounded interval containing both ranges, and put $D_0=\norm{u(r)-v(r)}_\infty$. If the maximum of $e^{-(L+\delta)(t-r)}(u-v)$ exceeded $D_0$, it would occur at $t>r$. The positive maximum argument in the lemma would give the same contradiction. Interchanging $u,v$ and letting $\delta\downarrow0$ gives
\begin{equation}\label{eq:comp}
 \norm{u(t)-v(t)}_\infty\le e^{L(t-r)}\norm{u(r)-v(r)}_\infty .
\end{equation}
Fix a unit vector $e$. The translate $v(t,x)=u(t,x+he)$ solves the same equation, so
\[
 \left|\frac{u(t,x+he)-u(t,x)}h\right|
 \le e^{L(t-r)}\sup_y\left|\int_0^1 \partial_e u(r,y+\tau he)\dd\tau\right|
 \le e^{L(t-r)}\norm{\nabla u(r)}_\infty .
\]
Letting $h\to0$ and taking the supremum over $x,e$ gives \eqref{eq:trans}.

Suppose the solution for smooth data exists on $[0,T_*)$ and satisfies $\norm{u(t)}_\infty\le M$, where $T_*<\infty$. Fix $0<r<T_*$. By \eqref{eq:trans},
\[
 \sup_{r\le t<T_*}\norm{u(t)}_{C_0^1}
 \le M+e^{pM^{p-1}(T_*-r)}\norm{\nabla u(r)}_\infty=:B .
\]
Thus every $t_0\in[r,T_*)$ admits a local solution of duration at least $T_B$. Choosing $T_*-t_0<T_B$ and gluing as above extends the solution beyond $T_*$.

To obtain a lifespan independent of the initial gradient, assume $\norm{u_0}_\infty\le M_0$ with $M_0>0$. The constant $-M_0$ satisfies $0\le f(-M_0)$ and is a subsolution. The solution of $y'=y^p$ with $y(0)=M_0$ defines a spatially constant supersolution $y$. Since $(y^{1-p})'=1-p$, comparison gives
\begin{equation}\label{eq:lifespan}
 -M_0\le u(t,x)\le [M_0^{1-p}-(p-1)t]^{-1/(p-1)}
 \le 2^{1/(p-1)}M_0\quad\left(t\le\frac{M_0^{1-p}}{2(p-1)}\right).
\end{equation}
If the maximal time were at most $M_0^{1-p}/[2(p-1)]$, the bound \eqref{eq:lifespan} would hold throughout the interval of existence. The preceding continuation argument would give a contradiction. This proves the asserted common lifespan for the approximating $C_0^1$ data.

\stage{A gradient estimate independent of the initial gradient}
Let $H(z)=\mu|z|^q$ and $\mathcal B=\partial_t+\La+DH(\nabla u)\cdot\nabla$. Since $DH(z)\cdot z=qH(z)$, we have $\mathcal B u=f(u)+(q-1)H(\nabla u)\ge0$. For a smooth function $g$ we use $\Delta(g^2)=2g\Delta g+2|\nabla g|^2$. In the nonlocal part we first exclude $|x-y|<\eta$. The difference of the numerators is
\[
 g(x)^2-g(y)^2-2g(x)(g(x)-g(y))=-(g(x)-g(y))^2 .
\]
Near the diagonal the squared difference is at most $\norm{\nabla g}_\infty^2|x-y|^2$. By \eqref{eq:intsmall} we may let $\eta\downarrow0$ to obtain
\[
 \La(g^2)-2g\La g
 =-2a|\nabla g|^2-bc_{N,\al}\int_{\RN}
 \frac{(g(x)-g(y))^2}{|x-y|^{N+\alpha}}\dd y .
\]
For $u_i=\partial_i u$, the differentiated equation gives $\mathcal B u_i=f'(u)u_i$. We also have $\mathcal B(M-u)=-f(u)-(q-1)H(\nabla u)\le0$. The time derivative and drift obey the product rule, and hence
\begin{align*}
 \mathcal B|\nabla u|^2&\le 2\sum_i u_i\mathcal B u_i-2a\sum_i|\nabla u_i|^2
 \le 2L|\nabla u|^2,\\
 \mathcal B(M-u)^2&\le 2(M-u)\mathcal B(M-u)-2a|\nabla u|^2
 \le-2a|\nabla u|^2 .
\end{align*}

We multiply $|\nabla u|^2$ by a factor vanishing at $r$ to eliminate the initial gradient. The exponential cancels $2L$. Differentiating $t-r$ produces $+|\nabla u|^2$, which must be absorbed by the negative term from $(M-u)^2$. The coefficient $1/(2a)$ makes these two contributions cancel at $t=r$. For $r=0$ we may first start at $r+\epsilon$ and then let $\epsilon\downarrow0$.

Set $\rho=t-r$ and $F=\rho e^{-2L\rho}|\nabla u|^2+(M-u)^2/(2a)$. The preceding inequalities give
\[
 \mathcal BF\le \left[(1-2L\rho)e^{-2L\rho}+2L\rho e^{-2L\rho}-1\right]|\nabla u|^2
 =(e^{-2L\rho}-1)|\nabla u|^2\le0.
\]
Initially $F(r)\le(2M)^2/(2a)=2M^2/a$, and the limit at spatial infinity is $M^2/(2a)$. If $F-\delta\rho$ attained a maximum greater than $2M^2/a$, the drift would vanish there and the maximum principle would give $0\le\mathcal B(F-\delta\rho)\le-\delta$. Letting $\delta\downarrow0$ yields $\rho e^{-2L\rho}|\nabla u|^2\le2M^2/a$. Taking square roots proves \eqref{eq:Bern}.

\stage{Approximation and continuation}
Choose $u_{0,n}\in C_c^\infty$ converging uniformly to $u_0$, and fix $M_0>\sup_n\norm{u_{0,n}}_\infty$. On the common interval given by \eqref{eq:lifespan}, denoted by $[0,T]$, take $M=2^{1/(p-1)}M_0$. Then \eqref{eq:comp} yields
\[
 \sup_{[0,T]}\norm{u_n-u_m}_\infty
 \le e^{pM^{p-1}T}\norm{u_{0,n}-u_{0,m}}_\infty\longrightarrow0 .
\]
Estimate \eqref{eq:Bern} yields a bound for the gradients on $[\delta/2,T]$ that is independent of $n$. Applying \eqref{eq:holder1} on this strip gives $\sup_{n,t\in[\delta,T]}[\nabla u_n(t)]_\beta\le C_\delta$.

Indeed, for $t\ge\delta/2$ we may take $L=pM^{p-1}$ and use
\[
 \norm{\nabla u_n(t)}_\infty\le (2/a)^{1/2}M e^{LT}(\delta/2)^{-1/2}=:K_\delta,\qquad
 \norm{F(u_n(t))}_\infty\le M^p+\mu K_\delta^q .
\]
Thus \eqref{eq:holder1} requires a bound on the nonlinearity only on $[\delta/2,T]$ and is independent of the initial gradients.

For $g=u_n-u_m$ the fundamental theorem of calculus along a unit direction $e$ gives
\[
 \left|\partial_e g(x)-\frac{g(x+he)-g(x)}h\right|
 \le\frac1h\int_0^h[\nabla g]_\beta z^\beta\dd z
 =\frac{h^\beta}{1+\beta}[\nabla g]_\beta .
\]
Hence $\sup_{[\delta,T]}\norm{\nabla g}_\infty\le 2h^{-1}\sup_{[\delta,T]}\norm g_\infty+2C_\delta h^\beta/(1+\beta)$. Letting first $m,n\to\infty$ and then $h\downarrow0$ shows that $\nabla u_n$ converges uniformly on $[\delta,T]\times\RN$. Denote the limit by $V$ and that of $u_n$ by $u$. For any unit vector $e$ consider
\[
 u_n(t,x+he)-u_n(t,x)=\int_0^h\nabla u_n(t,x+ze)\cdot e\dd z.
\]
Pass to the limit, divide by $h$ and let $h\to0$. It follows that $\partial_e u=V\cdot e$, so $V=\nabla u$. Thus $F(u_n)$ converges uniformly to $F(u)$ on this strip. For $r>0$ choose $\delta\le r$ and pass to the limit in \eqref{eq:duh}. The regularity argument above gives all positive-time derivatives required by Definition~\ref{def:sol}.

To include the initial time, rewrite the integral equation for $0<r<t$ as
\[
 \mu\int_r^t S(t-z)|\nabla u(z)|^q\dd z
 =S(t-r)u(r)-u(t)+\int_r^t S(t-z)f(u(z))\dd z .
\]
The first term differs from $S(t)u_0$ in norm by at most $\norm{u(r)-u_0}_\infty+\norm{(I-S(r))u_0}_\infty$, and the omitted reaction integral has norm at most $rM^p$. Hence for $\mu>0$ the gradient convolution converges in the sense of Definition~\ref{def:sol}. For $\mu=0$ the term is absent. Uniqueness follows from Lemma~\ref{lem:cmp}.
To recover \eqref{eq:Bern} for any prescribed bound $|u|\le M$ on $[r,t]\times\RN$, take $0<\eta<t-r$. The limiting solution has the required regularity on $[r+\eta,t]$. Repeating the gradient estimate there with $L=pM^{p-1}$ yields
\[
 \norm{\nabla u(t)}_\infty
 \le (2/a)^{1/2} M e^{L(t-r-\eta)}(t-r-\eta)^{-1/2}.
\]
Letting $\eta\downarrow0$ gives \eqref{eq:Bern} even when $r=0$. In particular $M$ need not be a common bound for the approximating sequence.

For the initial trace, the triangle inequality gives
\[
 \norm{u(t)-u_0}_\infty
 \le\norm{u-u_n}_{C([0,T],C_0)}
 +\norm{u_n(t)-u_{0,n}}_\infty+\norm{u_{0,n}-u_0}_\infty .
\]
First take $n$ large in the first and third terms and then let $t\downarrow0$ in the second. This proves continuity at the initial time. Uniqueness allows us to join all local solutions with the same datum. The right endpoint of the union is $\Tmax$.

To prove the blow-up alternative, suppose $\Tmax<\infty$ and assume that along a sequence $t_j\uparrow\Tmax$ we have $\norm{u(t_j)}_\infty\le M_1$ for some $M_1$. Apply the existence result for $C_0$ data to $u(t_j)$ with $M_0=M_1+1$. By \eqref{eq:lifespan} all these solutions exist for at least the time
\[
 \tau_*=\frac{(M_1+1)^{1-p}}{2(p-1)}>0 .
\]
The time $\tau_*$ is independent of $j$ and requires no uniform bound on $\norm{\nabla u(t_j)}_\infty$. Choose $j$ with $\Tmax-t_j<\tau_*$. By uniqueness in \eqref{eq:comp} the two solutions coincide on $[t_j,\Tmax)$, providing an extension up to $t_j+\tau_*>\Tmax$. This contradicts maximality.
\end{proof}

For \eqref{eq:P} we have $f(0)=0$. Comparison with zero therefore gives nonnegativity for data $u_0\ge0$, that is, $u(t)\ge0$. It follows that $|u|^p=(u_+)^p=u^p$. Strict positivity for nontrivial solutions will follow from Lemma~\ref{lem:floor}.

\section{Small data above the Fujita exponent}\label{sec:small}
\begin{prop}[A critical norm criterion]\label{prop:critical}
Let $p>\pF$. There exists $\eta_0=\eta_0(N,\al,p,a,b)>0$ such that for every $\mu\ge0$, $q>1$ and $u_0\in C_0$ with $u_0^+\in L^{r_c}$ and $\norm{u_0^+}_{r_c}\le\eta_0$, the solution of \eqref{eq:general} is global and uniformly bounded. No smallness assumption on the negative part is required.
\end{prop}

The exponent $r_c$ is critical for the large-scale fractional scaling. For $g_R(x)=R^kg(Rx)$ and $1\le r<\infty$, the substitution $y=Rx$ yields
\[
 \norm{g_R}_r^r=R^{kr-N}\norm g_r^r,\qquad
 \norm{g_R}_r=R^{k-N/r}\norm g_r .
\]
The norm is invariant precisely for $r=N/k=r_c$. However, in the normalized equation the local diffusivity changes from $A$ to $AR^{\al-2}$ by \eqref{eq:scale}. This dilation is therefore not a symmetry at fixed coefficients.

We apply Weissler's critical space method \cite{W} to the equation without absorption. Kumar and Torebek \cite[Remark~1.3(ii)]{KT} already cover arbitrary positive diffusivities. Taking the solution without absorption starting from $u_0^+$ as a supersolution reduces the smallness requirement to an estimate of the reaction convolution. This gives a single threshold $\eta_0$ for all $\mu,q$.
\begin{proof}
\pstart{Integrability of the comparison solution}
Set $v_0=u_0^+$ and solve $v_t+\La v=v^p$ up to its maximal time $T_v$. For finite $r\ge r_c$ we have $\int|v_0|^r\le\norm{v_0}_\infty^{r-r_c}\int |v_0|^{r_c}$. Fix $T<T_v$ and set $M=\sup_{0\le t\le T}\norm{v(t)}_\infty$. For $z,w\in C_0(\RN)$ with $\max\{\norm z_\infty,\norm w_\infty\}\le H$, the mean value theorem gives the pointwise estimate
\[
 |(z_+)^p-(w_+)^p|\le pH^{p-1}|z-w|.
\]
Since $\norm{\mathcal P_t}_1=1$, the difference of the reaction convolutions has norm in $C([0,h],L^r)$ at most $hpH^{p-1}\sup_{[0,h]}\norm{z-w}_r$, with the same estimate in the uniform norm. Thus the local contraction works in $C_0\cap L^r$ with the sum norm. Strong continuity on $L^r$ follows from $\norm{S(t)g-g}_r\le\int\mathcal P_t(y)\norm{g(\cdot-y)-g}_r\dd y$, continuity of translations and \eqref{eq:concentr}. Moreover,
\begin{align*}
 \norm{v(t)}_r&\le\norm{v_0}_r+\int_0^t\norm{v(\tau)^p}_r\dd\tau\\
 &\le\norm{v_0}_r+M^{p-1}\int_0^t\norm{v(\tau)}_r\dd\tau
 \le\norm{v_0}_r e^{M^{p-1}t}.
\end{align*}
The last inequality is Gronwall's. On $[0,T]$ the solution in the intersection agrees in $C_0$ with $v$ for as long as both exist. Its sum norm is bounded by $M+\norm{v_0}_r e^{M^{p-1}T}$. This bound fixes the radius and hence a positive time step in the contraction argument. Finitely many steps cover $[0,T]$, which proves $v\in C([0,T],L^r)$.
\stage{The critical time weight}
We choose the spatial exponent $r$ and the time weight $\beta$ as in the case $a=b=1$ of \cite[preprint, Theorem~1.2(iii) and (3.15)]{KT}. For arbitrary $a,b>0$ only the constants in \eqref{eq:sm} change. Take
\[
 \max\{p,r_c\}<r<pr_c,\qquad
 \beta=\frac N\al\left(\frac1{r_c}-\frac1r\right),\quad
 \gamma=\frac{N(p-1)}{\al r}=\frac{r_c}r.
\]
Since $p>1+\al/N$, we have $r_c>1$ and hence $pr_c>\max\{p,r_c\}$. Substitution of $r_c=N(p-1)/\al$ gives
\[
 (p-1)\beta=1-r_c/r=1-\gamma,\qquad
 1-p\beta=\frac{p\gamma-1}{p-1}>0,\qquad 0<\gamma<1 .
\]
Here $p\gamma>1$ follows from $r<pr_c$ and $\gamma<1$ from $r>r_c$. For $v^p$ we have $r/p>1$ and $\norm{v^p}_{r/p}=(\int|v|^r)^{p/r}=\norm v_r^p$. Thus \eqref{eq:sm} gives
\begin{align}
 \norm{S(t)v_0}_r&\le C t^{-\beta}\norm{v_0}_{r_c},\notag\\
 \norm{S(t-\tau)v(\tau)^p}_r
 &\le C(t-\tau)^{-\frac N\al(\frac p r-\frac1r)}\norm{v(\tau)}_r^p
 =C(t-\tau)^{-\gamma}\norm{v(\tau)}_r^p.\label{eq:criticalmap}
\end{align}
Set $X_T=\sup_{0<t\le T}t^\beta\norm{v(t)}_r$. By \eqref{eq:duh} and \eqref{eq:criticalmap},
\[
 t^\beta\norm{v(t)}_r\le C\norm{v_0}_{r_c}
 +CX_T^p\,t^\beta\int_0^t(t-\tau)^{-\gamma}\tau^{-p\beta}\dd\tau.
\]
The substitution $\tau=tz$ yields
\begin{align*}
 t^\beta\int_0^t(t-\tau)^{-\gamma}\tau^{-p\beta}\dd\tau
 &=t^{1-\gamma-(p-1)\beta}\int_0^1(1-z)^{-\gamma}z^{-p\beta}\dd z\\
 &=\mathrm B(1-p\beta,1-\gamma)<\infty .
\end{align*}

Here $\mathrm B(a,b)=\int_0^1 z^{a-1}(1-z)^{b-1}\dd z$ is the beta function. On $(0,1/2)$ the integral is bounded by $2^\gamma(1/2)^{1-p\beta}/(1-p\beta)$ and on $(1/2,1)$ by $2^{p\beta}(1/2)^{1-\gamma}/(1-\gamma)$. These estimates control the singularities at the initial and final times, respectively. At $p=\pF$ one has $r_c=1$ and would need $p<r<p$, so this argument stops precisely at the Fujita exponent.

Taking the supremum over $0<t\le T$ and setting $m=C\norm{v_0}_{r_c}$, we find
\[
 X_T\le m+C_1X_T^p .
\]
Since $p>1$, this inequality also holds for all sufficiently large numbers. To deduce an upper bound we use the continuity of $X_T$. Put $g(t)=t^\beta\norm{v(t)}_r$. Continuity of $v$ in $L^r$ and the fact that $\beta>0$ allow us to set $g(0)=0$. For $0\le T_1<T_2<T_v$ we have
\[
 0\le X_{T_2}-X_{T_1}\le\sup_{T_1\le t\le T_2}|g(t)-g(T_1)| .
\]
The right-hand side tends to zero locally uniformly as $T_2-T_1\to0$. Thus $X_T$ is continuous and $X_0=0$. If $m=0$, uniqueness gives $v=0$. Otherwise choose $m<(2^p C_1)^{-1/(p-1)}$. At a first time when $X_T$ reaches $2m$ we would have $2m\le m+C_12^p m^p<2m$, a contradiction. Hence
\begin{equation}\label{eq:critbound}
 \norm{v(t)}_r\le 2m t^{-\beta},\qquad 0<t<T_v .
\end{equation}

The same convolution bound underlies a direct fixed point argument. If $\mathcal T$ denotes the Duhamel map without absorption, H\"{o}lder's inequality with $1/(r/p)=(p-1)/r+1/r$ gives, on the ball where $\norm z_X=\sup_{t>0} t^\beta\norm{z(t)}_r$ is at most $H$,
\[
 \norm{z_+^p-w_+^p}_{r/p}\le p(\norm z_r^{p-1}+\norm w_r^{p-1})\norm{z-w}_r
 \le 2pH^{p-1}t^{-p\beta}\norm{z-w}_X .
\]
Integration against the same time kernel yields $\norm{\mathcal T z-\mathcal T w}_X\le 2pC_1H^{p-1}\norm{z-w}_X$. A direct construction would require $H$ small enough to give a contraction. Here \eqref{eq:critbound} is an a priori estimate on the given local solution. To apply Proposition~\ref{prop:local} we still need a supremum bound.

\stage{Passage to the supremum norm}
Set $\delta=(\al/N-(p-1)/r)/2>0$, $1/l_j=\max\{1/r-j\delta,0\}$ and $J=\lceil1/(r\delta)\rceil$, so that $l_0=r$ and $l_J=\infty$. Choose $0<t_0<T_v$ and $h>0$, and put $t_j=t_0+jh$ with $t_J<T_v$. By \eqref{eq:critbound} we may take $B_0=2mt_0^{-\beta}$, so that $\norm{v(t)}_{l_0}\le B_0$ for $t\ge t_0$ within the lifespan. If $t_{j+1}\le t<T_v$, then $t-h\ge t_j$. Starting at $t-h$ and substituting $z=t-\tau$ gives
\[
 v(t)=S(h)v(t-h)+\int_0^h S(z)v(t-z)^p\dd z .
\]
Thus only times after $t_j$ enter, and we can use the previous bound at every step. Put
\[
 \eta_j=\frac N\al\left(\frac1{l_j}-\frac1{l_{j+1}}\right),\quad
 \sigma_j=\frac N\al\left(\frac p{l_j}-\frac1{l_{j+1}}\right)
 \le\frac N\al\left(\frac{p-1}{r}+\delta\right)=1-\frac{N\delta}\al<1 .
\]
If $\norm{v(t)}_{l_j}\le B_j$ on $t_j\le t<T_v$, then by \eqref{eq:sm},
\begin{align*}
 \norm{v(t)}_{l_{j+1}}
 &\le Ch^{-\eta_j}B_j+C\int_0^h z^{-\sigma_j}\norm{v(t-z)}_{l_j}^p\dd z\\
 &\le Ch^{-\eta_j}B_j+\frac{Ch^{1-\sigma_j}}{1-\sigma_j}B_j^p=:B_{j+1}<\infty .
\end{align*}

At the last step $1/l_J=0$ and $1/l_{J-1}\le\delta$, so the increment in reciprocal exponents is still at most $\delta$. At every step $l_j/p\ge r/p>1$, as required for Young's inequality applied to $v^p$. For fixed $h$ the constant $B_{j+1}$ depends on $B_j$ and the step size but is independent of $t$. We therefore obtain a bound on the entire final time interval.

If $T_v<\infty$, take $t_0=T_v/4$ and $h=T_v/(4J)$. Then $t_J=T_v/2$ and $\sup_{[T_v/2,T_v)}\norm v_\infty\le B_J$, contradicting Proposition~\ref{prop:local}. Thus $T_v=\infty$. Taking $t_0=1/2,h=1/(2J)$ yields a bound on $[1,\infty)$, while continuity gives the bound on $[0,1]$.

Finally $v_t+\La v-f(v)+\mu|\nabla v|^q=\mu|\nabla v|^q\ge0$, and the constant $-\norm{u_0^-}_\infty$ is a subsolution. Lemma~\ref{lem:cmp} gives $-\norm{u_0^-}_\infty\le u\le v$. Hence $u$ is global and uniformly bounded. The smallness assumption comes solely from the estimates for $v$.
\end{proof}

\section{Blow-up and grow-up from lower bounds on balls}\label{sec:trigger}
We seek a lower bound on one ball that forces either blow-up or grow-up. Two changes of scale are useful. The first normalizes the fractional diffusivity, while the second identifies the height at which reaction balances fractional diffusion on a ball of a given radius. For $\rho>0$ and $g_\rho(x)=g(\rho x)$, substituting $w=\rho z$ into \eqref{eq:frac} gives
\begin{align}
 \FracLap g_\rho(x)
 &=\frac{c_{N,\al}}2\int\frac{2g(\rho x)-g(\rho x+w)-g(\rho x-w)}
 {\rho^{-(N+\alpha)}|w|^{N+\alpha}}\rho^{-N}\dd w
 =\rho^\al(\FracLap g)(\rho x).\label{eq:fractscale}
\end{align}
In Sections~\ref{sec:trigger}--\ref{sec:close} set $v(t,x)=u(t,b^{1/\al}x)$. At $X=b^{1/\al}x$ we have $\Delta_X u=b^{-2/\al}\Delta_x v$, $b(-\Delta_X)^{\al/2}u=(-\Delta_x)^{\al/2}v$ and $|\nabla_Xu|^q=b^{-q/\al}|\nabla_xv|^q$, where subscripts indicate the spatial variables. Substitution into \eqref{eq:P} gives
\begin{equation}\label{eq:N}
 v_t+\A v=v^p-\mu|\nabla v|^q,\qquad
 \A=-A\Delta+\FracLap,\qquad A=ab^{-2/\al},\quad\mu=b^{-q/\al}.
\end{equation}
This transformation preserves time and the supremum norm. It takes $\eps\varphi(x)$ to $\eps\varphi(b^{1/\al}x)$, which still has a fixed smooth compactly supported profile. The inverse transformation has the same property. Thus both $\calB$ and $\calS$ can be tested on \eqref{eq:N}. Now set $v_R(t,x)=R^kv(R^\al t,Rx)$. Evaluating the quantities on the right at $(R^\al t,Rx)$, we find
\begin{align*}
 (v_R)_t&=R^{k+\al}v_t,&
 \Delta v_R&=R^{k+2}\Delta v,&
 \FracLap v_R&=R^{k+\al}\FracLap v,\\
 v_R^p&=R^{kp}v^p,&
 |\nabla v_R|^q&=R^{q(k+1)}|\nabla v|^q.
\end{align*}
Multiply \eqref{eq:N} by $R^{k+\al}$ and use $k(p-1)=\al$ and $(k+\al)/(k+1)=\al p/(\al+p-1)$. This gives $(v_R)_t-A_R\Delta v_R+\FracLap v_R=v_R^p-\mu_R|\nabla v_R|^q$, where
\begin{equation}\label{eq:scale}
 A_R=AR^{\al-2},\qquad \mu_R=\mu R^{e},\qquad
 e=\al-q-k(q-1)=(k+1)(\qs(p)-q).
\end{equation}
We check the integral condition at the initial time in Definition~\ref{def:sol}. Write $D_Rg(x)=R^kg(Rx)$ and denote the linear semigroup in \eqref{eq:N} by $S_A(t)$. Its multiplier is $e^{-t(A|\xi|^2+|\xi|^\al)}$.
Since $R^\al(A|\xi/R|^2+|\xi/R|^\al)=A_R|\xi|^2+|\xi|^\al$, the identity $\widehat{D_Rg}(\xi)=R^{k-N}\widehat g(\xi/R)$ first gives on Schwartz functions, and then by density on $C_0$,
\[
 S_{A_R}(t)D_R=D_R S_A(R^\al t).
\]
For $0<r<t$ apply $D_R$ to the integral formula between $R^\al r$ and $R^\al t$ and set the original integration variable equal to $R^\al s$. Since $R^\al D_R(v^p)=(D_Rv)^p$ and $R^\al D_R(|\nabla v|^q)=R^e|\nabla D_Rv|^q$, we obtain
\[
 \begin{aligned}
 v_R(t)&=S_{A_R}(t-r)v_R(r)\\
 &\quad+\int_r^t S_{A_R}(t-s)
       \big[v_R(s)^p-\mu_R|\nabla v_R(s)|^q\big]\dd s .
 \end{aligned}
\]
For each fixed $R$, $\norm{D_Rg}_\infty=R^k\norm g_\infty$, so $D_R$ commutes with limits in $C_0$. Passing to $r\downarrow0$ preserves the improper limit of the gradient convolution. The inverse dilation uses $1/R$, giving a bijection of the two solution classes. For the preceding normalization $P_b g(x)=g(b^{1/\al}x)$ the same multiplier calculation gives $S_A(t)P_b=P_b S(t)$. Since $P_b$ is an isometry, the argument at the initial time also applies to this change of variables.
For a profile of height $h$ and radius $R$ the reaction has size $h^p$, while the fractional diffusion has size $hR^{-\al}$. Their ratio $h^{p-1}R^\al=(R^kh)^{p-1}$ suggests using the scaled height $R^kh$. The next two lemmas account for the remaining diffusion and absorption terms. After translation in time and space the lower bound takes the form
\begin{equation}\label{eq:ball}
 v(0,x)\ge h_0>0\quad (x\in B_{R_0}).
\end{equation}

The value $h_0$ need not be the best lower bound. Indeed, if $v(t_0,x)\ge h_0$ on $B_{R_0}(x_0)$, put $\widetilde v(t,y)=v(t_0+t,x_0+y)$. Ordinary derivatives commute with translations. Evaluating the two translated values in the fractional integral at $x_0+y\pm z$ gives $\FracLap\widetilde v(t,y)=(\FracLap v)(t_0+t,x_0+y)$. Hence $\widetilde v$ solves the same equation with lifespan $\Tmax-t_0$. We can therefore apply either lemma to $\widetilde v$, even for a ball far from the origin at a positive time.

In both constructions we set $w=h(t)\Phi(y)$, $y=x/R(t)$ with $h(0)=h_0$ and $R(0)=R_0$. The fixed profile $\Phi$ satisfies $\Phi(0)=1$ and $0\le\Phi\le1$ and vanishes outside $B_1$. Thus $h(t)$ is the central height and $R(t)$ the radius of the supporting ball. The chain rule gives $y_t=-(R'/R)y$, $\nabla_x w=(h/R)\nabla\Phi$ and $\Delta_x w=hR^{-2}\Delta\Phi$. Substituting $w$ into \eqref{eq:N}, we denote the left-hand side minus the right-hand side by $\mathcal R[w]$. By \eqref{eq:fractscale},
\begin{equation}\label{eq:residual}
 \begin{aligned}
 \mathcal R[w]&:=w_t+\A w+\mu|\nabla w|^q-w^p\\
 &=h'\Phi-h\frac{R'}R\,y\cdot\nabla\Phi-AhR^{-2}\Delta\Phi
 +hR^{-\al}\FracLap\Phi+\mu h^qR^{-q}|\nabla\Phi|^q-h^p\Phi^p .
 \end{aligned}
\end{equation}
We shall choose $h$ and $R$ so that $\mathcal R[w]\le0$. The bounds and support of $\Phi$ ensure that \eqref{eq:ball} implies $w(0)\le v(0)$.

\subsection{Shrinking balls}
\begin{lem}[Blow-up on a shrinking ball]\label{lem:shrink}
If $1<q<p$, there exist $\eps_0,\lambda>0$ depending only on $N,\al,p,q$ such that whenever \eqref{eq:ball} and
\begin{equation}\label{eq:shrcond}
 Ah_0^{1-p}R_0^{-2}+h_0^{1-p}R_0^{-\al}
 +\mu h_0^{q-p}R_0^{-q}\le\eps_0
\end{equation}
hold, the remaining lifespan is at most $h_0^{1-p}/[\lambda(p-1)]$.
\end{lem}

We prescribe the height by $h'=\lambda h^p$. With fixed radius, at points where $\Phi>0$ the ratio of the time derivative to the reaction is $\lambda\Phi^{1-p}$. This ratio diverges at the edge of the support for every positive $\lambda$. Choosing $R'<0$ introduces a term of favorable sign. In \eqref{eq:residual} the term $-h(R'/R)y\cdot\nabla\Phi$ is nonpositive for a radially decreasing profile and will control both the increase in height and the absorption near the boundary.
\begin{proof}
Take $m=3$. The profile estimates below hold for every integer $m>2$. With $r=|y|$ and $\Phi(y)=(1-r^2)_+^m$, differentiation in the unit ball gives
\begin{align*}
 \partial_i\Phi&=-2my_i(1-r^2)^{m-1},\\
 \partial_{ij}\Phi&=-2m\delta_{ij}(1-r^2)^{m-1}
 +4m(m-1)y_iy_j(1-r^2)^{m-2}.
\end{align*}
These derivatives vanish as $r\uparrow1$, so the extension by zero belongs to $C_c^2$. Taking the trace and computing the length of the gradient gives
\begin{align}
 \Delta\Phi&=2m(1-r^2)^{m-2}\big[(2m-2+N)r^2-N\big],\label{eq:Lphi}\\
 |\nabla\Phi|&=2mr(1-r^2)^{m-1},\qquad y\cdot\nabla\Phi=-r|\nabla\Phi|.\label{eq:gphi}
\end{align}
If $|y|=1$, then $\Phi(y)=0$. Changing variables in each translated term of \eqref{eq:frac} and using $|y-z|\le3/2$ on $B_{1/2}$, we obtain
\[
 \FracLap\Phi(y)=-c_{N,\al}\int\frac{\Phi(z)}{|z-y|^{N+\alpha}}\dd z
 \le-c_{N,\al}(3/2)^{-(N+\alpha)}(3/4)^m|B_{1/2}|=:-2c_0<0.
\]
The integrable bounds in \eqref{eq:taylor}--\eqref{eq:intlarge} and dominated convergence imply continuity of $\FracLap\Phi$. By compactness of the sphere we can choose $r_0<1$ such that on $r_0\le r\le1$ we have $\FracLap\Phi\le-c_0$. Increasing $r_0$ so that $r_0^2\ge N/(2m-2+N)$, we also have by \eqref{eq:Lphi} that $\Delta\Phi\ge0$. For $r>1$ all local derivatives of $\Phi$ vanish, and both translated terms in the nonlocal integral are nonpositive.

\stage{Choice of contraction rate}
As $h$ increases, contraction amplifies the spatial factors. To make $h^{1-p}R^{-2}$ and $h^{q-p}R^{-q}$ decrease with $h$ when $R$ is proportional to $h^{-\delta}$, we need $1-p+2\delta<0$ and $q-p+q\delta<0$, respectively. Since $\al<2$, the first inequality also gives $1-p+\al\delta<0$.

Choose $0<\delta<\min\{(p-q)/q,(p-1)/2\}$ and set
\[
 w=h(t)\Phi(y),\quad y=x/R(t),\quad
 h'=\lambda h^p,\quad h(0)=h_0,\quad R=R_0(h/h_0)^{-\delta}.
\]
Then $R'/R=-\delta h'/h=-\delta\lambda h^{p-1}$. The first two terms in \eqref{eq:residual} sum to $\lambda h^p(\Phi+\delta y\cdot\nabla\Phi)$. Dividing by $h^p>0$, we reduce the subsolution inequality to
\begin{equation}\label{eq:shr}
 \lambda(\Phi+\delta y\cdot\nabla\Phi)
 -Ah^{1-p}R^{-2}\Delta\Phi+h^{1-p}R^{-\al}\FracLap\Phi
 +\mu h^{q-p}R^{-q}|\nabla\Phi|^q\le\Phi^p.
\end{equation}
To estimate the coefficients, set $z=h/h_0\ge1$. We have
\begin{align*}
 Ah^{1-p}R^{-2}&=Ah_0^{1-p}R_0^{-2}z^{1-p+2\delta},\\
 h^{1-p}R^{-\al}&=h_0^{1-p}R_0^{-\al}z^{1-p+\al\delta},\\
 \mu h^{q-p}R^{-q}&=\mu h_0^{q-p}R_0^{-q}z^{q-p+q\delta}.
\end{align*}
Since $\al\delta<2\delta<p-1$ and $q\delta<p-q$, their sum never exceeds the left-hand side of \eqref{eq:shrcond}. Increase $r_0$ further to ensure $r_0^2\ge1/(1+m\delta)$. By \eqref{eq:gphi}, on $r_0\le r<1$,
\[
 \Phi+\delta y\cdot\nabla\Phi
 =|\nabla\Phi|\left(\frac{1-r^2}{2mr}-\delta r\right)
 \le -\frac{\delta r_0}2|\nabla\Phi|.
\]

Indeed, $r_0^2\ge(1+m\delta)^{-1}$ is equivalent to $1-r_0^2\le m\delta r_0^2$. Thus $1-r^2\le m\delta r^2$. Division by $2mr$ gives the bound $\delta r/2$ used above. At $r=1$ we use the derivatives of the zero extension directly, without dividing by $|\nabla\Phi|$.

In the inner ball $r\le r_0$ we have $\Phi^p\ge L_0=(1-r_0^2)^{mp}>0$. Put $C_1=1+\delta\norm{\nabla\Phi}_\infty$ and $C_2=1+\norm{\Delta\Phi}_\infty+\norm{\FracLap\Phi}_\infty+\norm{\nabla\Phi}_\infty^q$. Choose $\lambda\le L_0/(2C_1)$ and then $\eps_0$ so that
\[
 C_2\eps_0\le L_0/2,\qquad
 \eps_0\norm{\nabla\Phi}_\infty^{q-1}\le\lambda\delta r_0/2 .
\]
The left-hand side of \eqref{eq:shr} in the inner ball is bounded by $C_1\lambda+C_2\eps_0\le L_0\le\Phi^p$. On the outer annulus both diffusion terms are nonpositive, and the remaining terms sum to at most $|\nabla\Phi|(-\lambda\delta r_0/2+\eps_0\norm{\nabla\Phi}_\infty^{q-1})\le0$. Outside the ball only the nonpositive fractional term remains. Comparison yields $v(t,0)\ge w(t,0)=h(t)$. Integrating $h^{-p}h'=\lambda$ over $[0,t]$ gives $h^{1-p}(t)=h_0^{1-p}-\lambda(p-1)t$. If the lifespan of $v$ exceeded $h_0^{1-p}/[\lambda(p-1)]$, then $v(t,0)$ would be unbounded before an interior time, contrary to continuity.
\end{proof}

\subsection{Expanding balls}
\begin{lem}[Blow-up and grow-up on an expanding ball]\label{lem:expand}
Suppose $q\ge p$. Choose $\delta>1-p/q$, requiring also $\delta<1/\al$ when $q<\qU(p)$. For a sufficiently large integer $m$ define
\[
 \theta=1-\frac1m,\qquad \gamma=\frac\theta p,\quad
 \beta=\min\{1,q\gamma\},\quad
 H_0=h_0^{p-1}R_0^\al,\qquad J_0=\mu h_0^{q-1}R_0^{\al-q}.
\]
There are constants $H_*,\eps_*>0$, depending only on $N,\al,p,q$ and the chosen $\delta,m$, such that under \eqref{eq:ball} and
\begin{equation}\label{eq:expcond}
 AR_0^{\al-2}\le1,\qquad H_0\ge H_*,\qquad J_0/H_0^\beta\le\eps_*
\end{equation}
the solution blows up in finite time if $q<\qU(p)$. If $q\ge\qU(p)$, every global solution satisfying these bounds grows up.
\end{lem}

When $q\ge p$, a radius proportional to $h^{-\delta}$ gives, after division by $h^p$, an absorption coefficient proportional to $h^{q-p+q\delta}$, which increases with height. With a radius proportional to $h^\delta$, the slope $h/R$ is proportional to $h^{1-\delta}$ and the coefficient to $h^{q-p-q\delta}$. The latter exponent is negative for $\delta>1-p/q$. Expansion, however, contributes a positive term near the boundary. We therefore divide the residual by $hR^{-\al}$. The fractional term then has a strictly negative upper bound near the boundary, and the reaction contributes $-H\Phi^p$ in the interior, where $H=h^{p-1}R^\al$. The choice $\gamma=\theta/p$ links the two regions through the identity $H^\gamma\Phi^\theta=(H\Phi^p)^\gamma$.

In particular, if $q=p$, every finite $m$ gives $\beta=1-1/m<1$. This loss is needed at the edge of the ball. To bound the term arising from $|\nabla\Phi|^q\le(2m)^q\Phi^{q\theta}$ by a multiple of $(H\Phi^p)^\beta$ on $0\le\Phi\le1$, the power comparison requires $p\beta\le q\theta$. Taking $\beta=1$ would violate this condition when $q=p$. This explains the ratio $J_0/H_0^\beta$ in \eqref{eq:expcond}.
\begin{proof}
Again take $\Phi=(1-|y|^2)_+^m$. Set
\[
 R=R_0(h/h_0)^\delta,\quad H=h^{p-1}R^\al,\quad
 J=\mu h^{q-1}R^{\al-q},\quad h'/h=\lambda R^{-\al}H^\gamma,\quad h(0)=h_0.
\]
Now $R'/R=\delta h'/h$ has the opposite sign. Dividing \eqref{eq:residual} by $hR^{-\al}$ gives the time term $(h'/h)R^\al(\Phi-\delta y\cdot\nabla\Phi)$, the local diffusion coefficient $-AR^{\al-2}$ and the coefficients $\mu h^{q-1}R^{\al-q}=J$ and $-h^{p-1}R^\al=-H$ for absorption and reaction, respectively. We must prove
\begin{equation}\label{eq:expand}
 \lambda H^\gamma(\Phi-\delta y\cdot\nabla\Phi)
 -AR^{\al-2}\Delta\Phi+\FracLap\Phi+J|\nabla\Phi|^q\le H\Phi^p .
\end{equation}
Put $Z=H\Phi^p$. By \eqref{eq:gphi} we have $|\nabla\Phi|=2mr\Phi^{(m-1)/m}\le 2m\Phi^\theta$ and $0\le\Phi-\delta y\cdot\nabla\Phi\le(1+2m\delta)\Phi^\theta$. Since $p\gamma=\theta$, $p\beta\le q\theta$ and $0\le\Phi\le1$,
\begin{align*}
 \lambda H^\gamma(\Phi-\delta y\cdot\nabla\Phi)&\le(1+2m\delta)\lambda Z^\gamma,\\
 J|\nabla\Phi|^q&\le (2m)^qJ\Phi^{q\theta}\le (2m)^q(J/H^\beta)Z^\beta .
\end{align*}
Let $c_0,r_0$ be the constants obtained in the proof of Lemma~\ref{lem:shrink} for this choice of $m$. Take $\lambda$ and $\eps_*$ so small that $(1+2m\delta)\lambda+(2m)^q\eps_*\le\min\{1,c_0\}/2$. Provided $J/H^\beta\le\eps_*$, the sum of the two terms is at most $(Z+c_0)/2$.

Indeed, write $C_m=(1+2m\delta)\lambda+(2m)^q\eps_*$. For $Z\le1$ both powers are at most one, so the sum is bounded by $C_m\le c_0/2$. For $Z\ge1$ both powers are at most $Z$, and the sum is bounded by $C_mZ\le Z/2$. The constant $c_0$ is essential in the boundary annulus, where $Z$ can be arbitrarily small.

On that annulus, \eqref{eq:Lphi} and $\FracLap\Phi\le-c_0$ bound the left-hand side of \eqref{eq:expand} by $(Z-c_0)/2\le Z$. In the inner ball, if $AR^{\al-2}\le1$, the sum of the diffusion terms is bounded above by $C_3=\norm{\Delta\Phi}_\infty+\norm{\FracLap\Phi}_\infty$. Take $H_*\ge (2C_3+c_0)(1-r_0^2)^{-mp}$. For $H\ge H_*$ this gives $Z\ge H_*(1-r_0^2)^{mp}\ge2C_3+c_0$ and hence $(Z+c_0)/2+C_3\le Z$. Outside the ball $\Phi=\nabla\Phi=\Delta\Phi=0$ and only $\FracLap\Phi\le0$ remains.

We verify that these conditions persist. Put $z=h/h_0$, so $z(0)=1$ and $z'\ge0$. Since $\al-2<0$,
\begin{align*}
 AR^{\al-2}&=AR_0^{\al-2}z^{\delta(\al-2)}\le1,\\
 H&=H_0z^{p-1+\al\delta}\ge H_*,\qquad
 J=J_0z^{q-1+(\al-q)\delta},\\
 J/H^\beta&=(J_0/H_0^\beta)z^{E_m},\qquad
 E_m=q-1+(\al-q)\delta-\beta(p-1+\al\delta).
\end{align*}
Since $\gamma\to1/p$ and $q\ge p$, we have $\beta\to\min(1,q/p)=1$, so $E_m\to q-1+(\al-q)\delta-(p-1+\al\delta)=q-p-q\delta<0$. Substituting the expressions for $R,H$ into the height equation gives
\begin{align}
 z'&=\lambda z R_0^{-\al}z^{-\al\delta} H_0^\gamma z^{\gamma(p-1+\al\delta)}
 =C_4 z^{1+\sigma_m},\qquad C_4=\lambda R_0^{-\al}H_0^\gamma,\notag\\
 \sigma_m&=\gamma(p-1+\al\delta)-\al\delta
 \longrightarrow\frac{p-1+\al\delta-p\al\delta}p
 =\frac{p-1}p(1-\al\delta).\label{eq:sigmam}
\end{align}
To obtain both $E_m<0$ and $\sigma_m>0$ for large $m$, we choose $\delta$ in the interval $1-p/q<\delta<1/\al$. This interval is nonempty precisely when $(\al-1)q<\al p$. The condition is automatic for $\al\le1$ and for $\al>1$ is equivalent to $q<\qU(p)$. If $q\ge\qU(p)$, including equality, then $\delta>1-p/q\ge1/\al$. First fix $\delta$, then choose $m$ large enough that $E_m<0$ and $\sigma_m$ has the sign of its nonzero limit in \eqref{eq:sigmam}. Finally choose $\lambda,\eps_*,H_*$ as above. Since $E_m<0$, we obtain $J/H^\beta\le J_0/H_0^\beta\le\eps_*$.
At $q=\qU(p)$ with $\al>1$ we have $1-p/q=1/\al$, so $\delta>1/\al$ and $\sigma_m<0$. The subsolution gives grow-up conditional on global existence. Excluding finite-time blow-up requires the separate upper bound of Proposition~\ref{prop:global}.

For an explicit choice, set $P_\delta=p-1+\al\delta$ and $a_\delta=q\delta-(q-p)>0$. As $q/p\ge1$,
\[
 0\le 1-\beta\le 1/m,\qquad
 E_m=-a_\delta+(1-\beta)P_\delta,\qquad
 \sigma_m=\frac{p-1}{p}(1-\al\delta)-\frac{P_\delta}{mp}.
\]
Thus it suffices to take $m>\max\{2,2P_\delta/a_\delta,2P_\delta/[(p-1)|1-\al\delta|]\}$. At $q=\qU(p)$ the choice $\delta>1/\al$ keeps the last denominator strictly positive.

Integrating $(z^{-\sigma_m})'=-C_4\sigma_m$ gives
\[
 z(t)=\begin{cases}
 (1-C_4\sigma_m t)^{-1/\sigma_m},&\sigma_m>0,\quad t<1/(C_4\sigma_m),\\
 (1+C_4|\sigma_m|t)^{1/|\sigma_m|},&\sigma_m<0,\quad t\ge0.
 \end{cases}
\]
Comparison on each compact interval of common existence yields $v(t,0)\ge h_0z(t)$. The first case forces $\Tmax\le1/(C_4\sigma_m)$. In the second case every global solution satisfies $\lim_{t\to\infty}\norm{v(t)}_\infty=\infty$.
\end{proof}

\begin{cor}[A criterion on a single ball]\label{cor:ball}
Fix $N,\al,A,\mu,p,q$ and suppose $q>\qs(p)$. There is a constant $K_*>0$ such that for every fixed $K\ge K_*$ there exists a finite radius $R_*(K)>0$ with the following property.

Let $v$ be a nonnegative solution of \eqref{eq:N}. If for some time $0\le t_0<\Tmax$, center $x_0\in\RN$ and radius $R_0\ge R_*(K)$ we have
\[
 R_0^k\inf_{x\in B_{R_0}(x_0)}v(t_0,x)\ge K ,
\]
then after a translation in time and space, the choice $h_0=KR_0^{-k}$ satisfies the hypotheses of Lemma~\ref{lem:shrink} if $q<p$ and of Lemma~\ref{lem:expand} if $q\ge p$. In particular, if $q<\qU(p)$, the solution blows up in finite time. If $q\ge\qU(p)$ and the solution is global, then $\norm{v(t)}_\infty\to\infty$ as $t\to\infty$.

One ball suffices. The quantity required to be large is $R_0^k\inf_{B_{R_0}(x_0)}v(t_0,\cdot)$. The lower bound itself may tend to zero as the radius increases.
\end{cor}

\begin{proof}
When $q\ge p$ first use Lemma~\ref{lem:expand} to fix $\delta,m$, and hence $H_*,\eps_*,\beta$. We may take $h_0=K R_0^{-k}$ on the given ball. Using $k(p-1)=\al$ and $k(p-q)-q=k(p-1)-k(q-1)-q=e$, we obtain
\[
 h_0^{1-p}R_0^{-2}=K^{1-p}R_0^{\al-2},\quad
 h_0^{1-p}R_0^{-\al}=K^{1-p},\quad
 h_0^{q-p}R_0^{-q}=K^{q-p}R_0^e.
\]
For $q<p$ the left-hand side of \eqref{eq:shrcond} becomes
\begin{equation}\label{eq:K}
 K^{1-p}(AR_0^{\al-2}+1)+\mu K^{q-p}R_0^{e}.
\end{equation}
Since $q>\qs(p)$, relation \eqref{eq:scale} implies $e<0$. First impose $2K^{1-p}\le\eps_0/2$, then choose $R_0$ so large that $AR_0^{\al-2}\le1$ and $\mu K^{q-p}R_0^e\le\eps_0/2$. This proves \eqref{eq:shrcond}. For $q\ge p$,
\[
 H_0=K^{p-1}R_0^{\al-k(p-1)}=K^{p-1},\qquad
 \frac{J_0}{H_0^\beta}
 =\frac{\mu K^{q-1}R_0^{\al-q-k(q-1)}}{K^{\beta(p-1)}}
 =\mu K^{q-1-\beta(p-1)}R_0^e .
\]
Choose $K^{p-1}\ge H_*$ first. Then take $R_0$ large enough that $AR_0^{\al-2}\le1$ and that the last expression is at most $\eps_*$. Thus even a nonnegative exponent of $K$ does not prevent \eqref{eq:expcond} from holding in this order of choices.

More explicitly, for $q<p$ take $K_*=(4/\eps_0)^{1/(p-1)}$, and for $q\ge p$ take $K_*=H_*^{1/(p-1)}$. Put
\[
 C(K)=
 \begin{cases}
 2\mu K^{q-p}/\eps_0,&q<p,\\
 \mu K^{q-1-\beta(p-1)}/\eps_*,&q\ge p .
 \end{cases}
 \qquad
 R_*(K)=\max\{1,A^{1/(2-\al)},C(K)^{1/(-e)}\}.
\]
Then $R_0\ge R_*(K)$ implies $R_0^{2-\al}\ge A$ and $R_0^{-e}\ge C(K)$. When $q\ge p$, increasing $K$ may also increase $C(K)$, which explains why we fix $K$ before choosing the radius. If $e=0$, increasing the radius no longer reduces the absorption coefficient. This is where we use $q>\qs(p)$.
\end{proof}

\stage{Smooth compactly supported data}
For each $p,q>1$ we construct nonnegative smooth compactly supported data satisfying the applicable criterion in Lemma~\ref{lem:shrink} or Lemma~\ref{lem:expand}. When $q<p$, even if $q\le\qs(p)$, we can use Lemma~\ref{lem:shrink} directly. Every nonzero $0\le\varphi\in C_c^\infty$ satisfies $\varphi\ge c>0$ on some fixed ball by continuity. Take $v_0=\Lambda\varphi$ and let $\Lambda\to\infty$. Substituting $h_0=\Lambda c$ into \eqref{eq:shrcond} gives the expression
\[
 (AR_0^{-2}+R_0^{-\al})(\Lambda c)^{1-p}+\mu R_0^{-q}(\Lambda c)^{q-p}
 \longrightarrow 0,
\]
since $1-p<0$ and $q-p<0$. Thus increasing the amplitude alone suffices.

For $q\ge p$, the identity $\qs(p)/p=\al/(\al+p-1)<1$ implies $q>\qs(p)$. Choose the constants in Corollary~\ref{cor:ball}, namely $K$ and $R_0$. Take a smooth compactly supported function $0\le\chi\le1$ with $\chi=1$ on $B_1$ and set $v_0(x)=KR_0^{-k}\chi(x/R_0)$. On $B_{R_0}$ this datum is identically $KR_0^{-k}$ and hence satisfies the criterion at $t_0=0$. We refer to such a function as a plateau datum.
\begin{rem}[Fixed profiles and small norms]\label{rem:data}
The amplitude in $\calS$ may depend on the profile. To see why this matters, take
\[
 N=1,\quad \al=3/2,\quad a=b=1,\quad p=2,\quad q=7/6 .
\]
Then $A=\mu=1$, $p_0=8/5<2<5/2=\pF$ and $q=7/6<6/5=\qs(2)$. Proposition~\ref{prop:one}(i) yields $\calS$. Choose $0\le\chi\le1$ in $C_c^\infty(\R)$ equal to one on $B_1$, and set
\[
 u_{0,R}(x)=R^{-6/5}\chi(x/R),\qquad
 \norm{u_{0,R}}_\infty=R^{-6/5},\qquad
 \norm{u_{0,R}}_1=R^{-1/5}\norm\chi_1 .
\]
Both norms tend to zero, yet blow-up occurs for every sufficiently large $R$. Indeed, for a ball $B_R$ and height $h_0=cR^{-6/5}$ with fixed $c>0$, the three terms in \eqref{eq:shrcond} are
\[
 \begin{aligned}
 h_0^{1-p}R^{-2}&=c^{-1}R^{6/5-2}=c^{-1}R^{-4/5},\\
 h_0^{1-p}R^{-\al}&=c^{-1}R^{6/5-3/2}=c^{-1}R^{-3/10},\\
 h_0^{q-p}R^{-q}&=c^{-5/6}R^{(6/5)(5/6)-7/6}=c^{-5/6}R^{-1/6}.
 \end{aligned}
\]
Taking $c=1$ gives $u_{0,R}=h_0$ on $B_R$, and the sum tends to zero. Lemma~\ref{lem:shrink} implies finite-time blow-up. The supports expand with $R$, so the amplitude threshold cannot be taken uniform over these profiles.

Even for a fixed profile the class in $\calS$ cannot in general be enlarged to all of $C_0\cap L^1$. Take $\varphi(x)=(1+x^2)^{-3/5}$. Its decay like $|x|^{-6/5}$ makes it integrable. Fix any $\eps>0$. For $R\ge1$ and $|x|\le R$,
\[
 \eps\varphi(x)\ge\eps(1+R^2)^{-3/5}
 \ge 2^{-3/5}\eps R^{-6/5}.
\]
Taking $c=2^{-3/5}\eps$ and then choosing $R$ sufficiently large shows that every positive multiple of this profile leads to blow-up. Since $p<\pF$, neither example concerns the supercritical criterion of Proposition~\ref{prop:critical}.
\end{rem}

\section{Global existence under strong gradient absorption}\label{sec:strong}
\begin{prop}[Bounds on finite time intervals]\label{prop:global}
If $\al>1$ and $q\ge\al p/(\al-1)$, every solution of \eqref{eq:N} with nonnegative data in $C_0$ is global.
\end{prop}

To rule out finite-time blow-up it suffices, for each $T<\infty$, to bound the solution on $0\le t\le T$ by a constant that may depend on $T$. Let $R(t)$ be an increasing radius and $\tau=R(t)-|x|$ the distance to the boundary inside the ball. For $\tau\ge1$ consider the profile $K\tau^\al$. The ratio of absorption to reaction is
\[
 \frac{\mu(K\al\tau^{\al-1})^q}{(K\tau^\al)^p}
 =\mu\al^q K^{q-p}\tau^{q(\al-1)-\al p}.
\]
When $q\ge\qU(p)$ the exponent of $\tau$ is nonnegative. Since $q>p$, taking $K$ large controls the reaction throughout this region. Near the boundary a smooth cutoff weakens the gradient. We add a Gaussian of width $R(t)$ whose positive time derivative compensates for this loss. Farther out a small spatially constant function, increasing slowly in time, controls the residual.
\begin{proof}
Fix $T>0$. We construct a supersolution bounded on $[0,T]$, with a bound depending on $T$. Choose a smooth nondecreasing function $\zeta$, zero on $(-\infty,0]$ and one on $[1,\infty)$. Put $F(\tau)=\zeta(\tau)(\tau_+)^\al$. For $\tau>0$,
\[
 F'=\zeta'\tau^\al+\al\zeta\tau^{\al-1},\quad
 F''=\zeta''\tau^\al+2\al\zeta'\tau^{\al-1}
 +\al(\al-1)\zeta\tau^{\al-2}.
\]
All derivatives of the cutoff vanish at zero. On $[1,\infty)$ we have $F''=\al(\al-1)\tau^{\al-2}$, so $F''$ is bounded. Let $\sigma=\al-1\in(0,1)$. For $y\ge x\ge0$ one has $y^\sigma-x^\sigma\le(y-x)^\sigma$ because $z\mapsto(z+h)^\sigma-z^\sigma$ is nonincreasing for each $h>0$. On $(-\infty,1]$, the function $F'$ is bounded and Lipschitz. Using the derivative bound for distances below one and boundedness for larger distances gives $|F'(x)-F'(y)|\le C|x-y|^\sigma$. For points on opposite sides of $1$, split at $1$ and use $u^\sigma+v^\sigma\le2^{1-\sigma}(u+v)^\sigma$ to obtain the global H\"{o}lder bound. Choose $0<\eps\le\min\{1,(4T3^p)^{-1/(p-1)}\}$, so $(3\eps)^p\le\eps/(4T)$, and define
\begin{align}
 R'&=C_*R\log R,\qquad R(0)=R_0\ge e^2,\qquad \eta(t)=\eps(1+t/T),\notag\\
 U_R(x)&=F(R-|x|),\qquad
 \overline v(t,x)=\eta(t)+\eps e^{-|x|^2/R^2}+K U_R(x).\label{eq:strong}
\end{align}
Write $r=|x|$, $\tau=R-r$ and $G=\eps e^{-r^2/R^2}$. For $r>0$,
\begin{align}
 \partial_r\overline v&=-2\eps rR^{-2}e^{-r^2/R^2}-KF'(\tau)\le0,\notag\\
 \partial_t\overline v&=\eps/T+2\eps(r/R)^2e^{-r^2/R^2}\,R'/R+KF'(\tau)R'.\label{eq:radt}
\end{align}
For $\tau\ge1$ we have $|\nabla\overline v|\ge K\al\tau^{\al-1}$ and $\overline v\le3\eps+K\tau^\al\le4K\tau^\al$ whenever $K\ge1$. Since $q>p$ we may choose $K\ge\max\{1,(4^p/(\mu\al^q))^{1/(q-p)}\}$, which gives $\mu\al^q K^q\ge4^pK^p$. As $q(\al-1)-p\al\ge0$, we conclude that
\begin{equation}\label{eq:gradbig}
 \mu|\nabla\overline v|^q\ge\mu(K\al)^q\tau^{q(\al-1)}
 \ge (3\eps+K\tau^\al)^p\ge\overline v^p .
\end{equation}

\stage{A one-sided estimate for the nonlocal term}
Since $\partial_r U_R=-F'(\tau)$ and $\partial_{rr}U_R=F''(\tau)$, we have $\Delta U_R=F''(\tau)-(N-1)F'(\tau)/r\le\norm{F''}_\infty$. Put $e=x/r$. The inequality $|x\pm z|\ge e\cdot(x\pm z)=r\pm e\cdot z$ and the monotonicity of $F$ give, with $\ell=|e\cdot z|$,
\begin{align*}
 \delta_z^2 U_R(x)
 &\le F(\tau+\ell)+F(\tau-\ell)-2F(\tau)\\
 &=\int_0^\ell\big(F'(\tau+h)-F'(\tau-h)\big)\dd h .
\end{align*}
For $|z|\le1$ the integrand is at most $2h\norm{F''}_\infty$, giving an integral bounded by $\norm{F''}_\infty |z|^2$. For $1<|z|\le R$ we bound it by $[F']_{\al-1}(2h)^{\al-1}$, which gives $2^{\al-1}[F']_{\al-1}|z|^\al/\al$ after integration. For $|z|>R$ we use $0\le U_R\le R^\al$ to bound the second difference from above by $2R^\al$. Since the numerator in \eqref{eq:frac} is $-\delta_z^2 U_R$, these upper bounds yield the lower bound
\begin{align}
 \FracLap U_R(x)&\ge-C\left(\int_0^1\rho^{1-\al}\dd\rho
 +\int_1^R\rho^{-1}\dd\rho+R^\al\int_R^\infty\rho^{-1-\al}\dd\rho\right)\notag\\
 &=-C\left(\frac1{2-\al}+\log R+\frac1\al\right),\qquad x\ne0 .
 \label{eq:logloss}
\end{align}
The exclusion of the origin in \eqref{eq:logloss} is essential. Since $R>1$, we have $F'(R)=\al R^{\al-1}>0$. A one-sided expansion at the origin gives
\[
 2U_R(0)-U_R(z)-U_R(-z)=2F'(R)|z|+O(|z|^2)
 \qquad (z\to0).
\]
In \eqref{eq:frac} the leading term contributes a positive multiple of $\int_0^1 r^{-\al}\dd r$, which diverges for $\al>1$. The remainder is integrable since $\int_0^1r^{1-\al}\dd r<\infty$. Thus we cannot test the classical supersolution inequality at the origin. We will exclude a positive maximum there by taking opposite directional derivatives.
For fixed $r>0$ we can use a second-order Taylor remainder near $x$. Thus the integral is well defined despite the cusp of $U_R$ at the origin. Combining the local and fractional bounds gives a constant $C_U$ such that $\A U_R\ge-C_U(1+\log R)$. If $r\ge LR$ with $L>2$, then $U_R$ vanishes locally. Since $|x-y|\ge (L-1)R$ for $y$ in $B_R$,
\begin{equation}\label{eq:strongfar}
 \A U_R(x)=-c_{N,\al}\int_{B_R}\frac{U_R(y)}{|x-y|^{N+\alpha}}\dd y
 \ge-\frac{c_{N,\al}R^\al |B_R|}{[(L-1)R]^{N+\alpha}}=-C_F(L-1)^{-(N+\alpha)}.
\end{equation}
Set $g(y)=e^{-|y|^2}$. Then $\Delta g=(4|y|^2-2N)g$. By \eqref{eq:absfrac} and \eqref{eq:fractscale},
\[
 |\A G|\le\eps\left(AR^{-2}\norm{\Delta g}_\infty+R^{-\al}\norm{\FracLap g}_\infty\right)
 \le C_G\eps(AR^{-2}+R^{-\al}) .
\]

\stage{The expansion law}
The radial power in the middle integral is $\al-(N+\alpha)+N-1=-1$. On $R/2\le|x|\le LR$ the time derivative of the Gaussian is at least $2\eps(1/2)^2 e^{-L^2}R'/R$. Choosing $R'/R=C_*\log R$ matches the logarithm in \eqref{eq:logloss}. Since $\int_{R_0}^\infty(\rho\log\rho)^{-1}\dd\rho=[\log\log\rho]_{R_0}^\infty=\infty$, the radius stays finite on each bounded time interval. For $|x|\ge LR$ this Gaussian lower bound is lost, but in \eqref{eq:strongfar} we have $R^{\al+N-(N+\alpha)}=1$, so the error can be made small by first increasing $L$.

\stage{Verification in the three regions}
Choose $L>2$ with $KC_F(L-1)^{-(N+\alpha)}\le\eps/(4T)$ and then $r_1$ so that $v(0,x)\le\eps$ for $r\ge r_1$. Take $R_0\ge\max(e^2,r_1+1)$ large enough that
\[
 C_G(AR_0^{-2}+R_0^{-\al})\le 1/(4T),\qquad
 K(R_0-r_1)^\al\ge\norm{v(0)}_\infty .
\]
On $B_{r_1}$ use the second condition and outside it use $\eta(0)=\eps$. This gives $\overline v(0)\ge v(0)$. Denote the residual by $\mathcal R$ as in \eqref{eq:residual}.

For $r\ge LR$ we have $\overline v\le3\eps$. By \eqref{eq:radt} and \eqref{eq:strongfar},
\[
 \mathcal R[\overline v]\ge\eps/T-\eps/(4T)-\eps/(4T)-(3\eps)^p\ge\eps/(4T).
\]
On $R/2\le r\le LR$ the second term in \eqref{eq:radt} is at least $c_L\eps C_*\log R$, where $c_L=e^{-L^2}/2$. For $\tau<1$ we have $F\le1$ and the reaction is at most $(3\eps+K)^p$. For $\tau\ge1$ use \eqref{eq:gradbig}. Since $\log R\ge2$, in both cases
\[
 \mathcal R[\overline v]\ge
 [c_L\eps C_*-2KC_U-(3\eps+K)^p]\log R .
\]
For $0<r<R/2$ we have $\tau\ge R/2>1$. By \eqref{eq:radt} and \eqref{eq:gradbig},
\[
 \mathcal R[\overline v]\ge K\al(R/2)^{\al-1}C_*R\log R-KC_U(1+\log R)
 \ge K[\al 2^{1-\al} C_*R^\al-2C_U]\log R .
\]
In these estimates $\eta'=\eps/T$ covers the diffusion of the Gaussian. Hence we can fix $C_*\ge\max\{[2KC_U+(3\eps+K)^p]/(c_L\eps),\,2^\al C_U/\al\}$ to make the residual nonnegative in both remaining regions.

Indeed, on $R/2\le r\le LR$ we have $1+\log R\le2\log R$ and $\eps/T-|\A G|\ge3\eps/(4T)$. Retaining the time derivative of the Gaussian and subtracting the possible contribution $(3\eps+K)^p$ gives the middle estimate. On $0<r<R/2$ we have $R^\al\ge1$, and $C_*\ge2^\al C_U/\al$ implies $\al2^{1-\al}C_*R^\al\ge2C_U$. Thus after fixing $T$ we choose $\eps,K,L,r_1,R_0,C_*$ in that order, with no dependence on any subsequent choice.

\stage{Comparison at the cusp and continuation}
At $x=0$ the one-sided directional derivative of $\overline v$ in every unit direction is $-KF'(R)<0$. If $v-\overline v$ had a local maximum there, considering opposite directions $\pm e$ would give $\pm\nabla v(t,0)\cdot e+KF'(R)\le0$, a contradiction upon addition. A positive maximum can therefore occur only in the smooth region already considered. At infinity $\eta\ge\eps$ ensures strict separation. Lemma~\ref{lem:cmp} applies up to every $T'<\min(T,\Tmax)$. Setting $Y=\log R$ in \eqref{eq:strong} gives $Y'=C_*Y$, so $R(t)=\exp[(\log R_0)e^{C_*t}]$. Consequently,
\[
 \sup_{0\le t\le T'}\norm{v(t)}_\infty
 \le3\eps+K\exp[\al(\log R_0)e^{C_*T}] .
\]
If $\Tmax\le T$ we could let $T'\uparrow\Tmax$, contrary to Proposition~\ref{prop:local}. Thus $\Tmax>T$ for every finite $T$.
\end{proof}

\section{Lower bounds for nontrivial solutions}\label{sec:lower}
The criteria in Section~\ref{sec:trigger} require a lower bound at just one time on one ball. We obtain such bounds in two ways. On a central ball of radius $t^{1/\al}$ we quantify the loss due to absorption in the linear heat evolution. At a fixed positive time we instead use the fractional operator to transfer mass to a ball whose center and radius are both of order $R$. To prove universal blow-up, we suppose that a nontrivial global solution exists and use one of these bounds to show that its remaining lifespan is finite.

\subsection{A damped linear subsolution}
\begin{lem}[Lower bounds on the diffusion scale]\label{lem:floor}
Every nontrivial nonnegative solution is strictly positive at positive times. If it is global, then for all sufficiently large $t$,
\begin{equation}\label{eq:floor}
 \inf_{B_{t^{1/\al}}}v(t)\ \ge\
 \begin{cases}
 c_1t^{-N/\al},&q>\qF,\\
 c_2t^{-N/\al}(\log t)^{-1/(q-1)},&q=\qF,\\
 c_3\mu^{-1/(q-1)}t^{-(\al-q)/[\al(q-1)]},&1<q<\qF .
 \end{cases}
\end{equation}
Here $c_3$ depends only on $N,\al,q$. The time from which the bound holds may depend on $A,\mu,v(0)$.
\end{lem}

Let $z$ be a nonnegative linear evolution. To obtain a subsolution we introduce a decreasing factor $c(t)>0$. Since $z_t+\A z=0$,
\[
 \mathcal R[cz]=c'z+\mu c^q|\nabla z|^q-c^pz^p .
\]
If a nonnegative function $H(t)$ satisfies $|\nabla z|^q\le H(t)z$, we can impose $c'=-\mu Hc^q$ to make the sum of the first two terms nonpositive. For short times we use a smooth initial profile to make $H$ integrable near zero. At large times the decay of the heat kernel determines the size of $c(t)$.
\begin{proof}
In a ball where $v(0)$ is strictly positive choose a nonzero $0\le\psi\in C_c^\infty$ and reduce its amplitude so that $\phi=\psi^m\le v(0)$ for an integer $m\ge q/(q-1)$. Since $q(m-1)-m=m(q-1)-q\ge0$, on $\psi>0$ we have
\[
 |\nabla\phi|^q=m^q\psi^{q(m-1)}|\nabla\psi|^q
 \le m^q\norm{\psi}_\infty^{q(m-1)-m}\norm{\nabla\psi}_\infty^q\,\phi=:C_\phi\phi.
\]
Both sides vanish where $\psi=0$. Put $P_t=G_{At}*K_t$ and $z=P_t*\phi$. For $0<t<1$ the measure $P_t(y)\dd y$ is a probability measure, so Jensen's inequality gives
\[
 |\nabla z(t,x)|^q
 =\left|\int P_t(y)\nabla\phi(x-y)\dd y\right|^q
 \le\int P_t(y)|\nabla\phi(x-y)|^q\dd y\le C_\phi z(t,x).
\]
For $t\ge1$ the relative gradient bound in \eqref{eq:stable} and the estimate in \eqref{eq:sm} from $L^1$ to $L^\infty$ give
\begin{align*}
 |\nabla z|^q&\le C t^{-q/\al} z^q\le Ct^{-q/\al}\norm z_\infty^{q-1}z\\
 &\le C t^{-q/\al}\big(t^{-N/\al}\norm\phi_1\big)^{q-1}z
 =C\norm\phi_1^{q-1}t^{-\sigma}z,\qquad
 \sigma=\frac{N(q-1)+q}\al .
\end{align*}
Here $A$ occurs only in the Gaussian of unit mass. Thus $C$ is independent of $A$. Let $H(t)$ be equal on $(0,1)$ to $C_\phi$ and on $[1,\infty)$ to $C\norm\phi_1^{q-1}t^{-\sigma}$. Take
\[
 c(t)=\bigg(1+(q-1)\mu\int_0^t H(r)\dd r\bigg)^{-1/(q-1)} .
\]
Write $B(t)=c(t)^{1-q}$. Differentiation gives $(1-q)c^{-q}c'=(q-1)\mu H(t)$, that is, $c'=-\mu H c^q$. Hence
\[
 (\partial_t+\A)(cz)+\mu|\nabla(cz)|^q-(cz)^p
 =\mu c^q(|\nabla z|^q-H z)-(cz)^p\le0 .
\]
We compare separately on either side of $t=1$. Since $c(0)z(0)=\phi\le v(0)$ and $P_t>0$, we obtain $v\ge cz>0$.

This comparison only requires $v$ to exist on the interval in question. It proves strict positivity throughout the maximal interval at positive times. We now use global existence to take arbitrarily large times.

Choose $L_\phi$ with $\supp\phi\subset B_{L_\phi}$. For large $t$ we have $\sqrt A\,t^{1/2-1/\al}\le1$ and $L_\phi t^{-1/\al}\le1$. If $|x|\le t^{1/\al}$, $|y|\le\sqrt{At}$ and $\xi\in\supp\phi$, then $|x-y-\xi|\le3t^{1/\al}$. Hence \eqref{eq:stable} gives $K_t(x-y-\xi)\ge ct(4t^{1/\al})^{-(N+\alpha)}=c4^{-(N+\alpha)}t^{-N/\al}$. Set $M_\phi=\norm\phi_1$. Under $y=\sqrt{At}\,z'$ we have $\dd y=(At)^{N/2}\dd z'$ and thus $G_{At}(y)\dd y=G_1(z')\dd z'$. Restricting the Gaussian integral, we obtain
\begin{align}
 z(t,x)&\ge\int_{|y|\le\sqrt{At}}\int_{\RN}G_{At}(y)K_t(x-y-\xi)\phi(\xi)\dd\xi\dd y\notag\\
 &\ge c4^{-(N+\alpha)}M_\phi t^{-N/\al}\int_{|z'|\le1}G_1(z')\dd z'
 =:c_* M_\phi t^{-N/\al}.\label{eq:zb}
\end{align}
Write $B_0=1+(q-1)\mu C_\phi$ and $B_1=(q-1)\mu C M_\phi^{q-1}$. We have $\sigma-1=(N+1)(q-\qF)/\al$, and for $t\ge1$,
\[
 B(t)=B_0+B_1\int_1^t r^{-\sigma}\dd r
 =B_0+B_1\begin{cases}
 (1-t^{1-\sigma})/(\sigma-1),&\sigma>1,\\
 \log t,&\sigma=1,\\
 (t^{1-\sigma}-1)/(1-\sigma),&\sigma<1 .
 \end{cases}
\]
In the first case $B(t)\le B_0+B_1/(\sigma-1)$. In the second, for $t\ge e$ we have $B(t)\le(B_0+B_1)\log t$. As $z\mapsto z^{-1/(q-1)}$ is decreasing, an upper bound for $B$ gives a lower bound for $c(t)$. Multiplication by the bound in \eqref{eq:zb} yields the first two estimates with
\[
 c_1=c_*M_\phi\big[B_0+B_1/(\sigma-1)\big]^{-1/(q-1)},\qquad
 c_2=c_*M_\phi(B_0+B_1)^{-1/(q-1)} .
\]
The constants correspond to $\sigma>1$ and $\sigma=1$, respectively. For $\sigma<1$ the growing term is $t^{1-\sigma}$, and the dependence on the initial mass requires closer attention.

In this third case take $t$ large enough that $B_0\le B_1 t^{1-\sigma}/(1-\sigma)$. Then
\begin{align*}
 v(t,x)&\ge c_* M_\phi t^{-N/\al}
 \left(\frac{2(q-1)C\mu M_\phi^{q-1}t^{1-\sigma}}{1-\sigma}\right)^{-1/(q-1)}\\
 &=c_3\mu^{-1/(q-1)} t^{-\frac N\al-\frac{1-\sigma}{q-1}},\\
 \frac N\al+\frac{1-\sigma}{q-1}
 &=\frac{N(q-1)+\al-N(q-1)-q}{\al(q-1)}
 =\frac{\al-q}{\al(q-1)} .
\end{align*}
Since $M_\phi M_\phi^{-1}=1$, the constant $c_3=c_*[2(q-1)C/(1-\sigma)]^{-1/(q-1)}$ is independent of $A,\mu,\phi$.

In the third case it is important to distinguish the constant in the bound from the time at which it becomes valid. With $B_0,B_1$ as above it suffices to take $t\ge[(1-\sigma)B_0/B_1]^{1/(1-\sigma)}$ to absorb $B_0$ into the growing term. For small data this time can be large, but the final constant $c_3$ is independent of the initial datum. This uniformity will be used in Section~\ref{sec:close}.
\end{proof}

\begin{prop}[The subcritical case]\label{prop:sub}
Let $1<p<\pF$ and $q>\qs(p)$. If $q<\qU(p)$, then $\calB$ holds. If $q\ge\qU(p)$, every nontrivial nonnegative solution grows up.
\end{prop}
\begin{proof}
Suppose there is a nontrivial nonnegative global solution. Set $t=R^\al$ and multiply the three estimates in \eqref{eq:floor} by $R^k$. This gives
\[
 R^k\inf_{B_R} v(R^\al)\ge
 \begin{cases}
 c_1 R^{k-N}, & q>\qF,\\
 c_2 R^{k-N}(\al\log R)^{-1/(q-1)},&q=\qF,\\
 c_3\mu^{-1/(q-1)}R^{k-(\al-q)/(q-1)},&q<\qF.
 \end{cases}
\]
Since $p<\pF$, we have $k-N=(\al-N(p-1))/(p-1)>0$. Taking the logarithm of the variable factor in the second line gives $(k-N)\log R-(q-1)^{-1}\log(\al\log R)\to\infty$. The exponent in the third line is $[q(k+1)-(k+\al)]/(q-1)=(k+1)(q-\qs(p))/(q-1)>0$. Put $L(R)=R^k\inf_{B_R}v(R^\al)$. Using $\log\log R/\log R\to0$ in the second case and $q>\qs(p)$ in the third, we obtain $L(R)\to+\infty$ in all three cases.

\stage{Application of Corollary~\ref{cor:ball}}
First fix $K\ge K_*$ as in Corollary~\ref{cor:ball}. This determines $R_*(K)$. Since $L(R)\to\infty$, there is an $R_1(K)$ such that for every $R\ge R_1(K)$ we have $L(R)\ge K$. Choose a single $R\ge\max\{R_*(K),R_1(K)\}$ and set
\[
 t_0=R^\al,\qquad R_0=R,\qquad h_0=KR^{-k},\qquad \widetilde v(t,x)=v(t_0+t,x).
\]
For $|x|<R$ we have $\widetilde v(0,x)\ge R^{-k}L(R)\ge h_0\ge h_0\Phi(x/R)$. Outside the ball $\widetilde v(0,x)\ge0=h_0\Phi(x/R)$. This orders the subsolution and $\widetilde v$ on the whole space. Even a bound of order $R^{-N}$, which tends to zero, exceeds the required height by an unbounded factor when $k>N$, since the latter height is $KR^{-k}$.

\stage{Remaining lifespan}
If $q<p$, the choice of radius and \eqref{eq:K} allow us to apply Lemma~\ref{lem:shrink} to obtain
\[
 \Tmax\le R^\al+\frac{(KR^{-k})^{1-p}}{\lambda(p-1)}
 =R^\al\left(1+\frac{K^{1-p}}{\lambda(p-1)}\right)<\infty .
\]
If $p\le q<\qU(p)$, Lemma~\ref{lem:expand} gives $\Tmax\le R^\al+1/(C_4\sigma_m)$ with $\sigma_m>0$. Each estimate contradicts global existence. If $q\ge\qU(p)$, Proposition~\ref{prop:global} guarantees global existence, and in this case $\sigma_m<0$, so $\norm{v(t_0+t)}_\infty\ge h_0(1+C_4|\sigma_m|t)^{1/|\sigma_m|}\to\infty$.
\end{proof}

\subsection{The Fujita exponent}
\begin{prop}[Logarithmic gain at criticality]\label{prop:log}
Let $p=\pF$ and $q>\qF$. If $q<\qU(p)$, then $\calB$ holds. If $q\ge\qU(p)$, every nontrivial nonnegative solution is global and grows up.
\end{prop}

\begin{proof}
Suppose that a nontrivial nonnegative global solution exists. We have $k=N$ and $\qs(\pF)=\qF$. The first bound in \eqref{eq:floor} gives, for all sufficiently large $R$,
\[
 R^N\inf_{x\in B_R}v(R^\al,x)\ge c_1 .
\]
We rescale the solution at time $R^\al$, mapping $B_R$ to the unit ball. This places the data for different values of $R$ on a common spatial scale. Set
\[
 V_R(t,x)=R^Nv(R^\al(1+t),Rx).
\]
For large $R$ and $|x|\le1$ we have $V_R(0,x)\ge c_1$. Fix $0\not\equiv\phi_0\in C_c^\infty(B_1)$ with $0\le\phi_0\le c_1$ so that $V_R(0)\ge\phi_0$ everywhere. By \eqref{eq:scale}, $A_R=AR^{\al-2}\to0$ and $\mu_R=\mu R^{N+\al-q(N+1)}=\mu R^{(N+1)(\qF-q)}\to0$. Put $z(t)=K_t*\phi_0$. Choose a nonzero nonnegative $\chi\in C_c^\infty(B_1)$ and a smooth function $0\le\zeta\le1$ equal to zero for $t\le1$ and to one for $t\ge2$. Define
\[
 F(t,x)=c\zeta(t)t^{-Np/\al}\chi(x/t^{1/\al}),\qquad
 P(t)=z(t)+\int_0^t K_{t-r}*F(r)\dd r .
\]

Set $F(0,x)=0$. Since $\zeta$ vanishes on $[0,1]$, the factor $t^{-Np/\al}$ creates no singularity at the initial time. For $t>1$, if $F(t,x)\ne0$ then $x/t^{1/\al}\in\supp\chi\subset B_1$. We therefore need a lower bound for $z$ only on the central ball.

Let $t\ge1$ and $|x|\le t^{1/\al}$. Since $\phi_0$ is supported in $B_1$, every $y$ in its support satisfies $|x-y|\le|x|+|y|\le t^{1/\al}+1\le2t^{1/\al}$. The lower bound in \eqref{eq:stable} yields
\[
 z(t,x)=\int_{B_1} K_t(x-y)\phi_0(y)\dd y
 \ge c_K t(3t^{1/\al})^{-(N+\alpha)}\int_{B_1}\phi_0(y)\dd y
 =:c' t^{-N/\al}.
\]
With $c'$ fixed, choose the coefficient of $F$ so that $0<c\le(c')^p/\norm\chi_\infty$. On the support of $F$ this gives $F\le c\norm\chi_\infty t^{-Np/\al}\le z^p\le P^p$. Outside the support the same bound follows from $F=0$.

To verify the equation for $P$, write $I(t)=\int_0^t K_{t-r}*F(r)\dd r$. For $h>0$,
\[
 \frac{I(t+h)-I(t)}h
 =\frac1h\int_t^{t+h}K_{t+h-r}*F(r)\dd r
 -\int_0^t\frac1h\int_0^h K_{t-r+\theta}*(\FracLap F(r))\dd\theta\dd r .
\]
Here we use \eqref{eq:gen} with $a=0,b=1$. The first term tends to $F(t)$ by strong continuity and continuity of $F$ in time. The inner average in the second term is bounded by $\sup_{[0,t]}\norm{\FracLap F(r)}_\infty$, finite by \eqref{eq:absfrac}. We pass to the limit by dominated convergence. The second difference bound also permits interchanging $\FracLap$ with integration in $r$. Hence

\[
 \partial_t P=-\FracLap z+F(t)-\int_0^t K_{t-r}*(\FracLap F(r))\dd r=F(t)-\FracLap P .
\]
If $T\ge8$, $2\le r\le T/2$, $|x|\le T^{1/\al}$ and $y\in\supp F(r)$, then $T/2\le T-r\le T$ and $|x-y|\le2T^{1/\al}$. Thus
\[
 K_{T-r}(x-y)\ge c(T/2)(3T^{1/\al})^{-(N+\alpha)}=c_5T^{-N/\al}.
\]
Also $\zeta(r)=1$. Setting $y=r^{1/\al}\xi$ gives
\[
 \int F(r,y)\dd y=c r^{-Np/\al} r^{N/\al}\int\chi(\xi)\dd\xi
 =c r^{-N(p-1)/\al}\norm\chi_1.
\]
Retain only the contribution to $P$ from $2\le r\le T/2$. Since $N(p-1)/\al=1$ and $\int_2^{T/2} r^{-1}\dd r=\log(T/4)$, we obtain
\begin{equation}\label{eq:log}
 P(T,x)\ge c'' T^{-N/\al}\int_2^{T/2} r^{-N(p-1)/\al}\dd r
 =c'' T^{-N/\al}\log(T/4).
\end{equation}
Fix $K\ge K_*$ as in Corollary~\ref{cor:ball}, and then choose $T\ge8$ so that $c''\log(T/4)\ge2K$. For instance, we may take $T=\max\{8,4\exp(2K/c'')\}$. Thus \eqref{eq:log} gives $P(T,x)\ge2KT^{-N/\al}$ for $|x|\le T^{1/\al}$. For $j=0,1,2$, transferring the derivatives to the data and the source yields
\[
 \sup_{0\le t\le T}\norm{D^jP(t)}_\infty\le
 \norm{D^j\phi_0}_\infty+c\norm{D^j\chi}_\infty\int_1^T r^{-(Np+j)/\al}\dd r<\infty .
\]
These bounds may depend on $T$ but are independent of $R$. Taking the supremum norms over this time strip, set
\[
 \eta_R=A_R\norm{\Delta P}_\infty+\mu_R\norm{\nabla P}_\infty^q,\qquad
 L=p\norm P_\infty^{p-1},\qquad E_R'=LE_R+\eta_R,\quad E_R(0)=0 .
\]
Multiplication by $e^{-Lt}$ and integration give $E_R(t)=\eta_R(e^{Lt}-1)/L$, so for fixed $T$ we have $E_R(T)\to0$. Put $Y=P-E_R$. Then $\nabla Y=\nabla P$ and $\FracLap Y=\FracLap P$, and
\[
 P^p-Y_+^p=\int_{P-E_R}^P p(\xi_+)^{p-1}\dd\xi\le LE_R .
\]
Consequently,
\[
 (\partial_t-A_R\Delta+\FracLap)Y+\mu_R|\nabla Y|^q
 \le F-E_R'+\eta_R\le P^p-LE_R\le Y_+^p .
\]
We use $(z_+)^p$ since $Y$ may be negative in the far field. As $P\in C([0,T],C_0)$, the limit of $Y(t,x)$ at spatial infinity is $-E_R(t)\le0$ uniformly in time, while $V_R\ge0$. Also $Y(0)=\phi_0\le V_R(0)$. Wherever $Y>V_R$, we have $P\ge Y>V_R\ge0$, so the reaction difference is at most $p\norm P_\infty^{p-1}(Y-V_R)$. Lemma~\ref{lem:cmp} yields $V_R\ge Y$.

Set $C_T=(e^{LT}-1)/L$. If
\[
 A\norm{\Delta P}_\infty C_T R^{\al-2}\le \tfrac12 KT^{-N/\al},
 \qquad
 \mu\norm{\nabla P}_\infty^q C_T R^{(N+1)(\qF-q)}\le \tfrac12 KT^{-N/\al},
\]
then $E_R(T)\le KT^{-N/\al}$. Both powers of the scaling parameter are negative. Having fixed $T$ to obtain the logarithmic gain, we can now choose $R$ large enough for both inequalities to hold. Allowing $T$ to grow with $R$ would preclude treating $C_T$ as a constant.

By \eqref{eq:log}, for $|x|\le T^{1/\al}$ we have $V_R(T,x)\ge P(T,x)-E_R(T)\ge KT^{-N/\al}$. Returning to the original variables with $X=Rx$ and $R_0=RT^{1/\al}$, we obtain
\[
 \inf_{|X|\le R_0}v(R^\al(1+T),X)
 =R^{-N}\inf_{|x|\le T^{1/\al}}V_R(T,x)
 \ge K R^{-N}T^{-N/\al}=KR_0^{-N}.
\]
Set $t_0=R^\al(1+T)$. With $K,T$ fixed, increase $R$ further to ensure $R_0\ge R_*(K)$. We have just proved $R_0^k\inf_{B_{R_0}}v(t_0)\ge K$. Since $q>\qF=\qs(\pF)$, Corollary~\ref{cor:ball} applies. For $q<\qU(p)$ the remaining lifespan is finite, a contradiction. For $q\ge\qU(p)$, Proposition~\ref{prop:global} gives global existence and the corollary yields grow-up.

\stage{Why a further iteration is needed}
When $k=N$, the linear estimate already has the required decay $R^{-N}$. Increasing $R$ alone does not ensure that $c_1$ reaches $K$. The additional iteration consists in using the linear profile $z$ to select a positive part of the reaction $z^p$, namely $F$, propagating it to time $T$ and adding the result to $z(T)$. At time $r$ the source has size $r^{-Np/\al}$ on a region of volume comparable to $r^{N/\al}$. The total contribution per unit time is therefore of order $r^{-1}$. Integration over $[2,T/2]$ multiplies $T^{-N/\al}$ by a factor proportional to $\log(T/4)$. We first choose $T$ to make the coefficient at least $2K$, then $R$ to bound the error by $KT^{-N/\al}$. A single reaction integral suffices.
\end{proof}

\subsection{Far-field bounds and the intersection of the transition curves}
\begin{lem}[A far-field bound from local mass]\label{lem:tail}
Let $v$ be a nonnegative solution of \eqref{eq:N}. For $0<t_1<T<\Tmax$ and $L>0$ put $M_L(t)=\int_{B_L}v(t,x)\dd x$. There is a constant depending only on $N,\al$, denoted by $c>0$, such that for all sufficiently large $R$,
\begin{equation}\label{eq:tail}
 \inf_{B_{R/2}(3Re_1)}v(T)\ge c R^{-(N+\alpha)}\int_{t_1}^T M_L(t)\dd t .
\end{equation}
Here $e_1$ is the first coordinate vector. The required size of $R$ may depend on $T,L,t_1$ and on the solution.
\end{lem}

\begin{proof}
We turn information on the mass in $B_L$, denoted by $M_L(t)$, into a pointwise bound in a ball centered at distance $3R$ from the origin. Write $\Omega_R=B_R(3Re_1)$. Choose a smooth function $0\le\phi\le1$ compactly supported in $B_1$, equal to one on $B_{1/2}$, and set
\[
 \phi_R(x)=\phi((x-3Re_1)/R).
\]
An estimate on $\Omega_R$ of the form $v(t,x)\ge h(t)\phi_R(x)$ gives the desired bound on the concentric ball of radius $R/2$, where $v(t,x)\ge h(t)$. To avoid a lower bound on the initial data in this distant ball we prescribe $h(t_1)=0$. The function $h(t)\phi_R$ alone cannot start increasing at a positive rate. Indeed, at $t_1$ its spatial derivatives, fractional Laplacian and reaction term vanish. If $h'(t_1)>0$, the time derivative is strictly positive wherever $\phi_R=1$, violating the subsolution inequality for all sufficiently short positive times.

We retain part of the solution near the origin in order to exploit its contribution to the fractional Laplacian. Choose a smooth cutoff $0\le\chi_L\le1$ equal to one on $B_L$ and supported in $B_{2L}$. Put
\[
 w(t,x)=\chi_L(x)v(t,x)+h(t)\phi_R(x),\qquad
 h(t)=cR^{-(N+\alpha)}\int_{t_1}^t M_L(r)\dd r .
\]
For large $R$ the first summand vanishes in $\Omega_R$ and leaves the target bound unchanged. The fractional Laplacian, however, integrates over the whole space. The values on $B_L$ contribute a negative term in $\Omega_R$ whose magnitude is at least a fixed multiple of $R^{-(N+\alpha)}M_L(t)$. For small $c$, part of this term cancels $h'\phi_R$ and the rest controls diffusion and absorption due to the distant cutoff.

\stage{Sign of the nonlocal contribution}
If $v$ vanishes identically both sides of \eqref{eq:tail} vanish. Assume henceforth that $v$ is nontrivial. For $R>2L$ and $x\in B_R(3Re_1)$ we have $2R<|x|<4R$. Since $\chi_L v$ is supported in $B_{2L}$, its time derivative and local spatial derivatives vanish near $x$. For $|y|<L$ we have $|x-y|\le4R+L<5R$ and $\chi_L(y)=1$. Retaining just the negative contribution in \eqref{eq:frac} from $B_L$ gives
\[
 \FracLap(\chi_L v)(t,x)
 =-c_{N,\al}\int\frac{\chi_L(y)v(t,y)}{|x-y|^{N+\alpha}}\dd y
 \le-c_{N,\al}5^{-(N+\alpha)}R^{-(N+\alpha)}M_L(t).
\]
Put $c_1=c_{N,\al}5^{-(N+\alpha)}$, $M^*=\int_{t_1}^T M_L(r)\dd r$ and $m_*=\min_{[t_1,T]}M_L(t)>0$. The last strict inequality follows from Lemma~\ref{lem:floor} and continuity on a compact interval. Choose $c=c_1/4$. Then $h\le cM^*R^{-(N+\alpha)}$ and $h'\phi_R\le cR^{-(N+\alpha)}M_L$. By \eqref{eq:fractscale}, in the distant ball we have
\begin{align*}
 w_t+\A w+\mu|\nabla w|^q
 &\le -(c_1-c)R^{-(N+\alpha)}M_L
       +h\big(AR^{-2}\norm{\Delta\phi}_\infty+R^{-\al}\norm{\FracLap\phi}_\infty\big)\\
 &\qquad+\mu h^qR^{-q}\norm{\nabla\phi}_\infty^q\\
 &\le R^{-(N+\alpha)}\Big[-(c_1-c)m_*+C cM^*(AR^{-2}+R^{-\al})\\
 &\hspace{6em}{}+C\mu(cM^*)^q R^{-(N+\alpha)(q-1)-q}\Big].
\end{align*}
The powers $-2,-\al,-(N+\alpha)(q-1)-q$ are negative. With $t_1,T,L$ fixed, choose $R$ large enough that the positive errors in brackets sum to at most $(c_1-c)m_*/2$. Then $w_t+\A w+\mu|\nabla w|^q\le0\le w^p$.

More explicitly, with $B=(c_1-c)m_*/6$ it suffices to require
\[
 R^2\ge CcM^*A/B,\qquad R^\al\ge CcM^*/B,\qquad
 R^{(N+\alpha)(q-1)+q}\ge C\mu(cM^*)^q/B.
\]
The number $M^*$ may be large and $m_*$ small, but once $T,L$ are fixed both are independent of $R$. Thus the three lower bounds are compatible.

Since $h(t_1)=0$, we have $w(t_1,\cdot)=\chi_Lv(t_1,\cdot)\le v(t_1,\cdot)$ on $\RN$. On $[t_1,T]\times(\RN\setminus\Omega_R)$ we have $w=\chi_Lv\le v$, which also gives the uniform condition at infinity. Lemma~\ref{lem:cmp} thus yields $w\le v$ on $[t_1,T]\times\Omega_R$. For $x\in B_{R/2}(3Re_1)$ we have $\phi_R(x)=1$ and $\chi_L(x)=0$, so $v(T,x)\ge w(T,x)=h(T)$. This proves \eqref{eq:tail}.
\end{proof}

\begin{prop}[Blow-up from the far-field bound]\label{prop:tail}
Property $\calB$ holds in either of the following cases.
\begin{enumerate}
\item
$1<p<p_0$ and $\ql(p)<q\le\qs(p)$.
\item
$p=p_0$ and $q=\qs(p_0)=\ql(p_0)>1$.
\end{enumerate}
\end{prop}
\begin{proof}
Since $\qs(p)/p=\al/(\al+p-1)<1$, we have $q<p$ in both cases. Thus Lemma~\ref{lem:shrink} is available. As $q\le\qs(p)$, Corollary~\ref{cor:ball} does not apply. We instead determine the height and radius from the far-field bound and check \eqref{eq:shrcond} term by term. Suppose there exists a nontrivial nonnegative global solution.

\stage{Case (i)}
Fix $0<t_1<T$ and $L>0$, and write $c_{T,L}=c\int_{t_1}^T M_L(t)\dd t>0$. By Lemma~\ref{lem:tail},
\[
 |x-3Re_1|<R/2\quad\Longrightarrow\quad v(T,x)\ge c_{T,L}R^{-(N+\alpha)}.
\]
The parameter $R$ is the cutoff scale. The ball on which $\phi_R$ equals one has radius $R/2$. Set $\widetilde v(t,y)=v(T+t,3Re_1+y)$ and choose $R_0=R/2$ and $h_0=c_{T,L}R^{-(N+\alpha)}$. For $|y|<R_0$ we have $\widetilde v(0,y)\ge h_0\ge h_0\Phi(y/R_0)$, and outside the ball we use nonnegativity. This verifies the initial ordering in Lemma~\ref{lem:shrink}, namely \eqref{eq:ball}. It remains to control the sum of the three error terms.

Write $C_L=c_{T,L}>0$. Substitution of $h_0,R_0$ into \eqref{eq:shrcond} gives
\begin{align*}
 Ah_0^{1-p}R_0^{-2}&=4A C_L^{1-p}R^{(N+\alpha)(p-1)-2},\\
 h_0^{1-p}R_0^{-\al}&=2^\al C_L^{1-p}R^{(N+\alpha)(p-1)-\al},\\
 \mu h_0^{q-p}R_0^{-q}&=2^q\mu C_L^{q-p}R^{(N+\alpha)(p-q)-q}.
\end{align*}
The first two exponents are negative since $(N+\alpha)(p-1)<(N+\alpha)(p_0-1)=\al<2$. The third is negative since $(N+\alpha)(p-q)-q=(N+\alpha+1)(\ql(p)-q)<0$. All terms tend to zero, so for large $R$ condition \eqref{eq:shrcond} follows. More explicitly, set $a_1=2-(N+\alpha)(p-1)$, $a_2=\al-(N+\alpha)(p-1)$ and $a_3=q-(N+\alpha)(p-q)$, and write $(b_1,b_2,b_3)=(4AC_L^{1-p},2^\al C_L^{1-p},2^q\mu C_L^{q-p})$. For each $i$ impose $R\ge(3b_i/\eps_0)^{1/a_i}$ together with the lower bound on the radius from Lemma~\ref{lem:tail}. Then $\sum b_iR^{-a_i}\le\eps_0$. Lemma~\ref{lem:shrink} gives $\Tmax\le T+C_L^{1-p}R^{(N+\alpha)(p-1)}/[\lambda(p-1)]<\infty$, a contradiction. Only one finite $R$ is needed, even though the lifespan bound increases with $R$.

\stage{Case (ii). The intersection point}
At $p=p_0$ and $q=\ql(p_0)$ the exponents $a_2$ and $a_3$ both vanish. With $T,L$ fixed, increasing the radius does not decrease the last two terms. We use the time integral in \eqref{eq:tail} to increase the coefficient of $R^{-(N+\alpha)}$.

Here $k=N+\alpha$ and $q=(N+2\alpha)/(N+\alpha+1)=1+(\al-1)/(N+\alpha+1)>1$, so $\al>1$ and $q<1+(\al-1)/(N+1)=\qF$. From $q(N+\alpha+1)=N+2\alpha$ we obtain $(\al-q)/(q-1)=N+\alpha$. Under the global existence assumption, for large $t$ the third line of \eqref{eq:floor} yields
\[
 \int_{B_{t^{1/\al}}}v(t)\ge |B_1|t^{N/\al}c_3\mu^{-1/(q-1)}t^{-(N+\alpha)/\al}
 =c_4/t .
\]
Since $q<p$, first choose $K$ so that $2K^{1-p}+\mu K^{q-p}<\eps_0$. Fix a time $t_1$ from which the mass estimate holds. Next choose $T$ and then $L$ so that
\[
 T\ge t_1\exp\!\left(\frac{2^{N+\alpha} K}{cc_4}\right),\qquad L\ge T^{1/\al}.
\]
Now $B_{t^{1/\al}}\subset B_L$ throughout the finite interval $t_1\le t\le T$. Hence
\begin{align*}
 M_L(t)&\ge\int_{B_{t^{1/\al}}}v(t,x)\dd x
 \ge c_4 t^{N/\al-(N+\alpha)/\al}=\frac{c_4}{t},\\
 c\int_{t_1}^T M_L(t)\dd t&\ge cc_4\log(T/t_1)\ge2^{N+\alpha} K .
\end{align*}
The radius $L$ depends on the chosen $T$. No estimate on a fixed small ball for all large times is needed. In Proposition~\ref{prop:log} the logarithm comes from integrating a reaction source in time. Here it comes from the accumulated contribution of the local mass to the nonlocal term.

Only after fixing $T,L$ do we choose $R$ large enough for \eqref{eq:tail} and $A(R/2)^{\al-2}\le1$ to hold. The lower bound on the distant ball is at least $cc_4R^{-(N+\alpha)}\log(T/t_1)\ge K(R/2)^{-(N+\alpha)}$. On the translated ball take the height $K(R/2)^{-(N+\alpha)}$. The three errors are
\[
 AK^{1-p}(R/2)^{\al-2},\qquad K^{1-p},\qquad
 \mu K^{q-p}(R/2)^{(N+\alpha)p-(N+\alpha+1)q}=\mu K^{q-p}.
\]
The last two terms no longer decay with $R$. Time integration permits us to take $K$ large, making both terms small because $1-p<0$ and $q-p<0$. Increasing $R$ then controls the first term. Thus for $R_0=R/2$ and $h_0=KR_0^{-(N+\alpha)}$ the left-hand side of \eqref{eq:shrcond} is bounded by $2K^{1-p}+\mu K^{q-p}<\eps_0$. Lemma~\ref{lem:shrink} gives $\Tmax\le T+h_0^{1-p}/[\lambda(p-1)]<\infty$, contradicting global existence.
\end{proof}

\section{Bounded supersolutions for small multiples of fixed profiles}\label{sec:barrier}
We work in the variables of \eqref{eq:N}. Suppose that $U$ is a strictly positive, continuous and uniformly bounded global supersolution. Given $0\not\equiv\varphi\in C_c^\infty$ with $\varphi\ge0$, set
\begin{equation}\label{eq:smalldom}
 m_\varphi=\min_{x\in\supp\varphi}U(0,x)>0,\qquad
 0<\eps\le m_\varphi/\norm{\varphi}_\infty .
\end{equation}
Then $\eps\varphi\le m_\varphi$ on the support and $\eps\varphi=0$ elsewhere. Lemma~\ref{lem:cmp} gives $0\le v\le U$ throughout the lifespan. If the maximal time were finite, Proposition~\ref{prop:local} would force the supremum norm to diverge, contrary to boundedness of $U$. Thus constructing one such $U$ proves $\calS$.

\subsection{A self-similar profile and its critical correction}
\begin{prop}[Supersolutions on the diffusion scale]\label{prop:one}
Let $p_0<p\le\pF$. Property $\calS$ holds in each of the following cases.
\begin{enumerate}
\item
$q<\qs(p)$.
\item
$q=\qs(p)>1$ and $\mu$ is sufficiently large.
\item
$p=\pF$ and $q=\qF>1$, for arbitrary $\mu>0$.
\end{enumerate}
\end{prop}

\begin{proof}
By the preceding comparison argument it suffices to find a single positive function $\overline v$, independent of the initial profile, satisfying for every $t>0,\ x\in\RN$,
\[
 \partial_t\overline v+\A\overline v+\mu|\nabla\overline v|^q\ge\overline v^p .
\]
We require $\overline v$ to be continuous and strictly positive at $t=0$ and uniformly bounded for $t\ge0$. For each fixed nonzero nonnegative $\varphi\in C_c^\infty$, the minimum of $\overline v(0,\cdot)$ on $\supp\varphi$ is then positive. We can choose the amplitude as in \eqref{eq:smalldom}.

The obstacle is the peak, where the gradient vanishes regardless of the absorption coefficient. We first identify the space and time scales of the profile. We then estimate the residual near the origin, in the far field and on the annulus between these regions.

\stage{Choice of scales}
Write $\tau=T+t$ and consider $h\tau^{-\beta}F(x/\tau^\gamma)$ with a positive profile $F$. The parameter $h$ controls the amplitude and the time shift $T>0$ ensures $\tau\ge T$. The time derivative, fractional diffusion and reaction carry the factors $\tau^{-\beta-1}$, $\tau^{-\beta-\al\gamma}$ and $\tau^{-p\beta}$, respectively. To balance them as $\tau$ grows we impose $\beta+1=\beta+\al\gamma=p\beta$. This gives $\gamma=1/\al$ and $\beta=1/(p-1)=k/\al$.

Accordingly set $y=x/\tau^{1/\al}$ and $\overline v=h\tau^{-k/\al}F(y)$. Since $y_t=-y/(\al\tau)$, the chain rule and \eqref{eq:fractscale} give
\begin{align*}
 \partial_t\overline v&=-\frac h\al\tau^{-1-k/\al}(kF+y\cdot\nabla F),&
 -A\Delta\overline v&=-Ah\tau^{-(k+2)/\al}\Delta F,\\
 \FracLap\overline v&=h\tau^{-1-k/\al}\FracLap F,&
 \overline v^p&=h^p\tau^{-kp/\al}F^p,\\
 \mu|\nabla\overline v|^q&=\mu h^q\tau^{-q(k+1)/\al}|\nabla F|^q .
\end{align*}
After division by $h\tau^{-1-k/\al}$ the time exponents of reaction and absorption are $1-k(p-1)/\al=0$ and $1+[k-q(k+1)]/\al=e/\al$, respectively. Thus the supersolution inequality is equivalent to
\begin{equation}\label{eq:self}
 \mathcal M_kF-A\tau^{1-2/\al}\Delta F+\mu h^{q-1}\tau^\nu|\nabla F|^q
 \ge h^{p-1}F^p,
\end{equation}
where
\[
 \mathcal M_kF=\FracLap F-\frac{kF+y\cdot\nabla F}{\al},\qquad
 \nu=\frac{e}{\al}=\frac{k+1}{\al}\big(\qs(p)-q\big).
\]
The structure of \eqref{eq:self} suggests a division into three regions. The gradient of a smooth radial profile vanishes at the origin. For the decaying profiles used here it also tends to zero at infinity. We shall choose a function $G$ for which $\mathcal M_kG\ge cG$ both near the origin and far away. On the intervening closed annulus $\mathcal M_kG$ may be negative, but $|\nabla G|$ has a strictly positive lower bound. The absorption term can therefore cover the negative part on this annulus. The same constants $h,T$ must work in all three regions. In case (iii) we use $G$ as a perturbation of the fractional heat kernel.
\stage{The profile}
Since $\al/(N+\alpha)<p-1\le\al/N$, we have $N\le k<N+\alpha$. Fix $k<m<N+\alpha$, for instance $m=(k+N+\alpha)/2$, and put
\[
 r=|y|,\qquad G(y)=V_m(y/\ell)=(1+r^2/\ell^2)^{-m/2},\qquad
 \mathcal M_kG=\FracLap G-\frac{kG+y\cdot\nabla G}{\al}.
\]
The inequality $m>k$ makes the drift contribution positive at infinity, while $m<N+\alpha$ makes the fractional term negligible relative to $G$. The parameter $\ell$ controls the curvature at the origin. We fix $\ell$ before choosing the two radii.

\stage{The central ball}
Since $V_m(0)=1$ and $V_m$ is even, the two translates in \eqref{eq:frac} agree at the origin. Denoting the area of the unit sphere by $\omega_{N-1}$, we obtain in polar coordinates
\begin{align*}
 L_m:=\FracLap V_m(0)
 &=c_{N,\al}\int_{\RN}\frac{1-(1+|z|^2)^{-m/2}}{|z|^{N+\al}}\dd z\\
 &=c_{N,\al}\omega_{N-1}\int_0^\infty
 \big[1-(1+\rho^2)^{-m/2}\big]\rho^{-1-\al}\dd\rho .
\end{align*}
For $0<\rho\le1$ we have $1-(1+\rho^2)^{-m/2}=(m/2)\int_0^{\rho^2}(1+z)^{-m/2-1}\dd z\le m\rho^2/2$. For $\rho\ge1$ the bracket is bounded by one. Hence
\[
 0<L_m\le c_{N,\al}\omega_{N-1}
 \left(\frac m2\int_0^1\rho^{1-\al}\dd\rho+\int_1^\infty\rho^{-1-\al}\dd\rho\right)
 =c_{N,\al}\omega_{N-1}\left(\frac{m}{2(2-\al)}+\frac1\al\right).
\]
Strict positivity follows from positivity of the integrand for every $\rho>0$. By \eqref{eq:fractscale} we have $\FracLap G(0)=\ell^{-\al}L_m$. Since $G(0)=1$ and $\nabla G(0)=0$,
\[
 a_0:=\mathcal M_kG(0)=\ell^{-\al}L_m-\frac{k}{\al}.
\]
Choose $0<\ell<(\al L_m/(2k))^{1/\al}$. Then $a_0>k/\al>0$. To pass from the origin to a ball, observe that $|\delta_z^2G(y)|\le\min\{\norm{D^2G}_\infty |z|^2,4\norm G_\infty\}$. After division by $|z|^{N+\alpha}$ the majorant is integrable, so dominated convergence gives continuity of $\FracLap G$. Since $G>0$, the quotient $\mathcal M_kG/G$ is continuous at the origin, where it equals $a_0$. Thus there exists $r_1>0$ such that
\[
 r\le r_1\quad\Longrightarrow\quad
 \left|\frac{\mathcal M_kG}{G}-a_0\right|\le a_0/2
 \quad\Longrightarrow\quad \mathcal M_kG\ge(a_0/2)G.
\]

\stage{The exterior region}
To compute the drift and the local diffusion, differentiate $\log G=-\frac m2\log(1+r^2/\ell^2)$. This gives
\begin{align*}
 \partial_iG&=-\frac{my_i}{\ell^2+r^2}G,\\
 \partial_{ij}G&=-\frac{m\delta_{ij}}{\ell^2+r^2}G
 +\frac{2my_iy_j}{(\ell^2+r^2)^2}G
 -\frac{my_i}{\ell^2+r^2}\partial_jG\\
 &=-\frac{m\delta_{ij}}{\ell^2+r^2}G+\frac{m(m+2)y_iy_j}{(\ell^2+r^2)^2}G .
\end{align*}
Multiplying the first identity by $y_i$ and summing, and taking $i=j$ and summing in the second, yields
\begin{equation}\label{eq:profileder}
 \frac{y\cdot\nabla G}{G}=-\frac{mr^2}{\ell^2+r^2},\qquad
 \frac{\Delta G}{G}=-\frac{mN}{\ell^2+r^2}+\frac{m(m+2)r^2}{(\ell^2+r^2)^2}.
\end{equation}
Using $r^2/(\ell^2+r^2)\le1$ in \eqref{eq:profileder}, we may take $C_\Delta=m(N+m+2)/\ell^2$ so that $|\Delta G|\le C_\Delta G$ everywhere. For the fractional term use $G\ge(1+r/\ell)^{-m}$ and Lemma~\ref{lem:weight} to obtain
\begin{align*}
 \frac{|\FracLap G(y)|}{G(y)}
 &=\ell^{-\al}\frac{|(\FracLap V_m)(y/\ell)|}{V_m(y/\ell)}\\
 &\le C\ell^{-\al}(1+r/\ell)^m
 \big[(1+r/\ell)^{-m-\al}+(1+r/\ell)^{-(N+\alpha)}\big]\\
 &= C\ell^{-\al}\big[(1+r/\ell)^{-\al}+(1+r/\ell)^{m-N-\alpha}\big].
\end{align*}
Both exponents are negative. Separating out the limiting value of the drift term gives
\[
 \frac{\mathcal M_kG}{G}
 =\frac{m-k}{\al}-\frac{m\ell^2}{\al(\ell^2+r^2)}+\frac{\FracLap G}{G}.
\]
Put $a_\infty=(m-k)/\al>0$. We need no sign assumption on $\FracLap G$ at infinity, since the preceding estimate controls its absolute value relative to $G$. Choose $r_2>r_1$ sufficiently large that
\[
 \frac{m\ell^2}{\al(\ell^2+r_2^2)}\le\frac{a_\infty}4,\qquad
 C\ell^{-\al}\big[(1+r_2/\ell)^{-\al}+(1+r_2/\ell)^{m-N-\alpha}\big]\le\frac{a_\infty}4 .
\]
Both left-hand sides decrease with the radius. Thus for $r\ge r_2$ we have $\mathcal M_kG/G\ge a_\infty/2$. Set $c=\min\{a_0,a_\infty\}/2$. The same lower bound $cG$ now holds for $r\le r_1$ and $r\ge r_2$.

\stage{The intervening annulus}
Let $E=\{y:r_1\le |y|\le r_2\}$. The preceding positivity estimates cannot extend across $E$. In fact $\mathcal M_kG$ must be negative somewhere in $E$. Indeed $m>N$, so $G,D^2G$ are integrable. Taylor's formula with integral remainder and translation invariance give
\[
 \int |\delta_z^2G(y)|\dd y
 \le\min\big\{|z|^2\norm{D^2G}_1,4\norm G_1\big\}.
\]
Integrating on $|z|\le1$ and $|z|>1$ after division by $|z|^{N+\alpha}$ gives the upper bound $\omega_{N-1}(\norm{D^2G}_1/(2-\al)+4\norm G_1/\al)$. We may therefore interchange the integrals. For fixed $z$ we have $\int[2G(y)-G(y+z)-G(y-z)]\dd y=0$, whence $\int\FracLap G=0$. By $\operatorname{div}(yG)=NG+y\cdot\nabla G$ and the divergence theorem,
\[
 \int_{B_L}y\cdot\nabla G
 =\omega_{N-1}L^NG(L)-N\int_{B_L}G
 \longrightarrow -N\int_{\RN}G ,
\]
since $L^NG(L)\le\ell^m L^{N-m}\to0$ and $|y\cdot\nabla G|\le mG$. Consequently,
\[
 \int_{\RN}\mathcal M_kG
 =-\frac{k-N}{\al}\int_{\RN}G\le0 .
\]
The integral of $\mathcal M_kG$ is positive over each of the inner and outer regions but nonpositive over the whole space. Its integral over $E$ must therefore be negative. Even an arbitrarily small reaction coefficient cannot yield the required inequality from $\mathcal M_kG$ alone.

The annulus stays away from both zero and infinity. Since $G'(r)=-mrG(r)/(\ell^2+r^2)<0$ for $r>0$, we have
\[
 |\nabla G(y)|=\frac{mrG(r)}{\ell^2+r^2}
 \ge\frac{mr_1G(r_2)}{\ell^2+r_2^2}=:c_1>0,\qquad
 B=\max_E|\mathcal M_kG|<\infty .
\]
Thus the absorption term in \eqref{eq:self} is bounded below on $E$ by $\mu h^{q-1}\tau^\nu c_1^q$, whereas $\mathcal M_kG\ge-B$. The constants $B,c_1$ have been fixed independently of $h,T$.

\stage{Parameters in cases (i) and (ii)}
Take $F=G$. First choose $h$ so that $h^{p-1}\le c/3$, then $T$ so that $AC_\Delta T^{1-2/\al}\le c/3$. For example, take
\[
 h=\min\{1,(c/3)^{1/(p-1)}\},\qquad
 T\ge\max\{1,(3AC_\Delta/c)^{\al/(2-\al)}\}.
\]
Since $1-2/\al<0$, for all $\tau\ge T$ we have $\tau^{1-2/\al}\le T^{1-2/\al}$. Outside $E$ use $\mathcal M_kG\ge cG$, $|\Delta G|\le C_\Delta G$ and $G^p\le G$ to obtain
\[
 \mathcal M_kG-A\tau^{1-2/\al}\Delta G+\mu h^{q-1}\tau^\nu|\nabla G|^q-h^{p-1}G^p
 \ge (c-AC_\Delta T^{1-2/\al}-h^{p-1})G\ge cG/3 .
\]

On $E$ we have $\nu\ge0$, so the same difference is bounded below by
\[
 -B-c/3-1+\mu h^{q-1}T^\nu c_1^q .
\]
For $\nu>0$ it suffices to impose also $T\ge[(B+c/3+1)/(\mu h^{q-1}c_1^q)]^{1/\nu}$. For $\nu=0$ it suffices to take $\mu\ge(B+c/3+1)/(h^{q-1}c_1^q)$, independently of $A$.

The three losses on the annulus come from $\mathcal M_kG\ge-B$, $-A\tau^{1-2/\al}\Delta G\ge-(c/3)G\ge-c/3$ and $-h^{p-1}G^p\ge-1$. For $\nu>0$ increasing $T$ also improves the exterior estimates. Thus the larger of the lower bounds on the time shift works everywhere. For $\nu=0$ the threshold on $\mu$ is independent of $A$ but cannot accommodate arbitrarily small $\mu$. This motivates the change of profile below.

\stage{Case (iii). The critical correction}
Now $k=N,\ \nu=0$. Let $P=K_1$. By \eqref{eq:scalK},
\[
 \partial_t K_t\big|_{t=1}=-\frac{NP+y\cdot\nabla P}\al,\qquad
 (\partial_t+\FracLap)K_t=0 .
\]
The multiplier derivative $-|\xi|^\al e^{-t|\xi|^\al}$ cancels the fractional multiplier applied to the heat kernel. This proves the second identity and hence $\mathcal M_NP=0$.

With $F=P$ alone the principal linear term vanishes, and $\nabla P(0)=0$. The local diffusion at the origin decays as $\tau\to\infty$, so it cannot control $h^{p-1}P(0)^p$ for all times. Adding $\eta G$ requires $h^{p-1}$ to be small compared to $\eta$ outside the annulus, and $\eta$ to be small compared to $\mu h^{q-1}$ inside. These two requirements determine the order of the correction.

Take
\[
 F=P+\eta G,\qquad \eta=h^\omega,\qquad q-1<\omega<p-1.
\]
Such an $\omega$ exists since $q=(N+\al)/(N+1)<(N+\al)/N=p$. For each fixed $\mu>0$,
\[
 \frac{h^{p-1}}{\eta}=h^{p-1-\omega}\longrightarrow0,\qquad
 \frac{\eta}{\mu h^{q-1}}=\mu^{-1}h^{\omega-q+1}\longrightarrow0
 \quad (h\downarrow0).
\]
The first limit makes the reaction small compared with the positive correction near the origin and in the exterior. The second allows absorption to cover the negative part of the correction on the annulus. For this we need a gradient bound from below independent of $h$.

By Lemma~\ref{lem:kernel}, $m<N+\alpha$ and $1+r/\ell\le\max(1,\ell^{-1})(1+r)$, we have $P+|\Delta P|\le C(1+r)^{-(N+\alpha)}\le C_P G$. If $0<h\le1$ then $\eta\le1$, so
\[
 F^p\le(C_P+1)^pG^p\le(C_P+1)^pG,\qquad
 |\Delta F|\le(C_P+C_\Delta)G .
\]
Take $C_2=\max\{(C_P+1)^p,C_P+C_\Delta\}$. Outside $E$, $\mathcal M_NF=\eta\mathcal M_NG\ge c\eta G$. On $E$, $\mathcal M_NF\ge-B\eta$. The radial derivatives are both negative, so on the annulus
\[
 |\nabla F|=|P'(r)|+\eta|G'(r)|
 \ge\min_{r_1\le r\le r_2}|P'(r)|=:c_2>0 .
\]
The last inequality follows from $r_1>0$ and the continuity and strict negativity of $P'$ on this interval by Lemma~\ref{lem:kernel}.
First impose $C_2 h^{p-1}\le c\eta/3$ and $(B+c)\eta\le\mu h^{q-1}c_2^q$. Since $1-2/\al<0$, we can then take $T$ so that $C_2AT^{1-2/\al}\le c\eta/3$. Solving these three inequalities, it suffices to take successively
\begin{align*}
 0<h&\le\min\left\{1,\left(\frac c{3C_2}\right)^{1/(p-1-\omega)},
 \left(\frac{\mu c_2^q}{B+c}\right)^{1/(\omega-q+1)}\right\},\\
 T&\ge\max\left\{1,\left(\frac{3C_2A}{c\eta}\right)^{\al/(2-\al)}\right\}.
\end{align*}
Denote the left-hand side of \eqref{eq:self} minus the right-hand side by $\mathscr D(F)$. Substituting the bounds above gives
\begin{align*}
 y\notin E:\quad \mathscr D(F)
 &\ge c\eta G-C_2 AT^{1-2/\al}G-C_2h^{p-1}G\ge(c\eta/3)G ,\\
 y\in E:\quad \mathscr D(F)
 &\ge-B\eta-C_2 AT^{1-2/\al}G-C_2h^{p-1}G+\mu h^{q-1}c_2^q\\
 &\ge-B\eta-2c\eta/3+(B+c)\eta=c\eta/3 .
\end{align*}

\stage{Comparison with the initial datum}
For either profile the three estimates cover $\RN$. Multiplication by the positive factor $h\tau^{-1-k/\al}$ gives $\mathcal R[\overline v]\ge0$. If $\supp\varphi\subset B_L$ and $\varphi\not\equiv0$ we may take
\[
 \eps_0=\frac{hT^{-k/\al}}{\norm\varphi_\infty}
 \min_{|y|\le L/T^{1/\al}}F(y)>0 .
\]
For $|x|\le L$ we have $|x/T^{1/\al}|\le L/T^{1/\al}$ and hence $\eps_0\varphi(x)\le\overline v(0,x)$. For $|x|>L$ the same ordering holds because $\varphi(x)=0$. For every $0<\eps\le\eps_0$ comparison now yields
\[
 0\le v(t,x)\le\overline v(t,x)\le h(T+t)^{-k/\al}\norm F_\infty
 \le hT^{-k/\al}\norm F_\infty,\qquad 0\le t<\Tmax .
\]
If $\Tmax<\infty$, the last bound, independent of $t$, contradicts Proposition~\ref{prop:local}. Thus $\Tmax=\infty$, and the preceding bound also gives $\norm{v(t)}_\infty\to0$. Using the profile $\varphi(b^{1/\al}\,\cdot)$ yields $\calS$ in the original variables.
\end{proof}

\subsection{Independent scales for the peak and the tail}
\begin{prop}[A two-scale supersolution]\label{prop:two}
If $1<p<p_0$ and $q\le\ql(p)$, or if $p=p_0$ and $q<\ql(p)$, then $\calS$ holds.
\end{prop}

In Proposition~\ref{prop:one} the inequalities $k<m<N+\alpha$ ensured that the drift was positive at infinity and that the fractional term was small relative to the profile. No such exponent exists when $k\ge N+\alpha$. We prescribe a tail of order $|x|^{-(N+\alpha)}$ and use separate radii for the peak and the tail. For a peak of height $h$ and width $\rho$ the fractional term is of order $h\rho^{-\al}$. Balancing it against $h^p$ requires $\rho$ to be of order $h^{-1/k}$. Far from the origin we prescribe the value $hR^{N+\alpha}|x|^{-(N+\alpha)}$. The outer radius $R$ will make $hR^{N+\alpha}$ increase in time, so that the positive time derivative offsets the negative contribution of fractional diffusion.
\begin{proof}
\pstart{Choice of radii}
Let $h'=-h^p$ with $h(0)=h_0>0$. Separation of variables gives $h(t)^{1-p}-h_0^{1-p}=(p-1)t$, whence $h=(h_0^{1-p}+(p-1)t)^{-1/(p-1)}$. Set $\rho=c h^{-1/k}$ for a small constant $c>0$ to be fixed below. We seek an outer radius $R=R(t)$ such that
\begin{align}
 &\sup_{t\ge0}\rho/R\to0\quad(h_0\downarrow0),\qquad
 0\le R'/R\le C h^{p-1},\label{eq:radii1}\\
 &\frac{(hR^{N+\alpha})'}{hR^{N+\alpha}}\ge M_1 R^{-\al},\qquad
 \mu(h/R)^q\ge M_2 h^p .\label{eq:radii2}
\end{align}
We may prescribe $M_1,M_2$ arbitrarily large in advance. The constant $C$ in \eqref{eq:radii1} is independent of their size.

To see why these conditions arise, consider the region $|x|\ge2R$. If $U=hR^{N+\alpha}|x|^{-(N+\alpha)}$, then at each fixed $x$ we have
\[
 \frac{U_t}{U}=\frac{h'}h+(N+\alpha)\frac{R'}R,\qquad
 \frac{\mu|\nabla U|^q}{U^p}
 =(N+\alpha)^q\mu h^{q-p}R^{-q}(|x|/R)^{(N+\alpha)p-(N+\alpha+1)q}.
\]
The first quantity must compensate for a relative loss of order $O(R^{-\al})$. For $q\le\ql(p)$ the second quantity is nondecreasing in $|x|/R$, so only its coefficient needs to be controlled. Near the peak, $\rho=c h^{-1/k}$ gives $h\rho^{-\al}=c^{-\al}h^p$. This leads to \eqref{eq:radii1} and \eqref{eq:radii2} before the profile is specified.

\stage{The critical radius}
If $p=p_0$ then $k=N+\alpha$. From $q<\ql(p)$ we get $q(N+\alpha+1)<(N+\alpha)p$, or $(p-q)/q>1/(N+\alpha)$. Take $1/(N+\alpha)<\delta<(p-q)/q$ and set $R=h^{-\delta}$. Logarithmic differentiation of $R$ and $hR^{N+\alpha}$ yields
\begin{align*}
 \frac{\rho}{R}&=ch^{\delta-1/(N+\alpha)}\le ch_0^{\delta-1/(N+\alpha)},&
 \frac{R'}R&=-\delta\frac{h'}h=\delta h^{p-1},\\
 \frac{(hR^{N+\alpha})'}{hR^{N+\alpha}}&=[1-(N+\alpha)\delta]\frac{h'}h=[(N+\alpha)\delta-1]h^{p-1},&
 R^{-\al}&=h^{\al\delta}.
\end{align*}
Since $\al\delta>p-1$ and $q(1+\delta)<p$,
\[
 \frac{(hR^{N+\alpha})'/(hR^{N+\alpha})}{R^{-\al}}\ge [(N+\alpha)\delta-1]h_0^{p-1-\al\delta},
 \qquad
 \frac{\mu(h/R)^q}{h^p}\ge\mu h_0^{q(1+\delta)-p}.
\]
Both lower bounds tend to infinity as $h_0\downarrow0$. They therefore exceed $M_1,M_2$, respectively, for a choice of $h_0$ independent of $t$.

At $q=\ql(p)$ the condition $q(1+\delta)\le p$ would force $\delta\le1/(N+\alpha)$, which is incompatible with $\delta>1/(N+\alpha)$. For $p<p_0$, however, $1/k<1/(N+\alpha)$. This leaves room to keep $hR^{N+\alpha}$ bounded while still ensuring $\rho/R\to0$.

\stage{The subcritical radius}
Suppose $p<p_0$, so $k>N+\alpha$. Take $R=(B/h)^{1/(N+\alpha)}$, $B(0)=B_0>0$ and $\frac{B'}B=M_1R^{-\al}=M_1(h/B)^{\al/(N+\alpha)}$. Now $hR^{N+\alpha}=B$, so the first inequality of \eqref{eq:radii2} holds with equality. By the chain rule,
\[
 (B^{\al/(N+\alpha)})'=\frac{\al}{N+\alpha}B^{\al/(N+\alpha)}\frac{B'}B
 =\frac{\al M_1}{N+\alpha}h^{\al/(N+\alpha)}.
\]
Set $\lambda=1+\al/(N+\alpha)-p=p_0-p>0$. Integrating in time and changing variables from $s$ to $z=h(s)$, with $\dd z=-z^p\dd s$, we obtain
\begin{equation}\label{eq:massradius}
 \begin{aligned}
 B(t)^{\al/(N+\alpha)}-B_0^{\al/(N+\alpha)}
 &=\frac{\al M_1}{N+\alpha}\int_{h(t)}^{h_0} z^{\al/(N+\alpha)-p}\dd z\\
 &=\frac{\al M_1}{N+\alpha}\frac{h_0^\lambda-h(t)^\lambda}{\lambda}.
 \end{aligned}
\end{equation}
First choose $B_0>0$ so that $\mu(2B_0)^{-q/(N+\alpha)}\ge M_2$. Then take $0<h_0\le1$ such that
\[
 \frac{\al M_1}{(N+\alpha)\lambda}h_0^\lambda\le(2^{\al/(N+\alpha)}-1)B_0^{\al/(N+\alpha)},
 \qquad M_1B_0^{-\al/(N+\alpha)}h_0^\lambda\le1 .
\]
The first condition and \eqref{eq:massradius} give $B_0\le B\le2B_0$. The second gives $M_1R^{-\al}\le M_1 B_0^{-\al/(N+\alpha)}h^\lambda h^{p-1}\le h^{p-1}$. Thus
\begin{align*}
 \frac{R'}R&=\frac{1}{N+\alpha}\left(\frac{B'}B-\frac{h'}h\right)
 \le\frac{2}{N+\alpha} h^{p-1},\\
 \frac{\rho}{R}&=cB^{-1/(N+\alpha)}h^{1/(N+\alpha)-1/k}
 \le cB_0^{-1/(N+\alpha)}h_0^{1/(N+\alpha)-1/k}.
\end{align*}
The exponent of $h_0$ on the right is positive, so the ratio of the two scales tends to zero uniformly. Also $q\le\ql(p)$ is equivalent to $q(1+1/(N+\alpha))-p\le0$, whence
\[
 \frac{\mu(h/R)^q}{h^p}=\mu B^{-q/(N+\alpha)}h^{q(1+1/(N+\alpha))-p}
 \ge\mu(2B_0)^{-q/(N+\alpha)}\ge M_2 .
\]
At $q=\ql(p)$ the power of $h$ vanishes. Decreasing $h$ alone cannot increase the ratio. We must first choose $B_0$ small and then use \eqref{eq:massradius} to take $h_0$ small enough that $B(t)\le2B_0$ for all $t$.

More explicitly we may take $0<B_0\le(\mu/M_2)^{(N+\alpha)/q}/2$. Although a small $B_0$ increases $B_0^{-1/(N+\alpha)}$, we have $1/(N+\alpha)-1/k>0$. Given $\eps_*>0$, imposing $h_0\le(\eps_* B_0^{1/(N+\alpha)}/c)^{1/(1/(N+\alpha)-1/k)}$ gives $\rho/R\le\eps_*$. If $p=p_0$, the integral in \eqref{eq:massradius} would become $\int_{h(t)}^{h_0}z^{-1}\dd z=\log(h_0/h(t))$ and we could no longer guarantee $B\le2B_0$. This is exactly the logarithmic accumulation seen in Proposition~\ref{prop:tail}(ii).

\stage{Smoothing the profile}
Choose a positive smooth function $l(r)$ equal to one near zero and, for $r\ge2$, equal to $(N+\alpha)r^{-(N+\alpha+1)}$. Put $F(r)=\int_r^\infty l(z)\dd z$. Near zero $F$ is a constant minus $r$. For $r\ge2$ it equals $r^{-(N+\alpha)}$, and $-F'\ge c_1>0$ on $[0,2]$. Choose a smooth nondecreasing function $g\colon[0,\infty)\to[0,\infty)$ that is constant near zero and satisfies $g(r)=r$ for $r\ge1$. For example, take $g(r)=r\zeta(r)$, where $\zeta$ is a smooth nondecreasing cutoff equal to zero on $[0,1/4]$ and to one on $[3/4,\infty)$. Put $\eps=\rho/R$ and write $z=r/\eps$, $w=\eps g(z)$ and $F_\eps(r)=F(w)$. Since $\partial_r w=g'(z)$ and $\partial_\eps w=g(z)-zg'(z)$,
\begin{align}
 F_\eps'(r)&=F'(w)g'(z),&
 F_\eps''(r)&=F''(w)g'(z)^2+\eps^{-1}F'(w)g''(z),\notag\\
 \partial_\eps F_\eps(r)&=F'(w)[g(z)-zg'(z)],&
 F_\eps'(r)/r&=\eps^{-1}F'(w)\,g'(z)/z.\label{eq:profileeps}
\end{align}
The quotient $g'(z)/z$ vanishes near zero and for $z\ge1$ equals $1/z$. It is bounded on the intervening compact interval. Also $g-zg'$ vanishes for $z\ge1$, and $g',g''$ are bounded. Thus for $0<\eps\le1$,
\[
 |F_\eps'|+|\partial_\eps F_\eps|\le C,\qquad
 |F_\eps''|+|F_\eps'/r|\le C/\eps,\qquad F_\eps=F\ (r\ge\eps).
\]
Choose a smooth radially nonincreasing function $0\le\psi\le1$ equal to one on $B_2$ and zero outside $B_3$. If $|y|\le1$, then $\psi(y)-\psi(z)\ge0$ for every $z$, and the difference equals one for $3\le|z|\le4$. Since $|y-z|\le5$ there,
\[
 \FracLap\psi(y)=c_{N,\al}\int\frac{\psi(y)-\psi(z)}{|y-z|^{N+\alpha}}\dd z
 \ge c_{N,\al}5^{-(N+\alpha)}(|B_4|-|B_3|)=:c_2>0 .
\]
Define the candidate supersolution by
\begin{equation}\label{eq:double}
 U(t,x)=h(t)\big[F_\eps(|x|/R)+\psi(x/\rho)\big].
\end{equation}
To differentiate \eqref{eq:double} in time, write $r=|x|/R$ and $y=x/\rho$. Then
\[
 r_t=-rR'/R,\quad y_t=-y\rho'/\rho,\quad
 \rho'/\rho=-h'/(kh)=h^{p-1}/k,\quad
 \eps'=\eps(\rho'/\rho-R'/R).
\]
By \eqref{eq:radii1} and \eqref{eq:profileeps},
\begin{align}
 U_t={}&-h^p\big[F_\eps(r)+\psi(y)\big]\notag\\
 &+h\left[(\partial_\eps F_\eps)(r)\eps'
 -rF_\eps'(r)\frac{R'}R-y\cdot\nabla\psi(y)\frac{\rho'}{\rho}\right].\label{eq:doubletime}
\end{align}
For $r\le2$ we have $|rF_\eps'|\le 2C$ and $|y\cdot\nabla\psi|\le3\norm{\nabla\psi}_\infty$. Since $|\eps'|\le C\eps h^{p-1}$ and $U\le h(F(0)+1)$, there is a constant independent of $c,M_1,M_2,h_0$, denoted by $C_U$, such that
\begin{equation}\label{eq:utdouble}
 |U_t|+U^p\le C_U h^p\qquad(|x|\le2R).
\end{equation}

To track the dependence of this bound, suppose $R'/R\le C_Rh^{p-1}$. Then $|\eps'|\le\eps(1/k+C_R)h^{p-1}$. Let $C_F$ bound $|F_\eps'|$ and $|\partial_\eps F_\eps|$. By \eqref{eq:doubletime}, for $r\le2$ and $\eps\le1$,
\[
 \frac{|U_t|}{h^p}\le F(0)+1+C_F(1/k+C_R)+2C_FC_R+\frac3k\norm{\nabla\psi}_\infty .
\]
Adding $(F(0)+1)^p$ to the right-hand side gives an admissible value of $C_U$. The two choices of radius allow $C_R=\delta$ and $C_R=2/(N+\alpha)$, respectively. Thus we can fix $C_U$ before choosing $M_1,M_2$.

\stage{The inner ball}
On scale $\rho$ put $f_\eps(y)=F_\eps(\eps|y|)$. For a radial function $P(y)=P_0(|y|)$ write $e_y=y/|y|$. Then
\[
 \nabla P=P_0' e_y,\qquad
 D^2P=P_0''e_y\otimes e_y+\frac{P_0'}{|y|}(I-e_y\otimes e_y).
\]
Substituting $P_0'=\eps F_\eps'(\eps |y|)$ and $P_0''=\eps^2 F_\eps''(\eps |y|)$ into the derivative formulas and using \eqref{eq:profileeps} gives $\norm{f_\eps}_\infty\le C$ and $\norm{\nabla f_\eps}_\infty+\norm{D^2 f_\eps}_\infty\le C\eps$. The profile is constant near zero, so these bounds extend to the origin. For $|z|\le1$ we use \eqref{eq:taylor}, for $1<|z|\le\eps^{-1}$ the first derivative bound, and for $|z|>\eps^{-1}$ the uniform bound on the function. Summing gives
\begin{align}
 \norm{\FracLap f_\eps}_\infty
 &\le C\left(\eps\int_0^1r^{1-\al}\dd r+
 \eps\int_1^{1/\eps}r^{-\al}\dd r+\int_{1/\eps}^\infty r^{-1-\al}\dd r\right)\notag\\
 &=C\left[\frac{\eps}{2-\al}+\frac{\eps^\al}\al+
 \begin{cases}
 (\eps^\al-\eps)/(1-\al),&\al\ne1,\\
 \eps\log(1/\eps),&\al=1
 \end{cases}\right]=:\omega(\eps)\longrightarrow0.\label{eq:fep}
\end{align}

The middle integral is at most $\eps^\al/(1-\al)$ for $\al<1$ and $\eps/(\al-1)$ for $\al>1$. When $\al=1$ take $z=1/\eps$ and use $\log z/z\to0$. Here the split concerns the increment $z$ in the singular integral. The three regions in the verification of the differential inequality concern the observation point $x$.

Since $U=h(f_\eps+\psi)(x/\rho)$, the scaling identity \eqref{eq:fractscale} gives
\begin{equation}\label{eq:AUinner}
 \frac{\A U}{h\rho^{-\al}}=
 \FracLap f_\eps(y)+\FracLap\psi(y)-A\rho^{\al-2}(\Delta f_\eps(y)+\Delta\psi(y)).
\end{equation}
For $|x|\le\rho$ the right-hand side is bounded below by $c_2-\omega(\eps)-CA\rho^{\al-2}$. First fix $c>0$ so that $c_2c^{-\al}/2\ge C_U$. Since $\rho\ge c h_0^{-1/k}$ and $\sup_t\eps(t)\to0$, we can ensure, by taking $h_0$ sufficiently small at the end, that $\omega(\eps)+CA\rho^{\al-2}\le c_2/2$. Hence
\[
 \A U\ge \frac{c_2}2 h(c h^{-1/k})^{-\al}
 =\frac{c_2}2 c^{-\al}h^{1+\al/k}\ge C_Uh^p\ge |U_t|+U^p .
\]
We used $1+\al/k=p$. Thus $\mathcal R[U]\ge0$ in the inner ball.

\stage{The intermediate annulus}
For $\rho\le|x|\le2R$ we have $\eps\le r\le2$. Writing $\psi(y)=\psi_0(|y|)$, we have $\psi_0'\le0$ and $F_\eps'=F'\le-c_1$. Consequently,
\[
 |\nabla U|=h\left|\frac{F'(r)}R+\frac{\psi_0'(|y|)}\rho\right|\ge c_1h/R .
\]

The absolute values add because both radial derivatives are nonpositive. A bound on just one derivative without the sign of the other would not suffice. Moreover, \eqref{eq:AUinner} is an identity valid without the restriction $|y|\le1$. On the annulus we replace the lower bound $\FracLap\psi\ge c_2$ by $\norm{\FracLap\psi}_\infty<\infty$, which allows us to estimate the absolute value on the same inner scale.

Take absolute values in \eqref{eq:AUinner}, use \eqref{eq:fep} and choose $h_0$ so that $A\rho^{\al-2}\le1$. This yields $|\A U|\le C_3 h\rho^{-\al}=C_3c^{-\al}h^p$ with $C_3$ independent of $M_1,M_2$. By \eqref{eq:radii2} and \eqref{eq:utdouble},
\[
 \mathcal R[U]\ge -C_Uh^p-C_3c^{-\al}h^p+\mu c_1^q(h/R)^q
 \ge[c_1^qM_2-C_U-C_3c^{-\al}]h^p .
\]
It therefore suffices to impose $M_2\ge(C_U+C_3c^{-\al})/c_1^q$.

\stage{The exterior region}
Take $\eps\le1/6$. Return to the outer scale $\xi=x/R$ and set $P_\eps(\xi)=F_\eps(|\xi|)+\psi(\xi/\eps)$. For $r=|\xi|\ge2$ we have $P_\eps(\xi)=r^{-(N+\alpha)}$, and
\[
 \norm{P_\eps}_1\le |B_2|F(0)+\omega_{N-1}\int_2^\infty z^{-1-\alpha}\dd z+\eps^N\norm\psi_1
 \le |B_2|F(0)+\omega_{N-1}2^{-\al}/\al+\norm\psi_1.
\]
We need an estimate independent of $\eps$. For $|z|<r/2$ we have $|\xi\pm\tau z|\ge r/2\ge1$ along the segment. Thus $\psi(\cdot/\eps)=0$ and $F_\eps=F$ there. On $1\le|\xi|\le 2$ the second derivatives of $F$ are bounded. For $|\xi|\ge2$ use $(r^{-(N+\alpha)})'=-(N+\alpha)r^{-(N+\alpha+1)}$ and $(r^{-(N+\alpha)})''=(N+\alpha)(N+\alpha+1)r^{-(N+\alpha+2)}$. The Hessian along the segment is therefore bounded by $C r^{-(N+\alpha+2)}$. Splitting as in \eqref{eq:split} yields
\begin{align*}
 \int_{|z|<r/2}\frac{|\delta_z^2P_\eps(\xi)|}{|z|^{N+\alpha}}\dd z
 &\le Cr^{-(N+\alpha+2)}(r/2)^{2-\al}\le Cr^{-(N+2\alpha)},\\
 \int_{|z|\ge r/2}\frac{|\delta_z^2P_\eps(\xi)|}{|z|^{N+\alpha}}\dd z
 &\le 2r^{-(N+\alpha)}\frac{\omega_{N-1}}{\al}(r/2)^{-\al}
 +2(2/r)^{N+\alpha}\norm{P_\eps}_1\le Cr^{-(N+\alpha)}.
\end{align*}

The global quantity $\norm{D^2P_\eps}_\infty$ may increase as $\eps\downarrow0$. We avoid it because for small increments the support of $\psi(\cdot/\eps)$ has radius at most $3\eps\le1/2$ and is disjoint from the segment. For large increments both translated terms are estimated by
\[
 \int_{|z|\ge r/2}|z|^{-(N+\alpha)}|P_\eps(\xi\pm z)|\dd z
 \le(2/r)^{N+\alpha}\int_{\RN}|P_\eps(w)|\dd w .
\]
All constants are therefore independent of $\eps$.

For the local term $\Delta r^{-(N+\alpha)}=(N+\alpha)(\alpha+2)r^{-(N+\alpha+2)}$. Thus if $AR^{\al-2}\le1$,
\[
 |\A U|\le C h(AR^{-2}r^{-(N+\alpha+2)}+R^{-\al}r^{-(N+\alpha)})\le C_4R^{-\al}U .
\]
Moreover $U=hR^{N+\alpha}|x|^{-(N+\alpha)}$, so $U_t/U=(hR^{N+\alpha})'/(hR^{N+\alpha})\ge M_1 R^{-\al}$. Choosing $M_1\ge C_4$ gives $U_t+\A U\ge0$. For the two remaining terms we use $|\nabla U|=(N+\alpha)hR^{-1}r^{-(N+\alpha+1)}$ and obtain
\[
 \frac{\mu|\nabla U|^q}{U^p}=(N+\alpha)^q\frac{\mu(h/R)^q}{h^p}r^{(N+\alpha)p-q(N+\alpha+1)}
 \ge (N+\alpha)^q M_2\ge1 .
\]
Here we used $q\le\ql(p)$ and required also $M_2\ge (N+\alpha)^{-q}$. Thus $\mathcal R[U]\ge0$ in the exterior region as well.

At $r=2$ the identity $F=r^{-(N+\alpha)}$ matches the interior profile to all orders by smoothness. At $r=\eps$ we have $r/\eps=1$ and $g$ joins the identity smoothly. No boundary terms arise at either interface. Collecting the parameter restrictions, we may take
\[
 c\le(c_2/(2C_U))^{1/\al},\qquad M_1\ge C_4,\qquad
 M_2\ge\max\{(N+\alpha)^{-q},(C_U+C_3c^{-\al})/c_1^q\}.
\]
As $h_0$ decreases, $\rho\ge c h_0^{-1/k}\to\infty$, and $\rho/R\le1/6$ implies $R\ge6\rho$. Since $\al-2<0$, both $A\rho^{\al-2}$ and $AR^{\al-2}$ can be made uniformly small.

Fix the profiles first, then $c$ and $M_1,M_2$, followed by $B_0$ if $p<p_0$. Finally choose $h_0$ small enough to meet the remaining requirements simultaneously. The bound $0<U\le h(t)(F(0)+1)\le h_0(F(0)+1)$ and \eqref{eq:smalldom} imply $\calS$.
\end{proof}

\begin{rem}[Decay from the two explicit supersolutions]\label{rem:rate}
In the parameter ranges covered directly by Propositions~\ref{prop:one} and~\ref{prop:two}, for each nonnegative $\varphi\in C_c^\infty(\RN)$ there are $\eps_0,C>0$ such that the solution of the original problem with datum $\eps\varphi$ satisfies
\[
 \norm{u_{\eps\varphi}(t)}_\infty\le C(1+t)^{-1/(p-1)}
 \qquad(t\ge0,\ 0<\eps\le\eps_0).
\]
Indeed, the first supersolution has supremum norm $h\norm F_\infty(T+t)^{-k/\al}$, where $k/\al=1/(p-1)$ and $T+t\ge\min\{T,1\}(1+t)$. For the two-scale supersolution \eqref{eq:double}, the bounds $0\le F_\eps\le F(0)$ and $0\le\psi\le1$ give
\[
 \norm{U(t)}_\infty\le (F(0)+1)h(t)
 =(F(0)+1)\big[h_0^{1-p}+(p-1)t\big]^{-1/(p-1)} .
\]
The quantity in brackets is at least $\min\{h_0^{1-p},p-1\}(1+t)$. Apply Lemma~\ref{lem:cmp} and undo the spatial change of variables. The constants may depend on the fixed profile and the equation parameters. The concave transformation in Section~\ref{sec:close} supplies a uniform bound alone. It does not extend this rate to the cases of Theorem~\ref{thm:co} covered only by that argument.
\end{rem}

\section{The coefficient threshold and the classification}\label{sec:close}
\subsection{Monotonicity on the balance curve}

In the range $p_0<p<\pF$ and $q=\qs(p)>1$, the scaling \eqref{eq:scale} leaves the absorption coefficient $\mu$ unchanged. Direct estimates give universal blow-up for small $\mu$ and uniform boundedness of small solutions for large $\mu$. To close the gap between these estimates we consider those $\mu$ for which at least one nontrivial global solution exists. Comparison shows that these $\mu$ form an interval extending to infinity. For each $\mu$ in its interior we construct a bounded supersolution from a global solution at a smaller absorption coefficient. We finally return to the original variables by $\mu=b^{-q/\al}$.
\begin{proof}[Proof of Theorem~\ref{thm:co}]
\pstart{Weak and strong absorption}
The balance relation gives
\begin{equation}\label{eq:coids}
 q=\frac{k+\al}{k+1}=1+\frac{\al-1}{k+1},\qquad
 \frac{\al-q}{q-1}=k,\qquad e=0 .
\end{equation}
Since $q>1$, necessarily $\al>1$. The condition $p_0<p<\pF$ is equivalent to $N<k<N+\alpha$. Hence $q<1+(\al-1)/(N+1)=\qF$ and $q/p=\al/(\al+p-1)<1$. For a nontrivial nonnegative global solution, the third line of \eqref{eq:floor} at $t=R^\al$ gives
\[
 R^k\inf_{B_R}v(R^\al)\ge c_3\mu^{-1/(q-1)}R^{k-(\al-q)/(q-1)}
 =c_3\mu^{-1/(q-1)} .
\]
Choose $K>(4/\eps_0)^{1/(p-1)}$ and then require $0<\mu<\min\{\eps_0K^{p-q}/2,(c_3/K)^{q-1}\}$. Take $R$ large enough for the lower bound to hold and for $AR^{\al-2}\le1$. We have $v\ge KR^{-k}$ on $B_R$, and by \eqref{eq:K} and \eqref{eq:coids},
\[
 K^{1-p}(AR^{\al-2}+1)+\mu K^{q-p}R^e
 \le2K^{1-p}+\mu K^{q-p}<\eps_0 .
\]
Lemma~\ref{lem:shrink} gives a remaining lifespan of at most $(KR^{-k})^{1-p}/[\lambda(p-1)]<\infty$, a contradiction. On the other hand, in Proposition~\ref{prop:one}(ii) we have $\nu=e/\al=0$. The sufficient lower bound on $\mu$ is finite and above it $\calS$ holds. Both bounds are independent of $A$.

\stage{The interval of admissible coefficients}
Let $\mathcal E_A$ denote the set of all $\mu>0$ for which \eqref{eq:N} admits a nontrivial nonnegative global solution with data in $C_0$. Given $A_1,A_2>0$ take $R=(A_2/A_1)^{1/(\al-2)}$. By \eqref{eq:scale} we have $A_1 R^{\al-2}=A_2$ and $\mu R^e=\mu$. The map $v\mapsto v_R$ sends global solutions for the first problem to global solutions for the second. Its inverse uses $1/R$, so $\mathcal E_{A_1}=\mathcal E_{A_2}=:\mathcal E$.

The rescaled datum $R^kv(0,Rx)$ is nonnegative, nonzero and belongs to $C_0$. For every $t<\infty$ the original time $R^\al t$ is finite. Rescaling by $1/R$ restores both amplitude and time. Consequently the set of admissible coefficients is invariant, although the initial datum changes with $A$.

For $\mu_1\in\mathcal E$ take a corresponding nontrivial global solution $v$. If $\mu_2>\mu_1$, then
\[
 v_t+\A v+\mu_2|\nabla v|^q-v^p=(\mu_2-\mu_1)|\nabla v|^q\ge0 .
\]
By Lemma~\ref{lem:cmp}, the solution $w$ for $\mu_2$ with the same initial datum as $v$ satisfies $0\le w\le v$. If $w$ had finite maximal time $T$, then $\sup_{[0,T)}\norm w_\infty\le\max_{[0,T]}\norm v_\infty<\infty$, contradicting Proposition~\ref{prop:local}. Thus $\mu_2\in\mathcal E$. By the preceding bounds $0<\mu_*=\inf\mathcal E<\infty$. For $\mu<\mu_*$ there is no such global solution, so $\calB$ holds. For $\mu>\mu_*$ there exists $\mu'\in\mathcal E$ with $\mu'<\mu$ by the definition of the infimum. Thus $\mu\in\mathcal E$.

This argument does not assume that the infimum is attained. If $(\mu_*,\mu)$ contained no element of the set and $\mu_*\notin\mathcal E$, then $\mu$ would be a larger lower bound. If $\mu_*\in\mathcal E$ we may simply take $\mu'=\mu_*$. The remaining issue is uniform boundedness. Even though $\sup_{[0,T]}\norm v_\infty<\infty$ for each finite $T$, this bound may increase with $T$. A further argument is needed to prove $\calS$.

Fix $\mu_2>\mu_*$ and choose $\mu_*<\mu_1<\mu_2$. Let $v$ be a nontrivial nonnegative global solution with the same $A$ and absorption coefficient $\mu_1$. Take $c<1$ sufficiently close to one that $\mu_2 c^{q-1}>\mu_1$. Define
\[
 f(z)=cz\big[1+(z/M)^{p-1}\big]^{-1/(p-1)},\qquad z>0 .
\]

The choice of this function is dictated by the reaction. Requiring $f(v)^p$ to be a fixed fraction of $f'(v)v^p$, with ratio $c^{p-1}$, gives $f'(z)f(z)^{-p}=c^{1-p}z^{-p}$. Multiplication by $1-p$ and integration yield $f(z)^{1-p}=c^{1-p}z^{1-p}+C$. Choosing $C=(cM)^{1-p}$ makes $f(\infty)=cM$. Factoring out $(cz)^{1-p}$ and taking the power $1/(1-p)$ gives the formula above. One may take $c=[1+(\mu_1/\mu_2)^{1/(q-1)}]/2$, strictly between the required bounds.

\stage{A bounded concave transform}
For $z>0$ write $B(z)=1+(z/M)^{p-1}$. Since $B(z)>(z/M)^{p-1}$, we have $0<f(z)<cM$. Direct differentiation gives
\begin{align*}
 f'(z)&=cB^{-1/(p-1)}-\frac{cz}{p-1}B^{-p/(p-1)}
 \frac{(p-1)z^{p-2}}{M^{p-1}}\\
 &=c B^{-p/(p-1)}[B-(z/M)^{p-1}]=c B^{-p/(p-1)},\\
 f(z)^p&=c^p z^p B^{-p/(p-1)}=c^{p-1}z^p f'(z),\\
 -\frac{f''(z)}{f'(z)}&=-\frac{\dd}{\dd z}\log f'(z)
 =\frac{p}{p-1}\frac{B'}B=\frac{pz^{p-2}}{M^{p-1}+z^{p-1}}>0.
\end{align*}
Thus $f$ is increasing and concave. For $v=v(t,\cdot)$ fix $\eta>0$. The tangent inequality for concave functions gives
\[
 c_{N,\al}\int_{|x-y|>\eta}
 \frac{f(v(x))-f(v(y))-f'(v(x))(v(x)-v(y))}{|x-y|^{N+\alpha}}\dd y\ge0 .
\]
For fixed $t>0,x$, Lemma~\ref{lem:floor} ensures $v(t,x)>0$. Hence $v$ is bounded away from zero in a neighborhood of this point. There the numerator is bounded by $C_{t,x}|v(x)-v(y)|^2\le C'_{t,x}|x-y|^2$. Outside the neighborhood boundedness suffices. Letting $\eta\downarrow0$ gives $\FracLap f(v)\ge f'(v)\FracLap v$. Write $g=|\nabla v|$. Substituting $\Delta f(v)=f'(v)\Delta v+f''(v)g^2$ and $|\nabla f(v)|^q=f'(v)^q g^q$ gives
\begin{align*}
 &(\partial_t+\A)f(v)+\mu_2|\nabla f(v)|^q-f(v)^p\\
 &\qquad\ge f'(v)(v_t+\A v)-Af''(v)g^2+\mu_2 f'(v)^qg^q-c^{p-1}f'(v)v^p\\
 &\qquad=f'(v)(v^p-\mu_1g^q)-Af''(v)g^2+\mu_2 f'(v)^qg^q-c^{p-1}f'(v)v^p .
\end{align*}
Dividing the supersolution residual by $f'(v)>0$ therefore gives the lower bound
\begin{equation}\label{eq:concave}
 (1-c^{p-1})v^p+A\frac{-f''(v)}{f'(v)}g^2+
 [\mu_2 f'(v)^{q-1}-\mu_1]g^q .
\end{equation}

\stage{Small and large values of the solution}
Although $-f''/f'$ is nonnegative, $f'(v)$ tends to zero as $v\to\infty$. The coefficient of the last term can thus be negative. When $v$ is small relative to $M$ we use $\mu_2c^{q-1}>\mu_1$. For larger $v$ the first two terms together absorb the negative part of the last term.

Choose $\delta>0$ such that $1+\delta^{p-1}\le(\mu_2 c^{q-1}/\mu_1)^{(p-1)/[p(q-1)]}$. This is possible since $\mu_2c^{q-1}>\mu_1$ makes the right-hand side greater than one. For $v\le\delta M$ we have $\mu_2 f'(v)^{q-1}\ge\mu_2 c^{q-1}(1+\delta^{p-1})^{-p(q-1)/(p-1)}\ge\mu_1$. All three terms in \eqref{eq:concave} are then nonnegative. For $v>\delta M$ we have
\[
 \frac{-f''(v)}{f'(v)}
 =\frac pv\frac{(v/M)^{p-1}}{1+(v/M)^{p-1}}
 \ge\frac{p\delta^{p-1}}{1+\delta^{p-1}}\frac1v=:\frac{c_\delta}v .
\]
Furthermore,
\[
 \frac{2p}{p+1}-q=\frac{p(2-\al)(p-1)}{(p+1)(\al+p-1)}>0 .
\]
Thus $q<2$ and $p-q/(2-q)=[2p-q(p+1)]/(2-q)>0$. Set $\theta=q/2$, $X=Ac_\delta g^2/v$ and $Y=[\mu_1(v/(Ac_\delta))^\theta]^{1/(1-\theta)}$. The weighted arithmetic-geometric mean inequality gives
\[
 \mu_1g^q=X^\theta Y^{1-\theta}\le\theta X+(1-\theta)Y
 \le Ac_\delta g^2/v+C v^{q/(2-q)} .
\]
Here $C=(1-\theta)\mu_1^{1/(1-\theta)}(Ac_\delta)^{-\theta/(1-\theta)}$ is independent of $M$.

Indeed, $X^\theta=(Ac_\delta/v)^\theta g^{2\theta}$ and $Y^{1-\theta}=\mu_1(v/(Ac_\delta))^\theta$, whose product is $\mu_1g^q$. The power of $v$ in $Y$ is $\theta/(1-\theta)=q/(2-q)$. After subtracting $\theta X$ we may discard the remaining nonnegative term $(1-\theta)X\ge0$.

Hence \eqref{eq:concave} is bounded below by $(1-c^{p-1})v^p-Cv^{q/(2-q)}$. Choose $M$ so that $(\delta M)^{p-q/(2-q)}\ge C/(1-c^{p-1})$. The lower bound is then nonnegative for $v>\delta M$.
Both $C$ and the truncation height $M$ may depend on $A$. This affects the size of the supersolution only. The threshold $\mu_*=\inf\mathcal E$ was determined by the invariant set of admissible coefficients.

For any $t_0>0$ the function $U(t,x)=f(v(t+t_0,x))$ is strictly positive and satisfies $U\le cM$. At infinity $U\le cv\to0$, and comparison requires second derivatives only near a possible positive maximum of the difference. Thus \eqref{eq:smalldom} proves that for $\mu_2>\mu_*$ we have $\calS$.

The time shift $t_0>0$ ensures strict positivity on compact sets. Given a nonzero smooth compactly supported $\varphi\ge0$, set $m=\min_{\supp\varphi} v(t_0,\cdot)$. Then $m>0$. Thus $\eps\le f(m)/\norm\varphi_\infty$ implies $\eps\varphi\le U(0)$. Lemma~\ref{lem:cmp} and $U\le cM$ give $\sup_{t\ge0}\norm{v_{\eps\varphi}(t)}_\infty\le cM$, where $v_{\eps\varphi}$ denotes the solution with coefficient $\mu_2$ and datum $\eps\varphi$.

Finally put $b_*=\mu_*^{-\al/q}$. Since $\mu=b^{-q/\al}$ is strictly decreasing, $b>b_*$ is equivalent to $\mu<\mu_*$ and gives $\calB$, whereas $b<b_*$ is equivalent to $\mu>\mu_*$ and gives $\calS$. These conclusions concern classes of data. The spatial change of variables replaces $u_0$ by $u_0(b^{1/\al}\,\cdot)$ and also changes $A$. The monotonicity argument does not imply pointwise monotonicity in $b$ for a fixed original datum.

At the endpoint, membership of $\mu_*$ in $\mathcal E$ would give at least one nontrivial nonnegative global solution and hence exclude $\calB$. Establishing $\calS$ would still require a uniformly bounded supersolution in our argument. Since no $\mu_1\in\mathcal E$ lies below $\mu_*$, the concave transformation cannot be used with $\mu_2=\mu_*$. If $\mu_*\notin\mathcal E$, the blow-up alternative gives $\calB$. We leave open both membership of $\mu_*$ in $\mathcal E$ and the implication from such membership to $\calS$.
\end{proof}

\subsection{Proofs of the remaining results}
\begin{proof}[Proof of Theorem~\ref{thm:large}]
Suppose $1<q<\qU(p)$. If $q<p$, the calculation at the end of Section~\ref{sec:trigger} shows that every sufficiently large multiple of a fixed, nonzero, nonnegative smooth compactly supported profile satisfies \eqref{eq:shrcond}. Writing $h_0$ for the lower bound on the chosen ball, we obtain from Lemma~\ref{lem:shrink} that $\Tmax\le h_0^{1-p}/[\lambda(p-1)]<\infty$.

If $p\le q<\qU(p)$, then $q>\qs(p)$. Choose $1-p/q<\delta<1/\al$ and then fix an integer $m$ as in Lemma~\ref{lem:expand}, large enough that $E_m<0$ and $\sigma_m>0$. This is possible since $E_m\to q-p-q\delta<0$ and the limit in \eqref{eq:sigmam} is positive. With $\delta,m$ fixed, choose $K\ge K_*$ and then $R_0\ge R_*(K)$ as in the proof of Corollary~\ref{cor:ball}. Take $\chi\in C_c^\infty(\RN)$ with $0\le\chi\le1$ and $\chi=1$ on $B_1$. Then $v_0(x)=KR_0^{-k}\chi(x/R_0)$ equals $h_0=KR_0^{-k}$ on $B_{R_0}$, and $h_0,R_0$ satisfy \eqref{eq:expcond}. Lemma~\ref{lem:expand} gives $\Tmax\le R_0^\al/(\lambda H_0^\gamma\sigma_m)<\infty$. Returning to the original datum by $u_0(X)=v_0(b^{-1/\al}X)$ preserves time, nonnegativity, smoothness and compact support. Proposition~\ref{prop:local} gives blow-up in the supremum norm in both cases. This proves (i).

This plateau datum has supremum norm $KR_0^{-k}$ and $L^r$ norm $K R_0^{N/r-k}\norm\chi_r$. In particular, if $p>\pF$, taking $r=r_c$ gives $K\norm\chi_{r_c}$. Enlarging the plateau lowers its height but leaves its critical norm unchanged. This explains compatibility with Proposition~\ref{prop:critical}.

If $q\ge\qU(p)$, then $\al>1$ and $q\ge p\al/(\al-1)>p>\qs(p)$. By Proposition~\ref{prop:global} all nonnegative solutions are global. For $p<\pF$ apply Proposition~\ref{prop:sub}. For $p=\pF$ we have $q>\qs(\pF)=\qF$, so Proposition~\ref{prop:log} applies. In either case every nonzero solution satisfies at some time $t_0$ the ball condition needed for \eqref{eq:expcond}. For $p>\pF$ the plateau datum of Corollary~\ref{cor:ball} satisfies it already at $t_0=0$. In all three cases \eqref{eq:sigmam} gives $\sigma_m<0$, and comparison yields
\[
 \norm{u(t)}_\infty=\norm{v(t)}_\infty
 \ge h_0\left[1+\lambda R_0^{-\al}H_0^\gamma|\sigma_m|(t-t_0)\right]^{1/|\sigma_m|}\longrightarrow\infty .
\]
Finally, for $p>\pF$ Proposition~\ref{prop:critical} gives bounded global solutions for small data in $L^{r_c}$. This proves (ii).
\end{proof}

\begin{proof}[Proof of Theorem~\ref{thm:class}]
For \textup{(ii)}, Proposition~\ref{prop:critical} imposes no upper bound on $q$. Take $\mu=1$ in \eqref{eq:general} and note that $u_0^+=u_0$ for nonnegative data. This gives the assertion for every $q>1$.

We turn to \textup{(i)}.
Taking a common denominator and evaluating at the Fujita exponent gives
\begin{align*}
 \qs(p)-\ql(p)
 &=\frac{p[\al(N+\alpha+1)-(N+\alpha)(\al+p-1)]}{(\al+p-1)(N+\alpha+1)}
 =\frac{p(N+\alpha)(p_0-p)}{(\al+p-1)(N+\alpha+1)},\\
 \qs(\pF)&=\frac{\al(1+\al/N)}{\al+\al/N}
 =\frac{N+\al}{N+1}=\qF .
\end{align*}

We abbreviate $\ql(p),\qs(p)$ by $\ql,\qs$. For $p<p_0$ we have $\qs>\ql$, so $q=\qs>1$ falls under Proposition~\ref{prop:tail}(i). For $p>p_0$ we have $\qs<\ql$, and the condition $(N+\alpha)(p-1)<\al$ used in the far-field argument fails. In the range $1<q<\qU(p)$ we follow the rows of Table~\ref{tab:phase}.
\begin{enumerate}
\item
For $1<p<p_0$ we have $\ql<\qs$. For $q>\ql$ split the range into $(\ql,\qs]$ and $(\qs,\infty)$. Proposition~\ref{prop:tail}(i) applies to a distant ball in the first interval and Proposition~\ref{prop:sub} to a central ball in the second, proving $\calB$ in both. If $q\le\ql$, then $q(1+1/(N+\alpha))-p\le0$ and $1+\al/(N+\alpha)-p>0$. These are exactly the conditions in \eqref{eq:massradius} and the subsequent gradient bound. Proposition~\ref{prop:two} gives $\calS$.
\item
For $p=p_0$ we have $\ql=\qs$. For $q>\qs$ use Proposition~\ref{prop:sub}, and for $q=\qs>1$ use Proposition~\ref{prop:tail}(ii), obtaining $\calB$ in both cases. For $q<\qs$ we have $(p-q)/q>1/(N+\alpha)$, so the first choice of radius in Proposition~\ref{prop:two} gives $\calS$.
\item
For $p_0<p<\pF$ we have $N<k<N+\alpha$. If $q>\qs$, Proposition~\ref{prop:sub} gives $\calB$. If $q<\qs$, then \eqref{eq:scale} gives $e>0$, so in \eqref{eq:self} we have $\nu>0$. Proposition~\ref{prop:one}(i) gives $\calS$. For $q=\qs>1$, Theorem~\ref{thm:co} distinguishes the two ranges of $b$.
\item
For $p=\pF$ we have $k=N$. When $q>\qF$, Proposition~\ref{prop:log} gives $\calB$. The cases $q<\qF$ and $q=\qF>1$ are covered by Proposition~\ref{prop:one}(i) and (iii), respectively, yielding $\calS$.
\item
For $p>\pF$ we have $r_c>1$. Proposition~\ref{prop:critical} gives the smallness criterion with exponent \eqref{eq:rc}. For any fixed profile $\norm{\eps\varphi}_{r_c}=\eps\norm\varphi_{r_c}\to0$, so $\calS$ follows.
\end{enumerate}
Whenever $\calS$ holds, a nonzero profile and a sufficiently small positive amplitude yield a nontrivial bounded global solution. Thus $\calB$ fails. The two columns of Table~\ref{tab:phase} are mutually exclusive.
\end{proof}

\begin{proof}[Proof of Corollary~\ref{cor:main}]
Suppose $\qF<q\le Q_\infty$. If $\al>1$, then $q\le Q_\infty<pQ_\infty=\qU(p)$ and
\[
 \qs'(p)=\frac{\al(\al+p-1)-\al p}{(\al+p-1)^2}
 =\frac{\al(\al-1)}{(\al+p-1)^2}>0 .
\]
Thus for $p\le\pF$ we have $\qs(p)\le\qs(\pF)=\qF<q$. If $\al\le1$, then $\qU(p)=\infty$ and $\qs(p)-1=(\al-1)(p-1)/(\al+p-1)\le0$, so again $q>\qs(p)$. Propositions~\ref{prop:sub} and~\ref{prop:log} apply for $p<\pF$ and $p=\pF$, respectively, and give $\calB$. For every $p>\pF$, the inequality $q<\qU(p)$ and Theorem~\ref{thm:large}(i) yield blow-up data, while $r_c>1$ and Proposition~\ref{prop:critical} give global solutions for small data.

The endpoints differ in one respect. When $\al>1$, the infimum $\inf_{1<p\le\pF}pQ_\infty=Q_\infty$ is approached only as $p\downarrow1$. Thus $q=Q_\infty$ still satisfies $q<pQ_\infty$ for every $p>1$. In contrast, $\qF=\qs(\pF)$ is attained at $p=\pF$ and this case must be examined.

Conversely, if $1<q\le\qF$, at $p=\pF$ Proposition~\ref{prop:one}(i) or (iii) gives a nonzero bounded global solution, contradicting (i). If $q>Q_\infty$, then $Q_\infty$ is finite and $\min\{\pF,q/Q_\infty\}>1$. Take $p=[1+\min\{\pF,q/Q_\infty\}]/2$. Then $1<p<\pF$ and $pQ_\infty<q$, so Theorem~\ref{thm:large}(ii) gives global existence for all nonnegative data, again contradicting (i). This proves necessity.
\end{proof}

\section*{Acknowledgements}
This work was partially supported by NSFC grants
12271423 and 12671248.

We used  AI tools to assist with
literature searches, mathematical exploration,
and manuscript preparation.

\end{document}

\section{Introduction}

\end{document}